\documentclass[12pt,a4paper]{article}
\usepackage[margin=25mm]{geometry}
\usepackage[utf8]{inputenc}

\usepackage{graphicx}

\usepackage{amsmath,amsfonts,amssymb,bef_alex,%
            datetime,todonotes,bm,relsize,tikz}
\renewcommand{\ti}{{\times}}
\definecolor{ddcyan}{rgb}{0,0.4,0.9}

\numberwithin{equation}{section}
\numberwithin{figure}{section}
\usepackage{mathrsfs,eucal,paralist}

\newtheorem{hypothesis}[theorem]{Hypothesis}

\newenvironment{formaltheorem}
{\par\noindent\textbf{Main Theorem.}\ \itshape}
{\par}

\newcommand{\XX}{\boldsymbol{X}_{\mathrm{S}}}
\newcommand{\XXs}{\boldsymbol{X}^*_{\mathrm{S}}}
\newcommand{\Xj}[1]{X_{#1}}
\newcommand{\Xjs}[1]{X_{#1}^*}
\newcommand{\cR}{\calR}
\newcommand{\cE}{\calE}

\newcommand{\eff}{\mathrm{eff}}

\newcommand{\ambient}{\boldsymbol{Y}}
\newcommand{\embed}[1]{E_{#1}}
\newcommand{\embeds}[1]{E_{#1}^*}
\newcommand{\pairing}[4]{ \sideset{_{ #1 }}{_{ #2 }}  {\mathop{\langle #3 , #4
\rangle}}}

\newcommand{\XXw}{\boldsymbol{B}_{M,\mathrm{w}}}

\newcommand{\norm}[2]{\| #2 \lower1pt\hbox{$\|_{#1}$}}

\definecolor{rot}{rgb}{1.000,0.000,0.000}

\newcommand{\restr}[1]{\lower3pt\hbox{$|_{#1}$}}

\newcommand{\infconv}{\mathrel{\overset{\makebox[0pt]{\mbox{\normalfont\tiny\sffamily inf}}}{\Delta}}}

\newcommand{\plast}{\mathrm{pl}}
\newcommand{\trace}{\mafo{tr}}
\newcommand{\oti}{{\otimes}}
\newcommand{\kere}{\mathrm{ker}(\bbE)}
\newcommand{\kerort}{\mathrm{ker}(\bbE)^\perp}
\newcommand{\cane}{\mathbb{B}}
\newcommand{\bls}[1]{\mathsf{#1}}
\newcommand{\CP}{C_{\mathrm{P}}}
\newcommand{\ene}[2]{\calE(#1,#2)}
\newcommand{\dome}{D_0}
\newcommand{\glen}{\mathfrak{E}}
\newcommand{\sublev}[1]{S_{#1}}
\newcommand{\Nal}{\Esum^*}
\newcommand{\gene}{\mathscr{E}}
\newcommand{\genX}{\boldsymbol{X}}
\newcommand{\genR}{\mathcal{R}}

\newcommand{\weakto}{\rightharpoonup}

\newcommand{\pws}[2]{{#1}_{\kern-1pt#2}}
\newcommand{\pwM}[2]{\widetilde{\boldsymbol{#1}}_{\kern-1pt#2}}
\newcommand{\piecewiseLinear}[2]{{\widehat{\boldsymbol{#1}}_{\kern-1pt#2}}}
\newcommand{\pwl}{\piecewiseLinear}
\newcommand{\dis}[3]{{#1}_{#2}^{#3}}

\newcommand{\upiecewiseConstant}[2]{\underline{\boldsymbol{#1}}_{\kern-1pt#2}}
\newcommand{\upwc}{\upiecewiseConstant}
\newcommand{\tupwc}[2]{\underline{{#1}}_{\kern-1pt#2}}
\newcommand{\tpwc}[2]{\overline{#1}_{\kern-1pt#2}}
\newcommand{\piecewiseConstant}[2]{\overline{\boldsymbol{#1}}_{\kern-1pt#2}}
\newcommand{\pwc}{\piecewiseConstant}

\def\XXint#1#2#3{{\setbox0=\hbox{$#1{#2#3}{\int}$ }
\vcenter{\hbox{$#2#3$ }}\kern-.6\wd0}}

\newcommand{\sft}{\mathsf{t}}

\renewcommand{\bfgamma}{{\boldsymbol{\gamma}}}

\newcommand{\lint}[2]{\mathrm{I}_{\mathrm{left}}^{#1,#2}}
\newcommand{\rint}[2]{\mathrm{I}_{\mathrm{right}}^{#1,#2}}

\newcommand{\Argmin}{\mathop{\mathrm{Argmin}}}

\newcommand{\Spgx}{\mathscr{X}}
\newcommand{\Spgxw}{\mathscr{B}_{M,\mathrm{w}}}

\newcommand{\TT}{\mathbb{T}}

\newcommand{\qq}{\boldsymbol{q}}

\newcommand{\vv}[2]{\boldsymbol{v}^{#1}_{#2}}

\newcommand{\xxi}{\boldsymbol{\xi}}
\newcommand{\zzeta}{\boldsymbol{\zeta}}
\newcommand{\pwcj}[3]{\overline{#2}_{\kern-1pt#3}^{#1}}
\newcommand{\upwcj}[3]{\underline{#2}_{\kern-1pt#3}^{#1}}
\newcommand{\dvel}[2]{\overline{\boldsymbol{v}}_{\kern-1pt#1}^{#2}}
\newcommand{\Reff}{\calR_\eff}

\newcommand{\foraa}{\text{for a.a.}}
\newcommand{\ww}{\boldsymbol{v}}

\newcommand{\tdis}[1]{\mathfrak{R}_{#1}}

\newcommand{\rate}{\mathrm{rate}}
\newcommand{\slope}{\mathrm{slope}}
\newcommand{\cD}{\mathcal{D}}
\newcommand{\mfE}{\mathfrak{E}}
\newcommand{\AC}{\mathrm{AC}}

\newcommand{\Mimi}{Minimizing Movement }

\newcommand{\Mimis}{Minimizing Movements}

\newcommand{\Joint}{Joint } 
\newcommand{\Alternating}{Alternating }

\newcommand{\EffGS}{(\XX, \calE, \calR_\eff)}

\newcommand{\Esum}{{\mathbb{E}}}

\newcommand{\nc}{\normalcolor}
\newcommand{\down}{\downarrow}
\newcommand{\iis}{\boldsymbol{i}_{*}}

\usepackage{hyperref}

\begin{document}

\title{Split-step method for gradient systems with two or more dissipation
  potentials \thanks{ 
RR acknowledges the support of the Italian funding agency GNAMPA (INDAM)
    and of the ERC grant Project 101200514 — OPTiMiSE. 
    }}

\author{ Alexander Mielke\thanks{Weierstraß-Institut f\"ur Angewandte
   Analysis und Stochastik, Anton-Wilhelm-Amo-Str.\,39, 10117 Berlin,
   Germany;  current address: Vienna Centre for
   Advanced Studies (ViCAS), Uni Wien, A-1010 Wien, Austria, 
   alexander.mielke@wias-berlin.de},
Riccarda Rossi\thanks{DIMI, 
   Universit\`a degli studi di Brescia, via Branze 38, 25133 Brescia,
   Italy, riccarda.rossi@unibs.it}, 
and  
Artur Stephan\thanks{TU Wien, Wiedner Hauptstr. 8–10, A-1040 Wien, Austria,
  artur.stephan@tuwien.ac.at} 
}

\date{December 7, 2026}

\maketitle
\begin{abstract}
  We investigate the split-step method for an evolution equation 
 given in form of  a  generalized gradient system in a Banach
  spaces.
  In fact, we focus on the case in which the process features the
  interplay of  one driving energy and two (or more) dissipation
  potentials. The resulting gradient system is then governed by the
  $\inf$-convolution of the two dissipation potentials. We prove that the
  discrete solutions arising from the time-splitting 
  \Mimi scheme, also termed as \emph{\Alternating \Mimis}, converge to a
  time-continuous solutions of the \emph{effective} generalized gradient
  system.
  Our convergence proof is purely variational and relies on the
  energy-dissipation balance principle  for gradient systems.
  Finally we apply the abstract theory to an evolutionary model of
  viscoelastoplasticity with multiple  slip systems given in terms of their
  slip plane and slip direction. 
\end{abstract}

{\footnotesize\tableofcontents}

\section{Introduction}

Split-step methods are numerical schemes that are used to solve evolution
equations by decomposing a complicated evolution into simpler parts that are
easier to solve.  In order to illustrate it from scratch, let us   
consider a vector field $V=V_1+V_2$ that defines an abstract evolution equation
of the form
\begin{align}\label{abstract-evolution-equation}
\dot q (t) = V(q(t)) = V_1(q(t)) + V_2(q(t)),\quad t\in[0,T], \quad q(0) = q_0.    
\end{align}

The time-splitting method consists in    
constructing the solution $t\mapsto q(t)$ via a temporal discretization by
dividing the interval $[0,T]$
 in $N\in\N$ subintervals of length $\tau=T/N$ and 
separately solving in the $k$th subinterval the 
ODEs   
\[
  \dot q = 2 V_1(q) \  \text{ for } t\in[(k{-}1)\tau, (k{-}\tfrac 1 2)\tau],\quad
  \dot q = 2 V_2(q)  \ \text{ for } t\in[(k{-}\tfrac 1 2)\tau, k\tau]
\]
that feature the individual  vector fields $V_1$ and $V_2$
separately.  An approximation of the actual evolution $t\mapsto q(t)$ is
then obtained by concatenating $N$ times the trajectories on the subintervals
to  obtain a curve $q_\tau$ on the whole interval $[0,T]$.

\begin{figure}[h]
\centering
\begin{tikzpicture}[xscale=1.5]
\draw[very thick, -> =triangle45] (0,0)--(6.3,0) node[above]{$t$};

\foreach \x in {0,...,6}
    \draw (\x,0.2)--(\x,-0.2);

\foreach \x in {0,...,5}
    \draw (0.5+\x,0.15)--(0.5+\x,-0.15);

\node at (0,0.2) [above]{$0$};
\node at (0.5,0.2) [above]{$\frac12\tau$};
\node at (1,0.2) [above]{$\tau$};
\node at (1.5,0.2) [above]{$\frac32\tau$};
\node at (2,0.2) [above]{$2\tau$};

\foreach \nnn in {0,...,5}
    \draw[domain=0:0.5, color=black, very thick]
        plot ({\nnn+\x},{2*exp(-0.2*\nnn-0.1*\x)});

\foreach \nnn in {0,...,5}
    \draw[domain=0:0.5, color=black, very thick, dashed]
        plot ({\nnn+\x+0.5},
        {(2-\x+1.3*\x*\x)*exp(-0.2*\nnn-0.1*(\x+0.5))});

\foreach \nnn in {0,...,5}
    \draw[color=black] (\nnn,-0.3)
        -- node[pos=0.5,below]{1} (\nnn+0.5,-0.3);

\foreach \nnn in {0,...,5}
    \draw[color=black] (\nnn+.5,-0.4)
        -- node[pos=0.5,below]{2} (\nnn+1.0,-0.4);

\node at (2.5,1.7) {$q_\tau(t)$};

\end{tikzpicture}
\end{figure}
The mathematical question, then, is whether the approximations $(q_\tau)_\tau$
converge to $q$ as $\tau \to 0$.    Historically, this convergence
was first    investigated by \textsc{S.\ Lie} around 1880 for linear
vector fields $V_j(q)=A_j q$ given by matrices $A_j$, where the 
approximate solution is explicitly calculated: for instance, at the final
process time $T$ it    takes the form
$q_\tau(T)=\left(\mathrm{e}^{\tau A_1}\mathrm{e}^{\tau
    A_2}\right)^Nq_0$. Later, this product formula was generalized by
\textsc{H.\ Trotter} in \cite{Trot59PSGO}  for semigroups of linear
operators and is nowadays called \emph{Lie-Trotter product formula}.

Discussing the literature on split-step methods is out of the scope of the
paper and we only refer to the  monographs
\cite{hairer2006geometric,HKLR10SMPD}  regarding their numerical importance
(including also nonlinear evolution equations) and \cite{zagrebnov2024trotter}
discussing convergence rates for linear evolution equations. Split-step
methods are also widely used in the  analytical  and numerical
treatment of various models in materials science.  On the one hand,
alternating  minimizing schemes can be used
to prove existence in complicated systems \cite{BoFrMa08VAF},
\cite[Prop.\,4.1]{Mielke-Roubicek-ARMA}, or Rem.\,3.6.16 and
Sec.\,4.3.2.5\,+\,4.3.4.3 in \cite{MieRouBOOK},  Mielke-Rossi-Stephan
or to create new solution concepts
\cite{VoVlRo14EVMD,KneNeg17CAMS,Bene26PPNT} that may not be available by
looking at the effective system only. On the other hand, split-step methods are
standard in engineering to handle complex multiphysics systems, where for each
phenomenon there is a good numerical approach which, under suitable stability
conditions, can then be combined iteratively to approximate the whole system
effectively, see e.g.\ \cite{ArmSim92NUSF,MaHeEh10CMSS,Kuku13NCM}. 
 
The aim of our paper is to investigate the convergence of split-step methods
for doubly nonlinear evolution equations in Banach spaces,  having the
structure of a generalized gradient system,  because in this framework we
are able to take full advantage of good stability properties of the
energy-dissipation structure for the individual subsystems and hence for the
effective system. 

\subsubsection*{Generalized gradient systems}
Gradient structures are ubiquitous in mechanical and physical models. 
They arise from the interplay between an energy (or entropy) functional and (one or more) dissipation potentials,
settling the dissipation mechanism(s) within the energy landscape.
Such interplay results in the abstract balance law
\begin{equation}
\label{primal-form-intro}
\partial \genR(q'(t)) + \partial_q \calE (t,q(t)) \ni 0 \qquad \text{in } \genX^*, \quad t \in (0,T)
\end{equation}
that underlies several PDE systems. Here, $\genX$ is a (separable) Banach space
and $\calE : [0,T]\ti \genX\to ({-}\infty,\infty]$ a time-dependent energy
functional, whose (suitably defined) subdifferential
$\partial_q \calE: [0,T]\ti \genX \rightrightarrows \genX^*$ provides the
potential restoring forces, balanced by the frictional forces in the
(convex-analysis) subdifferential
$\partial \genR: \genX \rightrightarrows \genX^*$ of the convex dissipation
potential $\genR:\genX\to[0,\infty)$.   The triple $(\genX, \calE, \genR)
$ is called (generalized) gradient system, where `generalized' emphasizes
the fact that $\genR$ need not be given as  $ v\mapsto
\frac12|v|_{\bm H}^2$ for a Hilbert space norm $|\cdot|_{\bm H}$. 

Throughout the paper, for the
(nonsmooth and nonconvex) functional $q \mapsto \calE(t,q)$ we will use the
notion of \emph{Fr\'echet subdifferential}: while postponing its precise
definition to Section \ref{ss:Frechet}, we may mention here that the adopted
subdifferential concept, at a given point $(t,q)\in \mathrm{dom}(\calE)$,
consists of subgradients satisfying an inequality that \emph{localizes} the
global inequality in the definition of subdifferential in the sense of convex
analysis. In particular, $\partial_q \calE(t,q)$ coincides with the
convex-analysis subdifferential of $q \mapsto \calE(t,q)$ as soon as the latter
functional is convex.
\par
The analysis of the subdifferential inclusion \eqref{primal-form-intro} was
pioneered by the work of \textsc{H.\ Br\'ezis} on gradient flows (corresponding
to a quadratic dissipation potential) of convex functionals in Hilbert spaces
\cite{Brez73OMMS}; existence was later extended to the case of nonquadratic
potentials, but still within the realm of convex driving energies, in
\cite{ColliVisintin90, Colli92}, while nonconvex energies were tackled in
\cite{MRS2013}.

\par
In the study of these gradient systems,  more and more emphasis
has been put, lately, on the interplay between energy and dissipation.  Indeed,
as pointed out in \cite{AlexEVOLGamma}, the same PDE may possess several
gradient structures depending on the involved energy/dissipation pairs. In
turn, the choice of the dissipation potential $\genR$ determines the `geometry'
underlying the gradient system, as apparent from the Onsager reformulation
\begin{equation}
\label{Onsager-intro}
q'(t) \in \partial \genR^*(-\xi(t))\qquad \text{in } \genX, \qquad \text{with } \xi(t)\in \partial_q \calE (t,q(t)), \quad t \in (0,T) ,
\end{equation}
involving the dual dissipation potential $\genR^*:\genX^*\to[0,\infty)$ (i.e., the Legendre transform of $\genR$) and  the potential restoring force $\xi$.
\subsubsection*{ Time-splitting schemes with  two dissipation potentials}
Motivated by these considerations, here we intend to explore yet another aspect related to dissipation mechanisms, namely the convergence of splitting schemes for 
\eqref{Onsager-intro} with $\genR^*$ given by the sum of two (dual) dissipation potentials $\calR_1^*$ and $\calR_2^*$, so that  \eqref{Onsager-intro} reads 
\begin{equation}
\label{Onsager-intro-twopot}
q'(t) \in (\partial \calR_1^*{+} \partial \calR_2^*)(-\xi(t))\qquad \text{in } \genX, \qquad \text{with } \xi(t)\in \partial_q \calE (t,q(t)), \quad t \in (0,T), 
\end{equation}
to be compared to the abstract evolution equation \eqref{abstract-evolution-equation}.
 In this context, the time-splitting approach amounts to having the individual potentials separately
intervene in the discretization (sub-)steps. 
In fact, 
 the time-splitting scheme 
analyzed in this paper will concatenate the \emph{time discrete} solutions arising from the individual substeps. 
\par
Now, a well-established discretization procedure for  the generalized 
gradient system $(\genX,\calE,\genR)$  is   the so-called 
\textit{\Mimi scheme} or \textit{time incremental minimization scheme}. Let us
briefly describe it: starting from an assigned initial datum $q_0$ with finite
initial energy $\calE(0,q_0)<\infty$, for a fixed time step $\tau=T/N$,
$N\in\N$, one finds discrete solutions $(q_\tau^{k})_{k=1}^{N} $ by recursively
solving the following minimum problems
\begin{align}\label{eq:Abstract:MMS}
 q_\tau^{k{+}1}  \in   
   \mathrm{arg~min}_{q\in\genX}\, \left\{ \tau\genR \big( 
  \tfrac 1 \tau (q{-}q_\tau^k) \big) + \calE(k\tau,q)\right\},\quad k=0,\dots,N{-}1.
\end{align}
Then, defining a suitable interpolation $q_\tau:[0,T]\to\genX$ that connects
the discrete solutions $(q_\tau^k)_{k=0}^N$ and under certain
technical assumptions one can show that the curves $(q^\tau)_\tau$ converge to
$q$ where $[0,T]\ni t\mapsto q(t)\in \genX$ solves
\eqref{primal-form-intro}.  As earlier mentioned, this was proved, for
instance, in \cite{MRS2013}.

In order to describe more precisely the time-splitting scheme set forth in this
paper, let us  introduce 
 the functional-analytic setting, while referring  to
Section \ref{s:FunctionalAnalyticSetup} for all precise mathematical
details. Let two Banach spaces $(\Xj1, \norm{\Xj1}{\cdot})$ and
$(\Xj {2}, \norm{\Xj2}{\cdot})$ be given, both continuously embedded in a
common ambient space $(\ambient, \norm{\ambient}{\cdot})$ via (continuous)
embedding operators $E_j:X_j\to \ambient$. While the time-dependent energy
functional is, a priori, defined on $\ambient$, i.e.,
$\calE\colon [0,T]\ti\ambient \to ({-}\infty,\infty]$, each of the dissipation
potentials $\calR_j$ `pertains' to the respective space $\Xj{j}$. Namely, we
consider dissipation potentials
\begin{equation}
\label{diss-intro}
\begin{gathered}
  \calR_j \colon \Xj j \to [0,\infty) \text{ lower semicontinuous, convex, and
    superlinear with }
  \\
  \lim_{
  \|v\|_{\Xj j} \to \infty}\frac{\calR_j(v)}{\norm{\Xj j}{v}} \ \ = \ \ 
  \lim_{\|\xi\|_{\Xjs j}\to \infty}\frac{\calR_j^*(\xi)}{\norm{\Xjs j}{\xi}}
  =\infty\qquad \text{for }j=1 \text{ and } 2\, ,
 \end{gathered}
\end{equation}
where $\calR_j^*$ is the Legendre dual of $\calR_j$.  In particular, we assume
that     for $j=1,2$ both $\calR_j$ and $\calR_j^*$ are finite. 
As we will see, the time-splitting scheme will converge to 
an evolutionary process taking values in  
the sum space
\[
\XX:=\Xj {1}+\Xj {2}=\left\{ y \in \ambient\, | \, \exists\, (x_1,x_2) \in \Xj{1} \ti \Xj{2}\, : \ \embed{1}x_1+ \embed{2}x_2=y  \right\}\,
\]
and solving    the following subdifferential inclusion
\begin{equation}
\label{subdiff-incl-intro}
\partial \calR_\eff(q'(t)) + \partial_{\XX} \calE(t,q(t)) \ni 0 \qquad \text{in } \XXs, \quad  t \in (0,T)\,,
\end{equation}
where $\partial_{\XX} \calE : [0,T]\ti \XX \rightrightarrows \XXs$ will denote the Fr\'echet subdifferential of  the functional $\XX \ni q\mapsto \calE(t,q)$.
Here, the effective dissipation potential $\calR_\eff:\XX\to[0,\infty)$ is defined by
\[
\calR_\eff(v)=\min\{\calR_1(v_1)+\calR_2(v_2)\,|\,E_1v_1+E_2v_2=v,\, v_1\in X_1,\, v_2\in X_2\},
\]
namely $\calR_\eff$ is the  inf-convolution (taking into account the embedding operators) of 
$\calR_1$ and $\calR_2$. Accordingly,     the effective dual dissipation potential $\calR^*_\eff:\XX^*\to[0,\infty)$ is then given by
\[
\calR^*_\eff(\zeta) = \calR_1^*(\xi_1) + \calR_2^*(\xi_2)\quad \text{with }
\xi_1 = E_1^*\zeta \text{ and }  \xi_2=E_2^*\zeta,
\]
namely $\calR^*_\eff$ is the sum of both dual dissipation potentials $\calR_1^*$ and $\calR_2^*$, again taking into account the embedding operators.
  
\subsubsection*{\Joint versus \Alternating \Mimis}
The standard time-incremental  minimization scheme \eqref{eq:Abstract:MMS} for the effective gradient system 
$(\XX,\calE,\Reff)$  reads as follows:
\begin{itemize}
\item[--]
  Starting from 
$q_\tau^{k-1}\in\XX$,    we solve
\[
\min_{q \in \XX}
 \left\{
   \tau \, \Reff \! \left(  \tfrac1{\tau}
      q
    \right)  {+} \ene {k\tau}{q{+}  q_\tau^{k-1} }
 \right\}
 \]
\item[--] Taking into account that 
  \[
\tau  \Reff \! \left(  \tfrac1{\tau}
      q
    \right) = 
    \min_{x_j \in \Xj j,\, E_1x_1{+}E_2x_2=q} \! \left(  \tau \calR_1\left(\tfrac1{\tau}
      x_1
    \right){+}\tau \calR_2\left(\tfrac1{\tau}
      x_2
    \right) \right) 
    \]
    the  minimization problem becomes
    \begin{align}
\label{comparison-joint}
&
 \min_{x_1 \in \Xj 1, x_2 \in \Xj 2 }\left\{ \tau \calR_1\left(\tfrac1{\tau}
      x_1
    \right){+}\tau \calR_2\left(\tfrac1{\tau}
      x_2
    \right)  {+} \ene {k\tau}{E_1x_1{+}E_2x_2 {+}  q_\tau^{k-1} }
 \right\} \end{align}
\item[--]  Let $(x_1^k,x_2^k)$ be a minimizer. Defining $
  q_\tau^k : =  q_\tau^{k{-}1} + \embed 1{x_1^k}  +  \embed2  \dis x2{k} \in \XX$, we can construct a curve 
 $q_\tau : [0,T]\to \XX$
  approximating, in the limit $\tau\down 0$,  the solution $[0,T]\ni t\mapsto q(t) \in \XX$ of \eqref{subdiff-incl-intro}.
   \end{itemize}
 In this connection, we briefly mention that the working assumptions on  the energy functional, 
  under which the convergence of the  \Mimi scheme to a time-continuous solution can be proven, are typical of the variational approach 
  to gradient flows and generalized gradient flows in Banach and metric spaces \cite{AGS08, RossiSavare06, RMS08, MRS2013}.  Without entering into details
  (cf.\ Section \ref{ss:4.1} below),
  we hint here  that the requirements on $\calE$ involve 
 \begin{compactitem}
 \item[\emph{(i)}]
  lower semicontinuity
  and closedness of  its Fr\'echet  subdifferential,
 along suitably converging sequences $(t_n,q_n)_n$;
 \item[\emph{(ii)}]
control of the power function $\partial_t \calE$ in terms of $\calE$ itself, and  continuity of $\partial_t \calE$ along said sequences;
 \item[\emph{(iii)}]
  a suitable version of the chain rule, which is at the core of the validity of the energy-dissipation balance for the generalized gradient system
  $(\XX, \calE, \calR_\eff)$. 
 \end{compactitem}
\par
Apparently \eqref{comparison-joint} involves minimization of the sum of
the  dissipation potentials $\calR_1$ and $\calR_2$ simultaneously. Hence,
we term \eqref{comparison-joint} the \emph{\Joint \Mimi scheme}.

In contrast,  the time-splitting approach alternates the two
dissipation potentials in the construction of the discrete solutions.  The
resulting \emph{\Alternating \Mimi scheme} consists of the following
steps:
\begin{itemize}
\item[--]
Starting from 
  $q_\tau^{k-1}$ 
 we first minimize over increments in the space $\Xj1$, i.e.,
\begin{align}
\label{comparison-altern-1}
&
\min_{x_1 \in \Xj 1}
 \left\{
   \tau \, \calR_1\! \left(  \tfrac1{\tau}
      x_1
    \right)  {+} \ene {(k{-}\tfrac 1 2)\tau}{\embed 1{x_1}{+}  q_\tau^{k-1} }
 \right\}
 \end{align}
 Let $x_1^k$ be a minimizer for the above problem.  We define the intermediate point 
 $q_\tau^{k{-}\tfrac12} :=q_\tau^{k-1}+\embed 1{x_1^k}$. Next, we solve
 \begin{align}
\label{comparison-altern-2}
\min_{x_2 \in \Xj 2}
 \left\{
   \tau\, {\calR}_2\! \left(  \tfrac1{\tau} x_2 \right)  {+} \ene { k\tau}{  q_\tau^{k{-}\tfrac12}  {+}\embed 2 {x_2} }
 \right\}
 \end{align}
 Let $x_2^k$ be a minimizer.  We define $q_\tau^k : = q_\tau^{k{-}\tfrac12} + \embed2
 \dis x2{k} = q_\tau^{k-1}+\embed 1{x_1^k} + \embed2 \dis
 x2{k}$ and construct an approximate solution $q_\tau: [0,T]\to
 \XX$  by interpolation between $q_\tau^{k-1}$ and $q_\tau^{k-\frac12}$ in $q_\tau^{k-1}
 {+} X_1$ and then between $q_\tau^{k-\frac12}$ and $q_\tau^k$ in $q^{k-\frac12} {+}
 X_2$. 
\end{itemize}

We emphasize that   \textit{\Joint \Mimis} involve minimization
problems in the `large' space $\XX$.  Instead, 
\textit{\Alternating \Mimis} are based on two consecutive  
minimization problems in `smaller' spaces. We will further delve into
this comparison in Section \ref{s:mot-ex}, within the context of a concrete
example. Therein, a simplified and finite-dimensional version of a model in
crystal plasticity will be discussed,  paving the way for the analysis of
a more complex model at the end of the paper, in Section
\ref{se:CrystPlast}.

\subsubsection*{ Our main result}
In addition to conditions \emph{(i)}, \emph{(ii)}, \emph{(iii)}, our
convergence result for the time-splitting scheme will rely on  a structural
property that is central for our analysis. In the predecessor paper 
\cite{Mielke-Rossi-Stephan} similar conditions were obtained in two special cases, and
a counterexample to convergence was given if the condition fails. 

This condition relates the Fr\'echet subdifferential
$\partial_{\XX} \calE : [0,T]\ti \XX \rightrightarrows \XXs$ with two other
subdifferentials, namely
$ \pl^{\Xj j }\gene \colon \XX \rightrightarrows \Xjs j$, $j=1,2$, whose
definition at a given $(t,q) \in [0,T]\ti \XX$ (cf.\
\eqref{very-partial-subdifferentials} ahead), involves  only variations
$\wt q= q+x^j_k \in q{+} \Xj j$ with   $(x_k^j)_k \subset \Xj j$ converging
to $0$. Accordingly, $\pl^{\Xj j}\gene (t,q)\subset  \Xjs j$ for $j=1,2$
 and our central condition requires 
 that, for all $(t,q) \in \mathrm{dom}(\calE)$ we have 
\begin{equation}
 \label{compatib-intro}
 \begin{aligned}
\forall\, (\xi_1,\xi_2)  \in \big( \pl^{X_1}\gene(t,q ) , \pl^{X_2}\gene(t,q )
\big)   \ \exists\,   \zeta \in \pl_{\XX} \gene(t,q)\,: \quad  
 \xi_1=E_1^*\zeta, \ \xi_2 =E_2^* \zeta.
\end{aligned}
\end{equation}
Thus, \eqref{compatib-intro} states that elements in the `restricted
directional' subdifferentials $\pl^{X_j}\gene$ can be recovered by the `joint
subdifferential' in $\pl_{\XX}\calE$. Essentially, it can be understood
as a \emph{compatibility condition} between the energy $\calE$ and the
splitting $\XX = \Xj 1 + \Xj 2$, which is in turn related to the two
dissipation mechanisms $\calR_1$ and $\calR_2$.    In Section
\ref{ss:Frechet} we shall discuss equivalent formulations of
\eqref{compatib-intro}.
\par
We are now in a position to give a formal statement of the main result of the
paper, which will be thoroughly given in Section \ref{se:ConvergenceSplit}
ahead.  \medskip

\begin{formaltheorem} 
  Let $\calR_1$ and $\calR_2$ fulfill \eqref{diss-intro} and $\calE$
  comply with {(i)}, {(ii)}, and {(iii)}.    Moreover, assume that $\calE$
  satisfies the \emph{compatibility condition} \eqref{compatib-intro}.   
  Construct approximate solutions $(q_\tau)_\tau$ starting from an initial
  datum $q_0\in\mathrm{dom}(\calE)$ by the \emph{\Alternating \Mimi scheme}.
\par
Then, there exists $q\in\AC([0, T];\XX)$ such that (up to an subsequence) we have
 \[
 q_\tau (t)\weakto q(t) \qquad \text{ in $\XX$ \ \   for all $t\in[0,T]$}
 \]
 as $\tau \to 0$
  and $q$ solves the (Cauchy problem for the) subdifferential inclusion \eqref{subdiff-incl-intro} defined by the gradient system $(\XX , \calE, \calR_\eff)$.
\end{formaltheorem}
\medskip

Our proof has a \emph{variational character} and indeed rests on the
limit passage in the energy-dissipation balance that is satisfied by the
approximate solutions $(q_\tau)_\tau$.

We remark that the focus of the above result is on convergence of solutions. In
fact, our standing assumptions \eqref{diss-intro} on the dissipation
potentials $\calR_j$ and \emph{(i)}, \emph{(ii)}, and \emph{(iii)} on $\calE$
already ensure the existence of solutions to (the Cauchy problem for)
\eqref{subdiff-incl-intro}, via the \emph{\Joint \Mimi scheme}. Our only other
requirement is the \emph{compatibility condition} \eqref{compatib-intro}:
On the one hand, \eqref{compatib-intro} plays a key role in identifying the
limits of the `forces' featuring in the approximate energy-dissipation
principle. On the other hand,   there exist examples that contradict
convergence if the compatibility condition is not satisfied, see 
\cite[Sec.\,4.1]{Mielke-Rossi-Stephan}  and \cite{Bene26PPNT}.

\subsubsection*{Connection to previous literature}
The focus of this paper is on splitting in terms of the dissipation
potentials, while the driving energy functional is the same in each of the
discretization (sub)steps alternating the dissipation mechanisms.  This is
in contrast to  previous works on the time-splitting scheme for abstract
subdifferential inclusions, which addressed the splitting in terms of
energies, with a fixed (quadratic) dissipation.    In particular, 
in \cite{KatoMasuda}   convergence of the time-splitting schemes for the
subdifferential inclusion in a Hilbert space $ \mathbf{H}$,
\[
  q'(t) \in -   (\partial\phi_1{+}\partial \phi_2)(q(t))  \qquad \text{in } \mathbf{H}, 
  \ t \in (0,T)
\]
with $\phi_j : \mathbf{H} \to (-\infty,+\infty] $ convex and lower
semicontinuous, is proven.
In turn, \cite{ClementMaas} shows convergence for certain diffusion-type
equations that have the underlying structure of gradient flows in Wasserstein
spaces.

Although it may seem strange at first, our convergence result as well as the
work of \cite{KatoMasuda} are actually based on the same decomposition. To see
this, suppose that the ambient space is a Hilbert space $\mathbf{H}$, the
driving energy $\calE(q)=\frac12|q|^2_{\mathbf{H}}$ in \eqref{Onsager-intro-twopot} is quadratic and defines
the inner product in $\mathbf{H}$. Then \eqref{Onsager-intro-twopot} is
actually a Hilbertian gradient flow where the driving functional is the dual
dissipation potential,  if we set $\calR_j^*(\xi)=\phi_j(-\xi)$.  In
particular, the additive decomposition of the driving functionals translates
into an additive decomposition of the dual dissipation potentials. 
Moreover, the compatibility condition \eqref{compatib-intro} always holds
because the subdifferentials are empty or singletons.  We use this
simplification in Section \ref{s:mot-ex}, and also at the end of Section
\ref{se:ConvergenceSplit}, where we have also added Remark \ref{rem:KatoMasuda}
developing the comparison to \cite{KatoMasuda} in full detail.

Last but not least, let us mention that in the previous work \cite{Mielke-Rossi-Stephan}
we already addressed the convergence of time-splitting schemes for generalized
gradient systems $(\genX, \calE, \calR_1, \calR_2)$. Therein, we confined our
analysis to 
two classes of structures:
\begin{itemize}
\item[--] \emph{hierarchical} structures, in which there is an ordering between
  the spaces $\Xj j$, namely $\Xj 2 \subset \Xj 1$ densely and continuously: in
  such a case, $\XX = \Xj 1$;
\item[--] \emph{block} structures, where $\XX= \bls{U}{\times}\bls{Z}$
  for two (reflexive) spaces $\bls{U}, \bls{Z}$.   
\end{itemize}
The compatibility condition \eqref{compatib-intro} was also a main
assumption in \cite{Mielke-Rossi-Stephan}, translating  for the two cases  into
  \begin{compactitem}
\item[--]  the condition that $\partial^{\Xj 2}\calE(t,q)$ is a \emph{singleton} (which implies that $\partial^{\Xj 1}\calE(t,q)\subset \partial^{\Xj 2}\calE(t,q) $ is a singleton, too), in the 
case of  \emph{hierarchical} structures;
\item[--]  the \emph{cross-product condition} $\partial_{\XX}\calE(t,q) = \partial_{\bls{U}}\calE(t,q)\times\partial_{\bls{Z}}\calE(t,q)$ for 
 \emph{block} structures.  
\end{compactitem}
In particular, in the aforementioned \cite[Sec.\,4.1]{Mielke-Rossi-Stephan} a
finite-dimensional counterexample  with block structure was provided,
where the convergence of the time-splitting scheme fails because the
cross-product condition  does not hold.
\par
We emphasize that the analysis carried out in this paper  includes 
both the hierarchical and the block structures addressed in \cite{Mielke-Rossi-Stephan},
 as well as their combination, see Section \ref{ss:hier+block}. 
However, we  work in a significantly more general framework,  and
hence will be  able to tackle generalized gradient systems that do
not fall in either category, such as for instance the model for
elasto-crystal-plasticity addressed in Section \ref{su:Model(I)}.  
 
\smallskip

\paragraph{\bf Plan of the paper.} The rest of the paper is structured as
follows. Section \ref{s:mot-ex} discusses the advantage of \emph{\Alternating
  \Mimis} in comparison to \emph{\Joint \Mimis} within an illustrative model
for an ODE modeling a three-slip system. Section
\ref{s:FunctionalAnalyticSetup} describes the details of the
functional-analytic setting. Section \ref{se:ConvergenceSplit} summarizes the
assumptions on the gradient systems and their functionals, defines the
\emph{\Alternating \Mimi scheme}, states the main convergence result, and
discusses an example that features neither a hierarchical or a block
structure. Finally, it also contains the convergence proof. Section
\ref{se:nSplitStep} generalizes the \emph{\Alternating \Mimi scheme} to
incorporate a finite number $n\in\N$ of dissipation potentials. Eventually,
this is used in Section \ref{se:CrystPlast} for the application of our
convergence result to two different models for   elasto-crystal-plasticity.

\section{ A motivating example}
\label{s:mot-ex}
In this section we aim to describe the split-step method, and its outcome, in
the context of a simplified but illustrative 
 ODE model for
three-slip systems. 
\par
In order to formulate this model within the framework presented in the
Introduction, we specify the
\begin{description}
\item[\textbf{Functional-analytic setup:}]  in the common ambient space $\ambient : = \R^2$,   
 let three normalized
and not mutually collinear vectors $e_{j}\in\R^{2}$, $j\in\left\{ 1,2,3\right\} $
be given. They describe the three directions in which  slips can occur
(i.e.\ we assume that all slips are associated with the same slip plane denoted by
$\ambient$). 

For $j\in\left\{ 1,2,3\right\} $, the `individual' state space $\Xj j: = \R$
describes a slip amplitude for the slip direction $e_{j}$. We embed the real
line $X_{j}=\R$ in $\ambient=\R^{2}$ using the directions $e_{j}$, i.e., the embedding
operators are defined via
\[
\embed j: \Xj j \to \ambient, \qquad  
 \R \ni \lambda \mapsto \lambda e_j  \in \R^2\,.
\]
Hence, we have  the sum space 
\[
\XX = 
\left\{ y\in \ambient \, : \ y = \embed 1 \lambda_1 {+} \embed 2 \lambda_2 {+}  \embed 3 \lambda_3, \ \ \lambda_j \in \R \right\} =\ambient=\R^{2}
\] 
The adjoints of  the operators $\embed j$ are given by 
\[
E_{j}^{*}:\R^{2}\to\R, \qquad  E_{j}^{*}\xi=\langle\xi,e_{j}\rangle.
\]
 \item[\textbf{Driving energy functional:}] we consider a quadratic, time-independent, energy on $\XX$ 
\[
\calE: \XX \to [0,\infty), 
\qquad 
{\calE}(y): =\frac{1}{2}|y|^{2} \,.
\]
 \item[\textbf{Dissipation mechanisms:}]  to define the dissipation potentials
$\calR_j : \Xj  j \to [0,\infty[$  relevant for our model, first of all  
  we introduce the function $\varphi^{*}:\R\to[0,\infty[$,
given by 
\[
\varphi^{*}(x):=\frac{1}{2}\mathrm{dist}(x,[-1,1])^{2}=\begin{cases}
\frac{1}{2}(x-1)^{2} & x>1\\
0 & |x|\leq1\\
\frac{1}{2}(x+1)^{2} & x<1
\end{cases},
\]
which is convex, $\rmC^{1}$, but degenerate in the region $[-1,1]$.
Its monotone derivative is given by 
\[
\left(\varphi^{*}\right)'(x)=\begin{cases}
x-1 & x>1\\
0 & |x|\leq1\\
x+1 & x<1
\end{cases}.
\]
Its Fenchel-Moreau conjugate is  
\[
\varphi(z)=|z|+\frac{1}{2}z^{2}
\]
We then set, for $j \in \left\{ 1,2,3\right\}$,
\[
\calR_j(v): = \varphi(v) \text{ for all } v \in \Xj j, \text{ so that }  \calR_j^*(\xi) = \varphi^*(\xi) \text{ for all } \xi \in \Xjs j.
\]
 The dissipation potentials coincide, 
meaning the three slip
systems are not distinguishable with respect to the dissipation mechanism,
but only regarding the direction.
\end{description} 

\noindent
 Hence, the effective dissipation
potential ${\calR}_{\mathrm{eff}}:\XX\to[0,\infty[$ is given by%
\[
{\calR}_{\mathrm{eff}}(v)=\min\left\{ \sum_{j=1}^{3}{\calR}_{j}(v_{j}):\sum_{j=1}^{3}\embed j v_{j}=\sum_{j=1}^{3}v_{j}e_{j}=v\right\} .
\]
The dual effective dissipation potential ${\calR}_{\mathrm{eff}}:\XXs \to[0,\infty[$
is given by the sum
\[
{\calR}_{\mathrm{eff}}^{*}(\zeta)=\sum_{j=1}^{3}{\calR}_{j}^{*}(E_{j}^{*}\zeta)=\sum_{j=1}^{3}{\calR}_{j}^{*}(\langle\zeta,e_{j}\rangle) = \sum_{j=1}^{3}\varphi^{*}(\langle\zeta,e_{j}\rangle).
\]
\par
\begin{figure}[h]
\centering{}\includegraphics[scale=0.4]{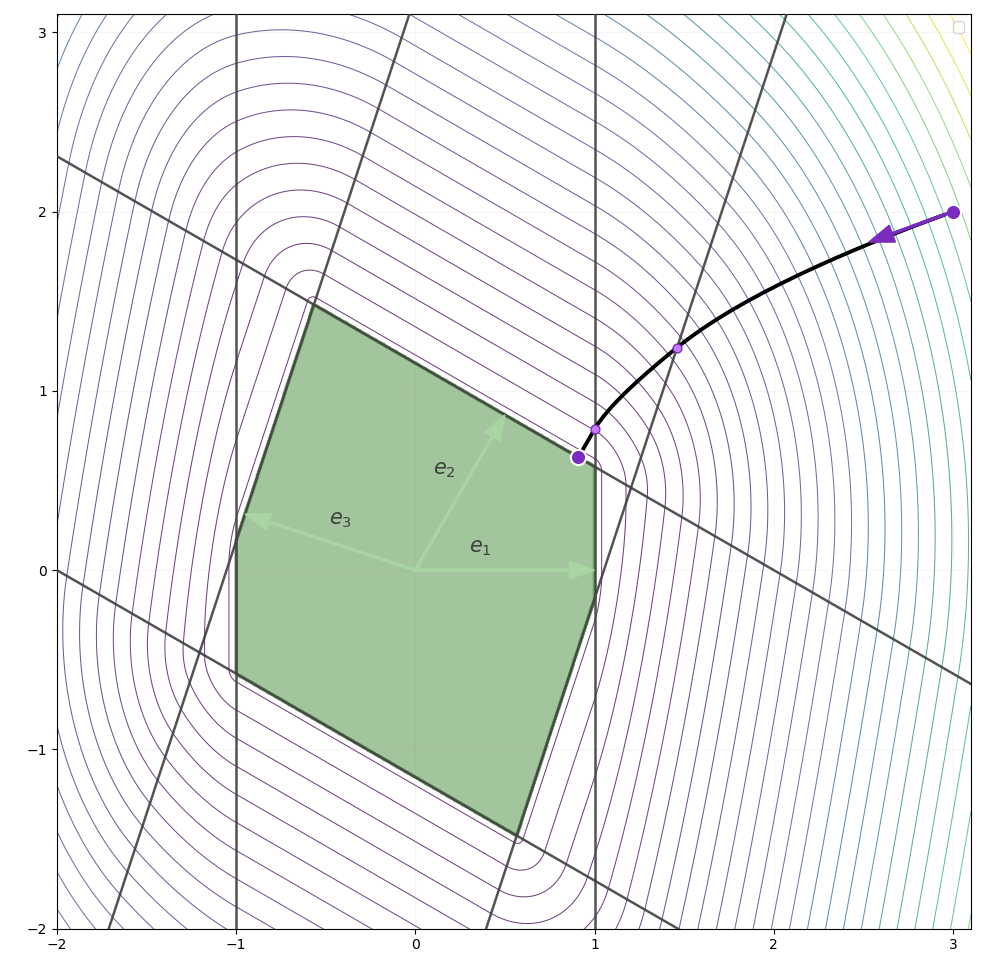}\caption{For a  specific choice of vectors $e_{j}$ and initial conditions, we
observe an evolution where dynamically the number of active slip systems
is reduced, starting from all three, then two, one, and finally zero.
The different regions are separated by the black line. Note that for
the  piecewise affine  system the evolution towards $K$ (green) is
exponentially 
slow. The initial and final point of the evolution as well as the
intersections of the evolution with the different activity regions
is colored in violet. The evolution is orthogonal to the isolines
of ${\calR}_{\mathrm{eff}}^{*}$.\label{fig:GF+Energy}}
\end{figure}

The main result of this paper, Theorem \ref{thm:main}, provides convergence to
solutions of the Cauchy problem
\begin{equation}
\label{actual-gflow}
\partial{\calR}_{\mathrm{eff}}(q'(t))+\partial{\calE}(q(t))\ni0\ 
\Longleftrightarrow\ -q(t)\in\partial{\calR}_{\mathrm{eff}}(q'(t))\ 
\Longleftrightarrow\  q'(t)\in\partial{\calR}_{\mathrm{eff}}^{*}(-q(t)),
\end{equation}
with $q(0)=q_{0}$, where we used that ${\calE}(q)=\frac{1}{2}|q|^{2}$ and 
the Young-Fenchel equivalence  for
the subdifferentials of ${\calR}_{\mathrm{eff}}$ and $\calR_{\mathrm{eff}}^{*}$. Hence,
$q$ evolves according to an Euclidean gradient flow where the driving
functional is ${\calR}_{\mathrm{eff}}^{*}$.  Since ${\cal
  R}_{\mathrm{eff}}^{*}$ is the sum of three  piecewise  smooth
functionals, the evolution equation \eqref{actual-gflow} translates into the
system of ODEs
\[
q'(t)=-\sum_{j=1}^{3}\left(\varphi^{*}\right)'(\langle q(t),e_{j}\rangle)e_{j},\quad q(0)=q_{0}.
\]
This is a  piecewise affine  system that can be solved in 
principle.  It describes the evolution in the directions of
$e_{j}$ with rate given by $-\left(\varphi^{*}\right)'(\langle
q(t),e_{j}\rangle)$, which can be degenerate. In fact, the evolution decreases
${\calR}_{\mathrm{eff}}^{*}$ as long as for some $j$ we have $|\langle
q(t),e_{j}\rangle|>1$, which corresponds to the situation in which the slip
system
$j$ is active (see Figure \ref{fig:GF+Energy}).  The stationary states are
given by the convex set $K=\bigcap_{j=1}^{3}\left\{ q:|\langle
  q,e_{j}\rangle|\leq1\right\} $, the boundary of which is called the
yield surface. 

This example well illustrates the practical advantage of the split-step method
for the construction of time discrete
solutions. 
In particular, we will dwell on the comparison between the \emph{\Alternating
  \Mimis} corresponding to the split-step method, and the \emph{\Joint \Mimis}
for the effective gradient system $(\XX, \calE, \Reff)$ as defined in the
Introduction.
\par
The \emph{\Joint} MM scheme boils down to this: 
For $\tau>0$ we update the discrete solution $q^{k-1}$ to $q^k$ by
solving the minimization problem
\begin{equation}
\label{min-prob}
\underset{x  \in \XX} {\textrm{argmin}}\left\{ 
\tau{\calR}_{\mathrm{eff}}\big( \frac{1}{\tau} x
\big)+{\calE}(q^{k-1} {+} x  )\right\} =  
\underset{x_{j}\in X_{j}}{\textrm{argmin}}\left\{ \tau\sum_{j=1}^{3}
{\calR}_{j}(\tfrac{1}{\tau}x_{j})+{\calE}\big(q^{k-1}+
\sum_{j=1}^{3}x_{j}e_{j}\big) \right\} , 
\end{equation}
where we inserted the explicit expression of ${\calR}_{\mathrm{eff}}$ as an
inf-convolution: indeed, the vector $ \left(x_{1}^k,x_{2}^k,x_{3}^k\right)$
giving rise to the (unique) solution
$q^k = q^{k-1} + \embed 1 x_{1}^k +\embed 2 x_{2}^k + \embed 3 x_{3}^k $ can be
obtained by solving the Euler-Lagrange equation for the minimization problem on
the right-hand side of \eqref{min-prob}. Namely, the triple
$ \left(x_{1}^k,x_{2}^k,x_{3}^k\right)$ solve the following system of
subdifferential inclusions, for each $j\in \{1,2,3\}$:
\begin{equation}
\label{explicit-ODE}
\partial\varphi(\tfrac1\tau  x_j^k  )+\langle e_{j},q^{k-1}+\sum_{j=1}^{3}  x_j^k   e_{j}\rangle\ni0\quad\text{with }\quad\partial\varphi(x)=\begin{cases}
x+1 & x>0\\
x-1 & x<0\\{}
[-1,1] & x=0
\end{cases}.
\end{equation}
 As $\pl \varphi$ has three distinct piecewise affine regimes, the space 
$\ambient=\R^2$ decomposes into 27 regions in which the system is linear,
namely 
\[
\frac1 \tau x_j^k   \pm1 +\langle e_{j},q^{k-1}+\sum_{j=1}^{3} x_j^k
e_{j}\rangle=0 \quad 
\text{or } \quad 0  +\langle e_{j},q^{k-1}+\sum_{j=1}^{3} x_j^k
e_{j}\rangle=0 , 
\]
which indicates the three cases. 
For $\tau>0 $ sufficiently small, one can expect to stay
in the same region as $q^{k-1}$, but in general it is tricky to find $q^k$ if
it crosses one or several boundaries (less active slip systems). 
\par
In contrast,  the split-step method leads to a cheap scalar problem with an
explicit solution.  Indeed, in the \emph{\Alternating} \Mimi scheme, starting
again from $q^{k-1}$, we iteratively solve the minimization problems for each
$j\in \{1,2,3\}$
\[
\underset{ x \in X_{j}}{x_{j}^{k}\in\textrm{argmin}}\left\{ \tau{\calR}_{j}(\tfrac{1}{\tau}x)+{\calE}(q^{k-1+\frac{j-1}{3}}+\embed j x)\right\} , \text{ and then set } q^{k-1+j/3}:=
 \embed j x_{j}^{k}+q^{k-1+\frac{j-1}{3}}.  
\]
 To find a minimizer $x_{j}^{k}$,  we solve  the following Euler-Lagrange equation
\[
  0\in\partial\varphi(\tfrac1\tau x_{j}^{k})+\langle
  e_{j},q^{k-1+\frac{j-1}{3}}+x_{j}^{k} e_{j}\rangle=\partial\varphi(\tfrac
  1\tau x_{j}^{k})+x_{j}^{k}+\langle e_{j},q^{k-1+\frac{j-1}{3}}\rangle,
\]
which has the explicit solution 
\[
  x_{j}^{k}=-\frac{\tau}{\tau+1}\mathrm{sign}(\langle
  e_{j},q^{k-1+\frac{j-1}{3}}\rangle)\left(|\langle
    e_{j},q^{k-1+\frac{j-1}{3}}\rangle|-1\right)_{+}.
\]
Hence, no matrix inversion  and no complicated case-by-case analysis are
 needed.

The advantage of the split-step method becomes even more apparent, when knowing
which and how many slip systems are active.  In particular, we emphasize that,
even in the case not all slip systems are active, the joint method still
requires the inversion of a matrix  and a case-by-case study,  
whereas the split-step method simply excludes the inactive systems from the
iteration.

\section{Functional-analytic setup}\label{s:FunctionalAnalyticSetup}
\subsection{Spaces}
\label{ss:2.1}
We consider two separable reflexive Banach spaces  
 $(\Xj {1},  \norm{\Xj 1}{\cdot})$ and 
$(\Xj {2},  \norm{\Xj 2}{\cdot})$, assuming  that they embed continuously into a larger Banach space
$(\ambient, \norm{\ambient}{\cdot})$ via
the (injective) embedding operators
\[
\embed j \colon \Xj{j} \to \ambient \quad j =1,2.
\]
We emphasize that no density
is assumed.
\par
Moreover, we consider the sum space $\XX$ 
\[
\XX:=\Xj {1}+\Xj {2}=\left\{ y \in \ambient\, | \, \exists\, (x_1,x_2) \in \Xj{1} \ti \Xj{2}\, : \ \embed{1}x_1+ \embed{2}x_2=y  \right\}\,
\]
which we can endow with  the norm 
\[
\|y\|_{\XX}:=\inf\left\{\norm{\Xj 1}{x_1}+\norm{\Xj 2}{x_2} \, | \,  \embed{1}x_1+ \embed{2}x_2=y    \right\} .
\]
Because  the spaces  $\Xj {j}$ are reflexive the $ \inf$ is indeed a minimum. 
It can be shown that $(\XX, \norm{\XX}{\cdot})$ is a Banach space, continuously
embedded into $(\ambient, \norm{\ambient}{\cdot})$. 
\par
By definition the emdedding operators $\embed j \colon \Xj{j} \to \XX$ are bounded with norm $\leq 1$, hence also their adjoints
$\embeds j \colon \XXs \to \Xjs{j}$ have norm $\leq 1$: in fact, we observe that, for $j=1,2$,  for all $\xi \in \XXs$ and $x_j \in \Xj j$ we have 
\[
|\pairing{}{\Xjs{j}}{\embeds{j}\xi}{x_j} | = |\pairing{}{\XX}{\xi}{\embed j {x_j}} | \leq \norm{\XXs}{\xi} \norm{\XX}{\embed j {x_j}} \leq
 \norm{\XXs}{\xi} \norm {\Xj j} {x_j} \,.
\]
In what follows, we will make use of the maps 
\begin{align}
\label{E-map}
& \Esum\colon \Xj1\ti\Xj2 \to \XX,  &&  \Esum(x_1,x_2) = \embed 1{x_1}+\embed 2{x_2}\,,
\\
&
\Esum^* \colon \XXs \to \Xjs1\ti \Xjs2, && \Esum^*(\zeta): = (\embeds 1{\zeta}, \embeds 2{\zeta})\,.
\end{align}
By definition, $\Esum$ is surjective, and, moreover, using a classical fact for linear operators, $\Esum^*$ is injective. Using $\Esum^*$, we provide
a characterization of the dual space $\XX^*$ that we will use in the following. For this, we introduce the following subspaces of $\Xj1\ti\Xj2$ and $\Xjs 1\ti \Xjs 2$, respectively:
\[
\begin{aligned}
&
\kere := \{ (x_1,x_2)\in \Xj1 \ti \Xj2\, | \, \embed1{x_1} + \embed2{x_2} =0
\},
\\
&
\kerort := \{ (\xi_1,\xi_2)\in \Xjs1 \ti \Xjs2\, | \, (\xi_1,\xi_2)|_{\kere} 
=0\}\,.
\end{aligned}
\]
Clearly, $\kere $ and its annihilator $\kerort$ are closed subspaces. It is not hard to see that we have $\Nal(\XXs) \subset
  \mafo{ker}(\Esum)^\perp$. Moreover, using that $\Esum$ is surjective, via the open mapping theorem we  deduce that
\[
\Esum^*(\XX^*) = \kerort,
\]
see e.g. \cite[Thm.\,4.14 \& proof]{RudinFA}.
Since $\Esum^*$ is injective, we conclude that $\Esum^*:\XX^*\to \kerort$ is a linear bijection between Banach spaces with a bounded inverse $\cane:=(\Esum^*)^{-1}:\kerort\to\XX^*$. All in all, we have proved the following result.

\begin{proposition}[Characterization of $\XXs$]
\label{prop:chaaract-XXs}
We have  that 
\begin{equation}
\label{dualXs}
\zeta \in \XXs  \ \Longleftrightarrow \ \exists\,  (\xi_1,\xi_2)\in \kerort\, : \ \zeta =  \cane (\xi_1,\xi_2) \,,
\end{equation}
including the norm equivalence
\begin{equation}
\frac1C \| (\xi_1,\xi_2)\|_{X_1\ti X_2} \leq \|\zeta\|_{\XXs} \leq C \| 
(\xi_1,\xi_2)\|_{X_1\ti X_2}  \quad\text{for all } (\xi_1,\xi_2)\in
\big(\mafo{ker}(\Esum)\big)^\perp . 
\end{equation}
In particular, the space $\XX$ is reflexive.
\end{proposition}
\begin{proof}
The norm equivalence follows from 
the fact that $\Esum^*: \XXs\to X_1^*\ti
X_2^*$ and $\cane:  \big(\mafo{ker}(\Esum)\big)^\perp  \to \XXs$ are bounded linear
operators, namely $\|\zeta\|\leq \|\cane\|\, \|(\xi_1,\xi_2)\|$ and
$\|(\xi_1,\xi_2)\| \leq \| \Esum^*\| \,\|\zeta\|$. 
\par
Now, since $\kerort$  is a closed subspace of the reflexive space $\Xjs 1{\ti}\Xjs 2$, $\kerort$   is reflexive and so is $\XXs = \cane(\kerort)$. Hence, $\XX$ is reflexive. 
\end{proof}

\subsection{Fr\'echet subdifferentials}
\label{ss:Frechet}
Let us now consider 
 a functional $\gene: \XX\to \R_\infty$ (here and throughout, we use the place-holder $\R_\infty: =   ({-}\infty,\infty]$). 
 Let $q \in \mathrm{dom}(\gene)$. 
 We define three set-valued
Fr\'echet sub\-dif\-ferentials at the point $q$ as follows 
\begin{equation}
\label{very-partial-subdifferentials}
\begin{aligned}
&
\pl^{X_\alpha}\gene(q)= \Bigset{\xi_\alpha\in X_\alpha^*}{ \gene(q{+}E_\alpha
  x_\alpha) \geq   \gene(q)+ \langle \xi_\alpha,x_\alpha \rangle_{X_\alpha}  
     + o(\|x_\alpha\|_{X_\alpha}) } \quad \text{for } \alpha \in \{1,2\},
     \\
     &
 \pl_{\XX}\gene(q)= \Bigset{\xi \in\XXs}{ \gene(q{+}x) \geq   \gene(q)+ \langle \xi,x \rangle_{\XX}  
     + o(\|x\|_{\XX}) } \,.        
     \end{aligned}
     \end{equation} 
\begin{remark}
\label{rmk:comparison}
\sl
Clearly  $\pl_{\XX}\gene \colon \XX \rightrightarrows \XXs$ is the usually defined Fr\'echet subdifferential of the functional $\gene\colon \XX \to \R_\infty$, 
whereas the operators $ \pl^{\Xj j }\gene \colon \XX \rightrightarrows \Xjs j$ are a variant of the  standard notion,  as highlighted by our notation, too.   In fact,
we emphasize that in the definition of  the sets 
 $\pl^{\Xj j}\gene (q) \subset \Xjs j $, $j=1,2$,
 while starting from a point $u\in  \mathrm{dom}(\gene) \subset \XX$, we restrict to perturbations of the form $E_j
  (x_k^j)$, with $(x_k^j)_k \subset \Xj j$ converging to $0$. Accordingly, the elements in $\pl^{\Xj j}\gene (q)$ are in the duals $\Xjs j$. 
\end{remark}

As a consequence of definitions \eqref{very-partial-subdifferentials} we have the following relations.
\begin{lemma}[Ordering of subdifferentials]
\label{l:ordering} 
 The three subdifferentials satisfy for all $q \in \mathrm{dom}(\gene)$
\begin{equation}
\label{immediate-inclusion}
E_1^* \pl_{\XX}\gene(q) \subset \pl^{X_1}\gene(q) 
\quad \text{and} \quad 
E_2^* \pl_{\XX}\gene(q) \subset \pl^{X_2}\gene(q) .
\end{equation}
\end{lemma}
\begin{proof} The definition of $\zeta \in \pl_{\XX}\gene(q)$ implies
\[
\gene(q{+}E_1x_1) \geq \gene(q) + \langle \zeta,E_1 x_1\rangle_{\XX} 
 + g(x_1) \text{ with } g(x_1)= o(\| E_1x_1\|_{\XX}) .
\]
Using $\| E_1x_1\|_{\XX} \leq \|  E_1\|_{X_1\to \XX} \| x_1\|_{X_1}$ we
also have $g(x_1) =o(\| x_1\|_{X_1})$ and conclude  
\[
\gene(q{+}E_1x_1) \geq \gene(q) + \langle E_1^*\zeta, x_1\rangle_{X_1} 
 +g(x_1)  =  \gene(q) + \langle E_1^*\zeta, x_1\rangle_{X_1} 
 + o(\| x_1\|_{X_1}).
\]
Thus, we have $E_1^*\zeta\in \pl^{X_1}\gene(q)$ as desired. 

The case $j=2$ is the same, hence \eqref{immediate-inclusion} is established. 
\end{proof}

With \eqref{lifting-condition} below   we introduce a 
condition, and its equivalent reformulations, that lies at the core of our analysis: it relates  the  subdifferentials 
$\pl^{X_j}\gene: \XX \rightrightarrows X_j^*$ and $\pl_{\XX}\gene: \XX \rightrightarrows \XXs$, via  the adjoint operator $\Esum^*: \XXs \to X_1{\ti}X_2$.  
Ultimately, \eqref{lifting-condition}  enforces    \emph{compatibility}  between the driving energy $\calE$ and the functional-analytic properties of the  splitting $\XX= \Xj 1 + \Xj 2$. 
That is why, we will generically refer to \eqref{lifting-condition} as a \emph{compatibility condition} which, in fact, admits  equivalent formulations
highlighting its diverse features. We shall resort to either of them 
whenever more convenient for our analysis. 
\begin{proposition}[Compatibility condition]
\label{prop:CC}
The following conditions at   a given  point $q\in \mafo{dom}(\partial_{\XX} \gene)$ are equivalent:
\begin{equation}
\begin{aligned}
\label{lifting-condition}
&
\mathrm{(GCP)}
&& \Esum^*(\pl_{\XX} \gene(q) )= \pl^{X_1}\gene(q ) {\times} \pl^{X_2}\gene(q),
\\
&
\mathrm{(SEP)}
&&
 \forall\, (\xi_1,\xi_2) \in X_1^*\ti X_2^*, \   \xi_j \in
\pl^{X_j}\gene(q ), \ \exists\,
  \zeta \in \pl_{\XX} \gene(q) 
\text{ s.t.\ } (\xi_1,\xi_2) = \Esum^* \zeta,
\\
&
\mathrm{(SEP')}
&&
 \forall\, (\xi_1,\xi_2) \in \pl^{X_1}\gene(q)\ti
\pl^{X_2}\gene(q): \quad \left\{ \ba{l} \text{ (i) } (\xi_1,\xi_2) \in
  \mafo{ker}(\Esum)^\perp, \\ 
 \text{(ii) } \zeta= \cane(\xi_1,\xi_2) \in \pl_{\XX} \gene(q), 
 \ea 
 \right.
\end{aligned}
\end{equation}
where we recall the linear isomorphism
$\cane: \ker(\Esum)^\perp\to \XX^*$, cf.\ Proposition
\ref{prop:chaaract-XXs}.
\end{proposition}

The first in \eqref{lifting-condition} is to be understood as a
\emph{generalized cross-product condition}, because it states that not only is
$\Esum^*(\pl_{\XX} \gene(q) )$ a subset of
$ \pl^{X_1}\gene(q ) {\times} \pl^{X_2}\gene(q)$, but that it indeed coincides
with the product of the two subdifferentials.
In turn, for the second in \eqref{lifting-condition} we will use the term
\emph{subdifferential extension property} to emphasize that the arbitrary
element $(\xi_1,\xi_2)$ is extended to a (unique) functional $\zeta$ on $\XX$,
in fact via the mapping $\Esum$. Indeed, the third in \eqref{lifting-condition}
highlights that the functional $\zeta$ is unique, because if it exists it must
be given by $\zeta = \cane(\xi_1,\xi_2)$.
\medskip

\noindent
\begin{proof}
  The equivalence between $\mathrm{(GCP)}$ and $\mathrm{(SEP)}$ trivially
  follows from the fact that
  $\Esum^*(\pl_{\XX} \gene(q) )\subset \pl^{X_1}\gene(q ) {\times}
  \pl^{X_2}\gene(q)$ by Lemma \ref{l:ordering}. In turn,
  $\mathrm{(SEP)} \Leftrightarrow \mathrm{(SEP')}$ by virtue of the
  characterization of $\XXs$ provided by \eqref{dualXs}.
\end{proof}

As an immediate consequence of Proposition \ref{prop:CC}, the
compatibility conditions  \eqref{lifting-condition} hold in the simple
situation of differentiable functionals.

\begin{corollary}
\label{corollary:singleton}
Assume that for all $q\in \mafo{dom}(\partial_{\XX} \calE)$ the
subdifferentials $\pl^{X_1}\gene(q )$ and $\pl^{X_2}\gene(q )$ are singletons.
Then, \eqref{lifting-condition} holds.
\end{corollary}
\begin{proof}
It follows from
our assumption
and from inclusions \eqref{immediate-inclusion} that $\partial_{\XX} \calE(q)$ consists of one element, too, and then $\mathrm{(GCP)}$  in  \eqref{lifting-condition} is satisfied.    
\end{proof}
\par
Next, we discuss the validity of the compatibility condition   \eqref{lifting-condition}
 in the following example, featuring a \emph{nonsmooth} energy functional.
\begin{example}\slshape
Consider the space $\XX=\R^2$,  the functional \\
\begin{minipage}[c]{0.49\linewidth}
\[
\gene(q)=\gene(v,w)=\left\{ \ba{cl} |w|-v&\text{for }v\leq 0,\\
\max\{v,|w|\}&\text{for }v\geq 0. \ea\right.
\]
\end{minipage}\hfill
\begin{minipage}[c]{0.4\linewidth}
\begin{tikzpicture}
\draw[thick,->] (-2,0)--(2.5,0) node[below]{$v$};
\draw[thick,->] (0.02,-1.03)--(0.02,1.13) node[left]{$w$};

\foreach \x in {0.3,0.6,0.9} 
\draw[very thick] (-\x,0)--(0,\x)--(\x,\x)--(\x,-\x)--(0,-\x)--(-\x,0);

\draw[fill] (-0.6,0) circle (0.06) ;
\draw[fill] (0.6,0.6) circle (0.06) ;
\node[right]  at (0.9,0.6){$\wt q=(1,1)$};
\node[left]  at (-0.7,0.3){$(-1,0)=\wh q$};
\end{tikzpicture}
\end{minipage}\\
and the two points $\wt  q=(1,1)$ and $\wh q=(-1,0)$.\smallskip

\underline{\emph{Case 1:}} We choose the decomposition $X_1=\R\ti \{0\}$ and
$X_2=\{0\}\ti \R$ with the identical embeddings $E_j=\mafo{id}|_{X_j}$, such
that $\mafo{ker}(\Esum)=\{(0,0)\}$. 
For $q=\wt q=(1,1)$ we find 
\[
\pl^{X_1}\gene(\wt q)=[0,1]\ti\{0\}, \quad 
\pl^{X_2}\gene(\wt q)=\{0\} \ti [0,1], \quad 
\pl_{\XX}\gene(\wt q)=\bigset{(\theta,1{-}\theta) \in \R^2}{\theta\in [0,1]}.
\]
Choosing $\xi_1=(1,0)$ and $\xi_2=(0,1)$ we see that $\mathrm{(SEP')}$ does not
hold: indeed, because of $\mafo{ker}(\Esum)^\perp=\{(0,0)\}$ condition (i) is
true, but (ii) is false, since
$\cane(\xi_1,\xi_2)=\xi_1+\xi_2=(1,1)\not\in \pl_{\XX}\gene(q)$.  Hence,
\eqref{lifting-condition} fails.

For the point $q=\wh q=(-1,0)$ we find 
\[
\pl^{X_1}\gene(\wh q)=\{(-1,0)\}, \quad 
\pl^{X_2}\gene(\wh q)=\{0\} \ti [-1,1], \quad 
\pl_{\XX}\gene(\wh q)=\bigset{(-1,\theta) }{\theta\in [-1,1]}.
\]
Hence, for $q=\wh q$ the  $\mathrm{(GCP)}$ condition    holds, whence \eqref{lifting-condition}. 
\smallskip

\underline{\emph{Case 2:}}  We choose the decomposition  $X_1=\R\ti \{0\}$ and 
 $X_2=\R^2 =\XX= \ambient$  with the identical embeddings $E_j=\mafo{id}|_{X_j}$. Now, 
with $u_j=(v_j,w_j)\in \R^2$ we find the nontrivial kernel
$\mafo{ker}(\Esum)=\bigset{(u_1,u_2)\in X_1\ti X_2}{ v_1{+}v_2=0, \ w_1=0 }$. 

With $\xi_j = (\lambda_j,\mu_j)\in \XXs= \R^2$ the annihilator takes the
form 
\[
\mafo{ker}(\Esum)^\perp = \bigset{(\xi_1,\xi_2)\in X_1^*\ti X^*_2}{ \lambda_1=\lambda_2}.
\]
At the point $q=\wt q$ we can choose
$\xi_1=(\gamma,0) \in \pl^{X_1} \gene(\wt q)$ and
$\xi_2=(\theta,1{-}\theta) \in \pl^{X_2} \gene(\wt q)=\pl_{\XX}\gene(\wt q) $
with $\theta,\gamma\in [0,1]$. Thus, we see that
$(\xi_1,\xi_2) \in \mafo{ker}(\Esum)^\perp$ if and only if $ \theta=\gamma$. Hence, the compatibility condition  fails because (i) in  $\mathrm{(SEP')}$    fails in general.

At the point $q=\wh q=(-1,0)$ we have $\xi_1=(-1,0)$ and can choose
$\xi_2=(-1,\rho)$ with $|\rho|\leq 1$. Thus, condition (i) in   $\mathrm{(SEP')}$   always holds
and hence   \eqref{lifting-condition} holds as $\cane(\xi_1,\xi_2)=\xi_2$ because of $X_2=\XX$.  
\end{example}

\subsection{ \emph{Hierarchical},  \emph{block}   and  \emph{overlapping} structures}
\label{ss:hier+block}
In this section we explore three model cases (as well as the combination of the
first two), that fit into the functional-analytic framework of Section
\ref{ss:2.1}; in particular, within each of them we discuss the validity of the
compatibility condition \eqref{lifting-condition}.

\subsubsection*{Hierarchical structures}
We consider the case in which  there is an  ordering (i.e., a `hierarchy')   between the two spaces $\Xj1$ and $\Xj2$, in the sense that there exists a 
\begin{equation}
\label{cont+dense}
\text{continuous and dense embedding } \iota \colon \Xj1 \to \Xj2\,.
\end{equation}
Then, $\ambient = \Xj2$ and $\XX = \Xj2$ as well. Therefore,
for the embedding $\embed 1 \colon \Xj1 \to \XX$ we may choose $\embed 1 = \iota$, whereas we clearly have $\embed 2 = \mathrm{id}$ and 
\begin{equation}
\label{NalforHier}
\Nal \colon \XXs \to \Xjs1\ti\Xjs2, \qquad 
\Nal(\zeta): = (\iota^*(\zeta), \zeta).
\end{equation} 
We immediately have 
\[
\kere = \{(x_1,x_2)\in  \Xj1 \ti \Xj2\, | \,   x_2 =-\iota (x_1) \}\,
\]
and $(\xi_1,\xi_2) \in \kerort$ if and only if for all $x_1 \in \Xj 1$
\[
0=\pairing{}{\Xj1}{\xi_1}{x_1} + \pairing{}{\Xj2}{\xi_2}{{-}\iota (x_1)}  = \pairing{}{\Xj1}{\xi_1}{x_1} - \pairing{}{\Xj1}{\iota^*( \xi_2)}{x_1} \,,
\]
so that 
\[
\kerort = \{(\xi_1,\xi_2)\in  \Xjs1 \ti \Xjs2\, | \,   \xi_1 =\iota^* (\xi_2) \}\,.
\]
We gain insight into $\XXs$ by means of the characterization of $\XX^*$ from \eqref{dualXs}. Indeed, $\zeta \in \XXs$ if and only if 
$\zeta = \cane(\iota^* (\xi_2) , \xi_2)$ for some $\xi_2 \in \Xjs2$, and we 
have for all $y = \embed 1 {x_1}+ \embed 2 {x_2}$
\[
\pairing{}{\XXs}{\zeta}{y} = \pairing{}{\XXs}{\cane(\iota^* (\xi_2) , \xi_2)}{y}  = 
\pairing{}{\Xj1}{\iota^* (\xi_2) }{x_1} + \pairing{}{\Xj2}{\xi_2 }{x_2}  = \pairing{}{\Xj2}{\xi_2 }{\iota(x_1){+}x_2} =   
 \pairing{}{\Xj2}{\xi_2 }{y} \,.
\]
\par
Furthermore, note that 
the first of \eqref{immediate-inclusion} translates into 
\begin{equation}
\label{inclusion-subdiffs}
\iota^*(\pl^{\Xj2} \gene (q)) \subset \pl^{\Xj1} \gene (q) \quad \text{for all } q \in \mathrm{dom}(\gene). 
\end{equation}
As a consequence of Proposition \ref{prop:CC} we have the following
\begin{corollary}[The compatibility condition for hierarchical structures] 
\label{compat-hier}
In the \\  setup of \eqref{cont+dense}, a functional 
$\gene: \XX \to \R_\infty$ satisfies the compatibility condition \eqref{lifting-condition} 
at   a given  point $q\in \mafo{dom}(\partial_{\XX} \gene)$   
if and only if 
\begin{equation}
\label{charact-cc-hier}
\text{$\iota^*(\pl^{\Xj2} \gene (q)) = \pl^{\Xj1} \gene (q) $ is a singleton.}
\end{equation}
\end{corollary}
\begin{proof}
Because of \eqref{NalforHier}, $\mathrm{(SEP)}$ in  \eqref{lifting-condition}
 rephrases as 
\[
\forall\, (\xi_1,\xi_2) \in  \pl^{\Xj1} \gene (q)\ti \pl^{\Xj2} \gene (q) \text{ there exists }  \zeta \in \pl^{\Xj2} \gene (q)  \, : \ \begin{cases}
\iota^*(\zeta) = \xi_1,
\\
\zeta = \xi_2\,.
\end{cases}
\]
Therefore, each element
$(\xi_1,\xi_2) \in \pl^{\Xj1} \gene (q)\ti \pl^{\Xj2} \gene (q)$ must be of the
form $(\iota^*(\xi_2),\xi_2)$. Clearly, this yields
$\iota^*(\pl^{\Xj2} \gene (q)) = \pl^{\Xj1} \gene (q)$. Now, suppose that 
$\pl^{\Xj2} \gene (q) \neq\emptyset$: observe that 
for every $\xi_2$ and $\tilde\xi_2$ in $ \pl^{\Xj2} \gene (q)$, there must
hold $(\iota^*(\tilde{\xi}_2),\xi_2) =(\iota^*(\xi_2),\xi_2) $.  As $\iota$
is dense, $\iota^*:X_2^*\to X_1^*$ is injective,  and hence $\xi_2$ and $\tilde\xi_2$ must coincide. Therefore, 
$\pl^{\Xj2} \gene (q) $ must be a singleton, and \eqref{charact-cc-hier} follows. 
\end{proof}

\subsubsection*{Block structures}
 For several generalized gradient systems occurring in phase-field  and solid mechanics models  the state variable  is a vector, namely
\[
q= \binom uz \in \bls{U} \ti \bls{Z}
\]
with $\bls U$ and $\bls Z$  (separable,  reflexive)  Banach spaces, and, accordingly, one has a rate vector  $q'= (u',z')^\top$. 
This setup can be recast in the frame of Section \ref{ss:2.1} by choosing the
spaces and embedding operators in this way
\begin{equation}
\label{setup-block}
\begin{aligned}
& 
\Xj1 := \bls{U} \quad  \Xj2 :=\bls{Z}, \quad   \ambient = \bls{U}\ti \bls Z, \qquad  \left\{
\begin{array}{lll}
E_1: \Xj1 \to \ambient & u \mapsto (u,0),
\\
E_2: \Xj2 \to \ambient & z \mapsto (0,z),
\end{array}
\right.
\end{aligned}
\end{equation}
so that 
$\XX = \ambient = \bls{U}\ti \bls Z$.  
\par 
Let us now retrieve the characterization of $\XXs=\bls{U}^*\ti \bls{Z}^*$ provided by \eqref{dualXs}. Indeed,
\[
\kere = \{ (u,z) \in \Xj1\ti\Xj 2\, | \, E_1  (u) + E_2(z) = (0,0) \}  
= \{(0,0)\}
\]
so that 
\[
\kerort = \Xjs1\ti\Xjs 2 =   \bls{U}^*\ti   \bls{Z}^* \,.  
 \]
 The isomorphism 
 $\cane \colon \kerort \to \XXs$ is defined, for pairs $(\xi_1,\xi_2) \in \kerort$, by 
 \[
 \pairing{}{\XXs}{\cane(\xi_1,\xi_2)}{(u,z)} = \pairing{}{\bls{U}}{\xi_1}{u} + \pairing{}{\bls{Z}}{\xi_2}{z}\,.
 \]
\par
 It is immediate to check  that, for a given $\gene: \XX \to \R_\infty$, 
for every $\bar{q}=(\bar{u},\bar{z}) \in \XX $ the subdifferentials  $\partial^{\Xj j} \gene (\bar{u},\bar{z}) \subset \Xjs j$ involve the `partial' Fr\'echet subdifferentials of $\gene$ w.r.t. its variables.
Namely, 
\[
\partial^{\Xj 1} \gene (\bar{u},\bar{z}) = \partial_u  \gene (\bar{u},\bar{z}), \qquad 
\partial^{\Xj 2} \gene (\bar{u},\bar{z}) = \partial_z  \gene (\bar{u},\bar{z})   
\]
with $\partial_u  \gene (\bar{u},\bar{z}) \subset \bls{U}^*$ the Fr\'echet subdifferential of $ u\mapsto \gene 
 (u,\bar{z})$   at $ u = \bar u$ and analogously for $\partial_z  \gene (\bar{u},\bar{z}) \subset \bls{Z}^* $.  In this context,
 condition \eqref{lifting-condition} admits the following characterization.
 \begin{corollary}[The compatibility condition for block structures]
 \label{compat-block}
 In the setup of \eqref{setup-block}, a functional 
$\gene: \XX \to \R_\infty$ satisfies the compatibility condition \eqref{lifting-condition}  at some $(u,z) \in \mathrm{dom}(\gene)$ if and only if 
\begin{equation}
\label{char-cc-block}
\partial_{\bls{U}\ti\bls{Z}}\gene (u,z) = \partial_u  \gene (u,z) {\times} \partial_z  \gene (u,z)\,.
\end{equation}
\end{corollary}
Indeed, 
\eqref{char-cc-block} is the ``\emph{cross-product condition}'' under which,  in \cite{Mielke-Rossi-Stephan}, convergence of the time-splitting scheme was proved for
systems with a block structure.  
\smallskip

\par
\noindent
\begin{proof}
In the present setup,  $\Esum^*: \XXs =\bls{U}^*\ti\bls{Z}^*   \to \Xjs 1 \ti \Xjs 2=\bls{U}^*\ti\bls{Z}^* $   is the identity operator.  
 The $\mathrm{(GCP)}$ condition in  \eqref{lifting-condition}, at a given $q=(u,z) \in \mathrm{dom}(\gene)$,  thus reduces to
\[
\forall\, (\xi_1,\xi_2) \in   \partial_u  \gene (u,z)  \ti \partial_z  \gene (u,z)   \ \ \exists\,  (\eta,\zeta) \in \partial^{\bls{U}\ti\bls{Z}}\gene (u,z) \, : \ \begin{cases}
\eta = \xi_1,
\\
\zeta = \xi_2\,,
\end{cases}
\]
which amounts to having that 
$
 \partial_u  \gene (u,z) {\times} \partial_z  \gene (u,z)  \subset  \partial_{\bls{U}\ti\bls{Z}}\gene (u,z)\,.
$
Since the converse inclusion is always true, we conclude the  equivalence between \eqref{lifting-condition}  and \eqref{char-cc-block}. 
\end{proof} 

\subsubsection*{Generalized block structures}
In addition to the previously considered spaces $\bls{U}$ and $\bls{Z}$, we are given a third (separable, reflexive) space
$\bls{V}$ such that 
\[
 \bls{U} \subset \bls{V}  \text{ with continuous and dense embedding } \iota \colon \bls{U} \to \bls{V}\,.
\]
We introduce the functional-analytic setup for modeling two gradient systems with the following properties: the first is described by a single state variable
$u \in  \bls{U} $, while the second has a block structure in the spaces $ \bls{V}$ and $ \bls{Z} $.   Hence, 
in this case we set
\begin{equation}
\label{gen-bl-str}
\Xj1 = \bls{U}  \quad \Xj2 =  \bls{V}  \ti \bls{Z} , \quad  \ambient = \bls{V}  \ti \bls{Z} \qquad \text{with } \left\{
\begin{array}{lll}
E_1: \Xj1 \to \ambient & u \mapsto(\iota(u),0),
\\
E_2: \Xj2 \to \ambient & (v,z) \mapsto (v,z),
\end{array}
\right.
\end{equation}
so that   $\XXs =  \ambient ^*= \bls{V}^*  \ti \bls{Z}^*$ and 

\begin{equation}
\label{adjoint-e-genbl}
\bbE^*\colon \XXs\to \Xjs1\ti\Xjs2 \text{ is given by } \bbE^*(\eta,\zeta) = \binom{\iota^*(\eta)}{(\eta,\zeta)}\,.  
\end{equation}
We have 
\[
\begin{aligned}
\kere  & = \{( u, (v,z) )  \in \Xj1\ti \Xj2\, | \, (\iota(u), 0) + (v,z)  = (0,0)  \}
\\
& = \{ ( u, (v,z) )   \in \Xj1\ti \Xj2\, | \, v = -\iota(u), \ z =0 \}\,,
\end{aligned}
\]
with annihilator 
\[
\begin{aligned}
 \kerort  & = \{ (  \eta_1,  (\eta_2, \zeta_2)) \in \Xjs1\ti \Xjs2\, | \, \pairing{}{\bls U}{\eta_1}{u}   
+  \pairing{}{\bls V}{\eta_2}{{-}\iota(u)} +     \pairing{}{\bls Z}{\zeta_2}{0} =0 \ \forall\,u \in \bls U\}
\\
& = \{ (  \eta_1,  (\eta_2, \zeta_2)) \in \Xjs1\ti \Xjs2\, | \,  \eta_1= \iota^*(\eta_2) \}\,.
\end{aligned}
\]
In this case, the isomorphism $\cane\colon \kerort \to \XXs$ is defined, at all $(v,z) \in \XX$
 (which we rewrite as $(v,z) =  \embed 1(u)   +  \embed 2(v{-}\iota(u),z)  $), by 
 \[
 \begin{aligned}
 &  \pairing{}{\XXs}{\cane( \iota^*(\eta_2) , (\eta_2, \zeta_2))}{(v,z)} 
 \\
  &   =  \pairing{}{\Xj1}{\iota^*(\eta_2)}{u} + \pairing{}{\Xj2}{ (\eta_2, \zeta_2)}{(v{-}\iota(u),z)}
 \\ & = \pairing{}{\bls{U}}{\iota^*(\eta_2)}{u} + \pairing{}{\bls{V}}{\eta_2}{v{-}\iota(u)} +   \pairing{}{\bls{V}}{\zeta_2}{z} =   \pairing{}{\bls{V}}{\eta_2}{v} + \pairing{}{\bls{V}}{\zeta_2}{z} \,.
 \end{aligned}
 \]
\par
 For a given $\gene : \XX \to \R_\infty$, we have 
\[
\partial^{\Xj 1} \gene (u,z) = \partial_u^{\bls{U}}  \gene (u,z),   
 \qquad 
\partial^{\Xj 2} \gene (u,z) =\partial_{\bls{V}\ti\bls{Z}} \gene (u,z)  \,,
\]
where $\partial_u^{\bls{U}}  \gene(\cdot,z)$ denotes the  `partial' subdifferential of the mapping $\gene(\cdot,z)$ w.r.t.\ $\norm{\bls U}{\cdot}$; likewise, we will use the notation 
$\partial_v^{\bls{V}}  \gene(\cdot,z)$, and observe that 
$
\iota^*(\partial_v^{\bls{V}}  \gene(u,z)) \subset \partial_u^{\bls{U}}  \gene(u,z).
$
In this case,  \eqref{lifting-condition}  is characterized by a combination of conditions \eqref{charact-cc-hier} and \eqref{char-cc-block}. 
 \begin{corollary}[The compatibility condition for  generalized block structures]
 \label{compat-block-gen}
 In the setup of \eqref{gen-bl-str}, a functional 
$\gene: \XX \to \R_\infty$ satisfies the compatibility condition \eqref{lifting-condition} at some 
$(u,z)  \in  \mathrm{dom}( \pl^{\Xj1} \gene)=  \mathrm{dom}( \pl^{\Xj2} \gene)$ if and only if 
\begin{equation}
\label{char-cc-gen-block}
\begin{cases}
\iota^*( \partial_u^{\bls{V}} \gene (u,z) )= \partial_u^{\bls{U}} \gene (u,z) \text{ is a singleton }
\\
 \text{ $\partial_{\bls{V}\ti\bls{Z}}\gene (u,z) = \partial_u^{\bls{V}}  \gene (u,z) {\times} \partial_z^{\bls{Z}}  \gene (u,z)$}
 \end{cases} 
\end{equation}
\end{corollary}
\begin{proof}
Because of \eqref{adjoint-e-genbl}, 
$\mathrm{(SEP)}$ in \eqref{lifting-condition} reformulates as 
\[
\left.
\begin{array}{rr}
\forall\,  \xi_1=\eta_1   \in \partial^{\Xj 1} \gene (u,z) 
\\
\forall\, \xi_2=(\eta_2,\zeta_2)\in \partial^{\Xj 2} \gene (u,z) 
\end{array}
\right\}
\ \exists\, (\eta,\zeta) \in \partial_{\bls{V}\ti\bls{Z}} \gene (u,z)  \text{ such that } \begin{cases}
\eta_1 = \iota^*(\eta),
\\
(\eta_2,\zeta_2)=(\eta,\zeta)
\end{cases}\,.
\]
Thus, 
 it is immediate to conclude that  \eqref{lifting-condition}  is equivalent to \eqref{char-cc-gen-block}.
\end{proof}
\nc
\normalsize

\subsubsection*{Overlapping structures}
We again consider  three (separable, reflexive) spaces
$\bls{U},\, \bls{V}, $ and $\bls{Z}$,  and two generalized  gradient systems  each of whose dissipation mechanisms 
depends on only two of the components of the rate vector  $ q' = (u', v',  z')^\top$, indeed with an overlapping dependence on $u'$. 
This setup fits in our abstract framework upon choosing 
\begin{equation}
\label{overlap-str}
 \Xj1 := \bls{U} \ti \bls{V},   \  \Xj2 :=   \bls{U}  \ti \bls{Z}, \ \ambient :=
\bls{U} \ti \bls{V} \ti \bls{Z}, \quad 
\left\{ 
\begin{array}{lll}
\displaystyle \embed 1 \colon \Xj1 \to \ambient & \embed 1(u,v) = (u,v,0), 
\\
\displaystyle \embed 2 \colon \Xj2 \to  \ambient & \embed 2(u,z) = (u,0,z),
\end{array}
\right.
\end{equation}
so that $\XX = \ambient = \bls{U} \ti \bls{V} \ti \bls{Z}$. 
Thus, 
\begin{equation}
\label{adjoint-e-overlap}
\bbE^*\colon \XXs\to \Xjs1\ti\Xjs2 \text{ is given by }  \bbE^*(\eta,\omega,\zeta) = \binom{(\eta,\omega)}{(\eta, \zeta)}\,.  
\end{equation}
We have 
\[
\begin{aligned}
\kere  & = \{  ((u_1,v_1), (u_2,z_2))   \in \Xj1\ti \Xj2\, | \,  (u_1{+}u_2,v_1,z_1) = (0,0,0) \}
\\
& = \{ ((u,0), ({-}u,0))   \, | \,  u\in \bls{U} \}
\end{aligned}
\]
with annihilator 
\[
\begin{aligned}
 \kerort  & = \{   ( (\eta_1, \omega), (\eta_2, \zeta))  \in \Xjs1\ti \Xjs2\, | \, \pairing{}{\bls U}{\eta_1}{u}  - \pairing{}{\bls U}{\eta_2}{u}   
+  \pairing{}{\bls V}{\omega}{0} +     \pairing{}{\bls Z}{\zeta}{0} =0 \ \forall\,u \in \bls U\}
\\
& =\{  ( (\eta_1, \omega), (\eta_2, \zeta))   \in \Xjs1\ti \Xjs2\, | \, \ \eta_1=\eta_2 \in \bls{U}^*, \,  \omega \in \bls{V}^*,\, \zeta \in 
\bls{Z}^*  \}
\,.  
\end{aligned}
\]
In this case, the isomorphism $\cane\colon \kerort \to \XXs$ is defined, 
for all  $ ( (\eta_1, \omega), (\eta_2, \zeta)) $   with $\eta_1=\eta_2\doteq \eta$, by 
 \[
 \begin{aligned}
 \pairing{}{\XXs}{ \cane( 
(\eta_1, \omega), (\eta_2, \zeta) )}{(u,v,z)} 
  &  =  \pairing{}{\Xj1}{(\eta, \omega)}{(u,v)} + \pairing{}{\Xj2}{ (\eta,\zeta)}{(u,z)} 
 \\ & = \pairing{}{\bls{U}}{\eta}{u} + \pairing{}{\bls{V}}{\omega}{v} +  \pairing{}{\bls{Z}}{\zeta}{z} 
 \,.
 \end{aligned}
 \]
\par
For a given $\gene : \XX \to \R_\infty$, we have 
\begin{equation}
\label{combined-partials}
\begin{cases}
\partial^{\Xj 1} \gene (u,v, z) = \partial_{(u,v)}^{\bls{U}\ti \bls{V}}  \gene (u,v,z), 
 \\
\partial^{\Xj 2} \gene (u,v,z) =   \partial_{(u,z)}^{\bls{U}\ti \bls{Z}}  \gene (u,v,z) 
\end{cases}
\end{equation}
where $\partial_{(u,v)}^{\bls{U}\ti \bls{V}}   \gene(\cdot,\cdot,z) : \bls{U}\ti \bls{V} 
\rightrightarrows \bls{U}^*\ti \bls{V}^*$ denotes the  `partial'  Fr\'echet subdifferential of the mapping $(u,v)\mapsto \gene(u,v,z)$ 
and $\partial_{(u,z)}^{\bls{U}\ti \bls{Z}}   \gene(\cdot,v,\cdot) : \bls{U}\ti \bls{Z} 
\rightrightarrows \bls{U}^*\ti \bls{Z}^*$ denotes the  `partial'  Fr\'echet subdifferential of the mapping $(u,z)\mapsto \gene(u,v,z)$. 
Condition  \eqref{lifting-condition} is characterized by \eqref{char-cc-overlap} below. 
 \begin{corollary}[The compatibility condition for  overlapping structures]
 \label{compat-block-olap}
 In the setup of \eqref{overlap-str}, 
$\gene: \XX \to \R_\infty$ satisfies the compatibility condition \eqref{lifting-condition}
at some $q\in  \mathrm{dom}( \pl_{\bls U\ti \bls V\ti \bls Z} \gene) \subset \XX$  
 if and only if 
 the Fr\'echet subdifferential
$\partial_{\bls{U}\ti \bls{V}\ti\bls{Z}} \gene (q)$ and 
the `partial'  Fr\'echet subdifferentials
$\partial_{(u,v)}^{\bls{U}\ti \bls{V}} \gene (q)$, 
$\partial_{(u,z)}^{\bls{U}\ti \bls{Z}} \gene (q)$ have the following structure:
\begin{equation}
\label{char-cc-overlap}
\exists\, \eta_q\in \bls{U}^*, \ 
\ S_q^{\bls{X}} \subset \bls{X}^*, \bls{X}\in \{ \bls{V}, \bls{Z} \}, \ \text{such that } \ 
\left\{
\begin{array}{lll}
\displaystyle 
\partial_{\bls{U}\ti \bls{V}\ti\bls{Z}} \gene (q) &= \{\eta_q\}\ti  S_q^{\bls{V}}  \ti S_q^{\bls{Z}},
\medskip
\\
\displaystyle 
\partial_{(u,v)}^{\bls{U}\ti \bls{V}} \gene (q) & = \{\eta_q\}\ti  S_q^{\bls{V}},
\medskip
\\
\displaystyle 
\partial_{(u,z)}^{\bls{U}\ti \bls{Z}} \gene (q)  &  = \{\eta_q\}\ti  S_q^{\bls{Z}}.
\end{array}
\right.
\end{equation}
\end{corollary}
\begin{proof}
Within this proof, with slight abuse of notation  we will denote by the same symbol the projections
$
\pi_{\bls{U}^*}: \bls{U}^*\ti \bls{V}^*\ti \bls{Z}^* \to \bls{U}^* $   and 
$ \pi_{\bls{U}^*}: \bls{U}^*\ti \bls{V}^* \to \bls{U}^*$, $   \pi_{\bls{U}^*}: \bls{U}^*\ti \bls{Z}^* \to \bls{U}^*$. 
First of all, 
in view of  of \eqref{adjoint-e-overlap}, 
$\mathrm{(SEP)}$ in \eqref{lifting-condition} reformulates as 
\[
\left.
\begin{array}{rr}
 \forall\, \xi_1=(\eta_1,\omega_1)\in \partial^{\Xj 1} \gene (q)   
\\
\forall\, \xi_2=(\eta_2,\zeta_2)\in \partial^{\Xj 2} \gene (q)   
\end{array}
\right\}
\ \exists ! \,  (\eta,\omega, \zeta) \in \partial_{\bls{U}\ti \bls{V}\ti\bls{Z}} \gene (q)   \text{ such that } \begin{cases}
\eta_1 = \eta, \ \omega_1 = \omega
\\
\eta_2=\eta, \ \zeta_2=\zeta
\end{cases}\,.
\]
Therefore, we immediately conclude that 
$\pi_{\bls{U}^*}
(\partial^{\Xj 1} \gene (q) ) =\pi_{\bls{U}^*}( \partial^{\Xj 2} \gene (q)  )$
 is a singleton $\{ \eta_q\}$, and the same holds for 
 $
\pi_{\bls{U}^*}( \partial_{(u,v)}^{\bls{U}\ti \bls{V}} \gene (q)) = \pi_{\bls{U}^*}(\partial_{(u,z)}^{\bls{U}\ti \bls{Z}} \gene (q)) $
 in view of \eqref{combined-partials}. 
Since we indeed have 
$\pi_{\bls{U}^*}(\Esum^*(\partial_{\bls{U}\ti \bls{V}\ti\bls{Z}} \gene) (q)) = \pi_{\bls{U}^*}
(\partial^{\Xj 1} \gene (q)) \ti  \pi_{\bls{U}^*}( \partial^{\Xj 2} \gene (q))$, it is immediate to conclude that 
$\pi_{\bls{U}^*}(\partial_{\bls{U}\ti \bls{V}\ti\bls{Z}} \gene (q))  = \{ \eta_q\}$, whence the first of \eqref{char-cc-overlap}.
\par
Then, we clearly have
$
\partial_{(u,v)}^{\bls{U}\ti \bls{V}} \gene (q) = \{\eta_q\}\ti  S_q^{\bls{V}}
$
and $
\partial_{(u,z)}^{\bls{U}\ti \bls{Z}} \gene (q) = \{\eta_q\}\ti  S_q^{\bls{Z}}
$
for two sets $S_q^{\bls{V}}\subset \bls{V}^*$ and $S_q^{\bls{Z}}\subset \bls{Z}^*$. 
In turn, 
we conclude that $\partial_{\bls{U}\ti \bls{V}\ti\bls{Z}} \gene (q) =  \{\eta_q\}\ti  S_q^{\bls{V} \ti \bls{Z}}$ for some 
$ S_q^{\bls{V} \ti \bls{Z}}\subset \bls{V}^*\ti  \bls{Z}^*$. 
Taking into account \eqref{combined-partials}
and that 
$\bbE^* (\partial_{\bls{U}\ti \bls{V}\ti\bls{Z}} \gene (q) ) = \partial^{X_1}\gene (q)\ti \partial^{X_2}\gene (q)$, we infer that 
$S_q^{\bls{V} \ti \bls{Z}}$ must indeed coincide with $ S_q^{\bls{V}} \ti S_q^{\bls{Z}}$.  Thus, 
\eqref{char-cc-overlap} follows.
\end{proof}
\begin{remark}
\label{non-product-subdifferentials}
\sl
In this general framework, we cannot improve \eqref{char-cc-overlap}  to a more explicit representation where the sets 
$S_q^{\bls{V}}$ and $S_q^{\bls{Z}}$ are identified with the partial subdifferentials 
$\partial_{v}^{\bls{V}} \gene (q)$ and $\partial_{z}^{\bls{Z}} \gene (q)$. We would be able to conclude that  if 
it were true that
$ \pi_{\bls{X}^*}( \partial_{(u,x)}^{\bls{U}\ti \bls{X}} \gene (q))  = \partial_{x}^{\bls{X}^*} \gene (q)$ 
for $x\in \{v,z\}$, $ \bls{X} \in \{ \bls{V}, \bls{Z}\}$, and $ \pi_{\bls X^*} : \bls{U}^*\ti \bls{X}^* \to \bls{X}^*$ the projection operator,
but this  false, in general, as the following  counterexample shows. 
Let $\gene :\R^2\to [0,+\infty)$ be defined 
\[
\gene (u,v) =
\left\{
\begin{array}{ll}
|v| & \text{if } |u| <|v|
\\
0 & \text{otherwise}. 
\end{array} 
\right.
\]
and choose $q=(0,0)$. In this case,
the `partial' Fr\'echet subdifferential w.r.t.\ the variable $v$ is 
 $\partial_v  \gene (0,0) = [-1,1]$, whereas
$\partial_{(u,v)} \gene (0,0) =\{(0,0)\}$, so that 
$\pi_{\bls V}(\partial_{(u,v)} \gene (0,0)) \subsetneq \partial_v  \gene (0,0)$.
\end{remark}

\nc

\section{Convergence of the time-splitting scheme}
\label{se:ConvergenceSplit}

\subsection{Assumptions}
\label{ss:4.1}
In what follows, we will work under the following
\begin{hypothesis}[Functional setup and dissipation potentials]
\label{h:3.0}
Let
 $(\Xj {1},  \norm{\Xj 1}{\cdot})$ and 
$(\Xj {2},  \norm{\Xj 2}{\cdot})$
be two separable reflexive  spaces, with 
(injective) embedding operators
$
\embed j \colon \Xj{j} \to \ambient $, $j=1,2$, into a third space
 $(\ambient, \norm{\ambient}{\cdot})$. 
\par
On $\Xj {j}$ we consider two dissipation potentials $\mathcal{R}_{j}:\Xj {j}\to[0,\infty[$ satisfying \eqref{diss-intro}. 
\end{hypothesis}

\subsubsection*{Energy}
We now settle our standing assumptions on the  time-dependent energy functional.  Let us mention in advance that the lower semicontinuity, power-control and closedness 
of subdifferential
required in Hypotheses \ref{h:3.1}, \ref{h:3.2}, and \ref{h:closedness} below, 
which are by now standard within the variational approach to gradient systems, involve the
behavior of $\calE(t,\cdot)$ and $\partial_{\XX} \calE(t,\cdot)$ w.r.t.\ the 
the weak topology of the sum space 
$\XX$. It is the  additional  \emph{compatibility condition}  of Hypothesis \ref{h:lifting}  that keeps track of the interplay of the two spaces $\Xj 1$ and $\Xj 2$.

\begin{hypothesis}[Time-differentiability and power control]
\label{h:3.1}
The functional \\ $\calE\colon [0,T]\ti\XX \to \R_\infty$ has proper domain $[0,T]{\ti}\dome$, with $\dome \subset \XX$, and it is bounded from below 
\begin{subequations}
\begin{equation}
\label{bound-below}
\exists\, C_0 >0 \ \forall\, (t,q) \in [0,T]\ti \dome \, :  
\quad \calE(t,q) \geq C_0\,.
\end{equation}
Moreover, for every $q\in \XX$ the function $t\mapsto \calE(t,q)$ is
differentiable and
\end{subequations}
\begin{equation}
\label{power-control}
\exists\, \CP>0 \ \ \forall\, (t,q) \in [0,T]\ti \dome \, :  
\quad |\partial_t \calE(t,q)| \leq \CP \calE(t,q)\,.
\end{equation}
\end{hypothesis}
Observe that, indeed, it is not restrictive to assume \eqref{bound-below} with
a \emph{strictly} positive constant, as one may always reduce to that case by
adding a positive constant. 
In view of the above power-control condition, it is meaningful to
introduce the functional
\[
\glen \colon \dome \to [0,\infty) \qquad \glen(q):= \sup_{t\in[0,T]}\ene tq\,.
\]
Indeed, by \eqref{power-control} and Gr\"{o}nwall's lemma, there holds
\begin{equation}
\label{glob-en-bound}
\glen(q)\leq \exp(\CP T) \ene tq \qquad\text{for all } (t,q)\in [0,T]\ti\dome\,.
\end{equation}
Therefore, the energy sublevels can be defined in terms of $\glen$ via 
\[
\sublev M: = \{ q \in \dome\, | \ \glen(q)\leq M\}, \qquad M>0\,.
\]
It is on energy sublevels that we require lower semicontinuity of $\calE$ and
continuity of $\partial_t\calE$.

\begin{hypothesis}[Lower semicontinuity \& continuity of the power]
\label{h:3.2}
There holds
\begin{equation}
\label{lsc+cont}
\begin{aligned}
&
\forall\, M>0\,: \ \  && \Big( (t_k,q_k)\rightharpoonup (t,q) \in [0,T]\ti \XX \text{ and } (q_k)_k \subset \sublev M \Big)
\\
& \Longrightarrow && \begin{cases}
\liminf_{k\to\infty} \ene {t_k}{q_k}\geq \ene tq\,,
\\
\lim_{k\to\infty}
\partial_t \ene {t_k}{q_k} = \partial_t \ene tq\,.
\end{cases}
\end{aligned}
\end{equation}
\end{hypothesis}

\par
Let us now turn to the subdifferentials
$\partial^{\Xj j} \calE \colon \XX \rightrightarrows \Xjs j$, $j=1,2$,   and $\partial_{\XX} \calE \colon \XX \rightrightarrows \XXs$
 of the mapping  $\calE(t,\cdot)$,  cf.\
 \eqref{very-partial-subdifferentials}. 
We make the following fundamental assumption.
\begin{hypothesis}[{Compatibility} condition]
\label{h:lifting}
For every $t\in [0,T]$ the functionals $\calE(t,\cdot)$ satisfy the \emph{compatibility condition} \eqref{lifting-condition} for all $q\in \mathrm{dom}(\partial_{\XX} \calE(t,\cdot ))$. 
\end{hypothesis}

We will also need that the subdifferential operator
$\partial_{\XX} \calE: [0,T]\ti\XX \rightrightarrows \XXs$ fulfills the following closedness condition.
\begin{hypothesis}[Closedness of $\partial_{\XX} \calE$]
\label{h:closedness}
There holds
\begin{equation}
\label{closedness}
\begin{aligned}
\forall\, M>0\,: \ \ \left\{
\begin{array}{ll}
 \displaystyle (t_k,q_k,\zeta_k)\rightharpoonup (t,q,\zeta) \in [0,T]\ti \XX\ti \XXs, 
 \\
  \displaystyle (q_k)_k \subset \sublev M,
  \\
  \displaystyle \zeta_k \in\partial_{\XX} \calE(t_k,q_k) \text{ for all } k \in \N
  \end{array}
  \right\}
 \Longrightarrow \zeta \in \partial_{\XX} \calE(t,q)\,.
\end{aligned}
\end{equation}
\end{hypothesis}

If the  compatibility  condition  \eqref{lifting-condition} holds, then by the validity of the generalized cross product condition the  closedness of $\partial_{\XX} \calE$ is equivalent to that of the subdifferentials $\partial^{\Xj j} \calE$.
\begin{lemma}
\label{l:equivalence}
Suppose that $\calE$ complies with Hypothesis \ref{h:lifting}. Then, $\partial_{\XX} \calE$ complies with \eqref{closedness} if and only if 
\begin{equation}
\label{closedness-j}
\forall\, j = 1,2  \ 
\forall\, M>0\,: \ \ \left\{
\begin{array}{ll}
 \displaystyle (t_k,q_k,\xi_k^j)\rightharpoonup (t,q,\xi^j) \in [0,T]\ti \XX\ti \Xjs j, 
 \\
  \displaystyle (q_k)_k \subset \sublev M,
  \\
  \displaystyle \xi_k^j \in\partial^{\Xj j} \calE(t_k,q_k) \text{ for all } k \in \N
  \end{array}
  \right\}
 \Longrightarrow \xi^j \in \partial^{\Xj j} \calE(t,q)\,.
\end{equation}
\end{lemma}

\subsubsection*{Effective Dissipation}
Moreover, we define on $\XX$ the effective dissipation
potential
\begin{align*}
\cR_{\eff}: & \XX\to[0,\infty[,\\
\cR_{\eff}(v) & =\inf\left\{ \cR_{1}(v_{1})+\cR_{2}(v_{2})\,| \, \embed 1 v_{1}+ \embed 2 v_{2}=v, \,  v_{1}\in \Xj {1},v_{2}\in \Xj {2}\right\} .
\end{align*}
Since the  dissipation potentials are coercive, and the spaces $\Xj j$ are reflexive,   the $\inf$ is indeed attained.
 Furthermore,  $\cR_{\eff}$ is lower semicontinuous: take $(v_k)_k, v \subset \XX$ with 
$v_k\to v$ in $\XX$, 
 and such that $\liminf_{k\to
\infty}\cR_{\eff}(v_k)<\infty$.  Then,
 there exist pairs $(v_k^1,v_k^2)_k$, 
 providing the  representations  $v_k  = E_1 v_k^1 + E_2 v_k^2$,
  such that $\cR_{\eff}(v_k) = \cR_{1}(v_{k}^1)+\cR_{2}(v_{k}^2)$ and then, in particular, 
  $\liminf_{k\to\infty}\cR_{1}(v_{k}^1)<\infty$ and $ \liminf_{k\to\infty}\cR_{2}(v_{k}^2)<\infty$. Thus,
   up to a non-relabeled subsequence 
  there exist $v_j \in \Xj j$ such that $v_{k}^i \weakto v_j$ in   $\Xj j$ and, thus, $E_1 v_k^1 + E_2 v_k^2 \weakto E_1v_1+E_2 v_2$ in
  $\XX$. Thus, by the weak lower semicontinuity of the dissipation potentials $\calR_j$, 
  \[
  \liminf_{k\to
\infty}\cR_{\eff}(v_k)  \geq \liminf_{k\to\infty}\cR_{1}(v_k^1)+ \liminf_{k\to\infty}\cR_{2}(v_k^2) \geq \cR_1(v_1)+\cR_1(v_2) \geq \cR_{\eff}(v),
\]
where the last estimate follows from the fact that $ v = E_1v_1+E_2 v_2$.  The
dual dissipation potential is then defined by Legendre transform of
$\cR_{\eff}$, i.e. $\cR_{\eff}^{*}:\XX^{*}\to[0,\infty[$. Clearly,
$\cR_{\eff}^* $ is lower semicontinuous. Its convexity is also a
consequence of the following result, which relates $\cR_{\eff}^{*}$ to the dual
dissipation potentials $\cR_{1}^{*}$ and $\cR_{2}^{*}$.

\begin{proposition}
\label{prop:PropertiesDualDissipationPotential}Let $\xi_{1}\in \Xj {1}^{*}$,
$\xi_{2}\in \Xj {2}^{*}$ and $\zeta\in \XX^{*}$  
satisfy $\Nal\zeta = (\xi_1,\xi_2)$. Then,
\[
\cR_{\eff}^{*}(\zeta)=(\cR_{1}^{*}{\oplus}\cR_{2}^{*})(\xi_1,\xi_{2}) = \cR_{1}^{*}(\xi_{1})+\cR_{2}^{*}(\xi_{2}).
\]
\end{proposition}
\begin{proof}
By definition, we have
\begin{align*}
\cR_{\eff}^{*}(\zeta) & =\sup_{w\in \XX}\left\{ \pairing{}{\XX}{\zeta}{ w}-\cR_{\eff}(w)\right\} \\
 & =\sup_{\embed 1 w_{1}+\embed 2 w_{2}=w}\left\{ \pairing{}{\XX}{\zeta}
 { \embed 1 w_{1}{+}\embed 2 w_{2}}-\cR_{1}(w_{1})-\cR_{2}(w_{2})\right\} \\
 & =\sup_{w_{1}\in \Xj1, \ w_{2} \in \Xj2 } \left\{  \pairing{}{\Xj1}{\embeds 1\zeta}{  w_{1}} +\pairing{}{\Xj2}{\embeds 2 \zeta}{w_{2}}
 -\cR_{1}(w_{1})-\cR_{2}(w_{2})\right\} \\
 & =\sup_{w_{1} \in \Xj1, \ w_{2} \in \Xj2  }\left\{  \pairing{}{\Xj1}{\xi_1}{  w_{1}} +\pairing{}{\Xj2}{\xi_2}{w_{2}} -\cR_{1}(w_{1})-\cR_{2}(w_{2})\right\} \\
 & =\cR_{1}^{*}(\xi_{1})+\cR_{2}^{*}(\xi_{2}).
\end{align*}
 This proves the assertion. 
\end{proof}

Moreover, we can also show that both dissipation potentials $\cR_\eff$ and $\cR_\eff^*$ are superlinear, which, ultimately, implies that $\cR_\eff:\XX\to[0,\infty)$ itself satisfies \eqref{diss-intro}.
\begin{proposition}
    Suppose that  $\cR_j:X_j\ti[0,\infty[$ and their convex conjugates are all superlinear in the sense of \eqref{diss-intro}, then $\cR_\eff$ and $\cR_\eff^*$ are also superlinear.
\end{proposition}
\begin{proof}
   Since $\cR_j$ are both superlinear, for every $M>0$ there exists a constant $C_M>0$ such that we have
   \[
   \forall v_1\in X_1:\quad \cR_1(v_1)\geq M\|v_1\|_{X_1} -C_M,\quad\text{and}\quad\forall v_2\in X_2:\quad  \cR_2(v_2)\geq M\|v_2\|_{X_2} -C_M.
   \]
   Consequently, we have for any $v\in \XX$ that
    \[
\cR_{1}(v_{1})+\cR_{2}(v_{2})\geq M\{\|v_1\|_{X_1} + \|v_2\|_{X_2}\} -2 C_M.
    \]
    Taking the infimum over all $v_{1}\in \Xj {1},v_{2}\in \Xj {2}$ satisfying $\embed 1 v_{1}+ \embed 2 v_{2}=v$, we get by the definition of the norm in $X_S$ that $\cR_\eff(v) \geq M \|v\|_{X_S}-2C_M$. Diving by $\|v\|_{\XX}$, we get \[
    \lim_{\|v\|_{\XX}\to\infty} \frac{\cR_\eff(v)}{\|v\|_{\XX}}\geq M.\]
    Since $M>0$ is arbitrary, we conclude that $\cR_\eff$ is superlinear.

    The superlinearity of $\cR_\eff^*$ follows directly from Proposition \ref{prop:PropertiesDualDissipationPotential} by using the norm equivalence from Proposition \ref{prop:chaaract-XXs}. 
\end{proof}

\subsubsection*{Chain rule}
The interplay between the energy $\calE$ (with  Fr\'echet subdifferential $\partial_{\XX} \calE $) and the \emph{effective} dissipation potential $\calR_{\mathrm{eff}}$ is
manifest
in the statement   of our chain rule condition. 
\begin{hypothesis}[Chain rule for  of $\EffGS$]
\label{hyp:CR}
The generalized gradient system \\ $\EffGS$ satisfies the following: for all $(q,\zeta) \in \AC ([0,T];\XX){\times}\rmL^1([0,T];\XXs)$, with $\zeta(t) \in \partial_{\XX} \calE(t,q(t))$ for almost all $t\in (0,T)$
and 
\begin{equation}
\label{estCR}
\tag{$\mathrm{estCR}$}
\sup_{t\in [0,T]} |\calE(t,q(t))|<\infty \quad \text{and} \quad \int_0^T \left( \Reff(q'(t)){+}\Reff^*({-}\zeta(t)) \right) \dd t <\infty, 
\end{equation}
we have that 
\begin{subequations}
\begin{align}
\label{chr-AC}
&\text{the function $[0,T]\ni t \mapsto \calE(t,q(t))$ is absolutely continuous}
\intertext{and the chain-rule formula}
\label{chr-formula}
&\frac{\dd}{\dd t} \calE(t,q(t)) -\partial_t \calE(t,q(t))  = \pairing{}{\XX}{\zeta(t)}{q'(t)} \qquad \foraa\, t \in (0,T)
\end{align}
\end{subequations}
holds.
\end{hypothesis}
\begin{remark}
\sl
\label{rmk:QYE}
We refer to \cite[Sec.\,2.1]{Mielke-Rossi-Stephan} for a discussion of the validity of Hypothesis \ref{hyp:CR}, in particular in relation to   a further specific property of
$\Reff$, therein denominated `Quantitative Young Estimate'.  Without entering into details, we mention that, if, additionally, $\Reff$ satisfies the QYE, it is enough for $\calE$  to  comply with a \emph{more intrinsic} variant of  Hyp.\ \ref{hyp:CR}, in which condition  \eqref{estCR}  is replaced 
by 
\begin{equation}
\label{estCRprime}
\tag{$\mathrm{estCR}'$}
\sup_{t\in [0,T]} |\calE(t,q(t))|<\infty \quad \text{and} \quad \int_0^T  \| \zeta(t)\|_{\XXs}  \| q'(t)\|_{\XX} \dd t <\infty, 
\end{equation}
which no longer features $\Reff+\Reff^*$. In turn, we mention that, in
\cite[Prop.\,A.1]{MiRo23}, sufficient conditions on $\calE$, guaranteeing the
validity of the chain rule under condition \eqref{estCRprime}, were provided.
\par
 Nonetheless,  to keep the focus of the discussion on the time-splitting approach, 
 in this paper we will not delve into the above issues and assume the validity of Hypothesis \ref{hyp:CR}. 
 \end{remark}
We recall the \emph{Energy-dissipation principle} underlying the variational approach to the analysis of gradient flows and generalized gradient systems in Banach and metric spaces  \cite{Ambrosio95,AGS08, RMS08, MRS2013, AlexEVOLGamma}: in particular, for later reference, below
we reproduce  the statement of  cf.\ \cite[Prop.\,2.1]{Mielke-Rossi-Stephan}.
\begin{proposition}
\label{prop:cons-CR}
Let $(q,\zeta) \in \AC ([0,T];\XX){\times}\rmL^1([0,T];\XXs)$, with  $\zeta(t) \in \partial_{\XX} \calE(t,q(t))$ for a.a.\ $t\in (0,T)$,  fulfill \eqref{chr-AC}. 
Then, the following conditions are equivalent:
\begin{itemize}
\item[\emph{(i)}] the pair $(q,\zeta)$ complies with the upper energy-dissipation \emph{estimate}
\begin{equation}
\label{ENDISS-est}
\calE(T,q(T)) + \int_0^T \left\{ \Reff(q'(r)){+}\Reff^*({-}\zeta(r)) \right\} \dd r \leq \calE(0,q(0)) + \int_0^T \partial_t \calE(r,q(r)) \dd r;
\end{equation}
\item[\emph{(ii)}] the pair $(q,\zeta)$ solves the subdifferential inclusion  \eqref{subdiff-incl-intro}, i.e.,  $-\zeta \in \partial \Reff(q')$  a.e.\ in $(0,T)$, and fulfills the 
 energy-dissipation \emph{balance} for all $ [s,t]\subset [0,T]$
\begin{equation}
\label{ENDISS-bal}
\calE(t,q(t)) + \int_s^t \left\{ \Reff(q'(r)){+}\Reff^*({-}\zeta(r)) \right\} \dd r = \calE(s,q(s)) + \int_s^t \partial_t \calE(r,q(r)) \dd r.
\end{equation}
\end{itemize}
\end{proposition}

\subsection{\Alternating \Mimis}
\label{su:AlternMiniMove}

For simplicity, we consider a uniform partition of the interval $[0,T]$. For
this let $N\in\N$ and $\tau=T/N>0$.  Indeed, the analysis we are going to carry
out can be translated, with minimal modifications, to the case of non-uniform
partitions, see \cite{Mielke-Rossi-Stephan}.
\par
We are going to construct a piecewise solution on the intervals
$((k{-}1)\tau,k\tau]$, for $k=1,\dots,N$. We also introduce the `left' and
`right' semi-intervals, namely
\begin{equation}
  \label{left-right-intervals}
  \lint{k}{\tau} : =  \left((k{-}1)\tau, (k{-}\tfrac12)\tau\right], \qquad  
  \rint{k}{\tau}: = \left( (k{-}\tfrac12)\tau, k \tau  \right]\,. 
\end{equation}

\paragraph{\bf Time incremental minimization.}
We construct time discrete solutions $(q^k)_{k=1,\dots, N}$, starting from an
initial datum $q^0=q_0 \in \dome$, by a recursive time-incremental minimization
scheme reflecting that two dissipation mechanisms come into play in an
alternating
way.   
In order to properly do so, we need to bring into the picture the rescaled
dissipation potentials 
\begin{equation}
\label{tilde-dissipations}
\tdis j: \Xj j \to [0,\infty), \ 
\tdis j(v) : = 2 \calR_j\left( \tfrac 1{2} v \right) \ 
\text{ with conjugates } \ \tdis{j}^* (\xi) = 2 \calR_j^* (\xi) \quad \text{for
  } j\in \{1,2\}\,.
\end{equation}

 More precisely, at the $k$ step,  starting from 
 $q_\tau^{k-1}$ we first minimize over increments in the space $\Xj1$,
  i.e., we address the minimum problem 
\begin{subequations}
\label{min-schemes-i}
\begin{align}
\label{min-schemes-1}
&
\min_{x_1 \in \Xj 1}
 \left\{
   \tfrac{\tau}2\, \tdis1\! \left(  \tfrac2{\tau}
      x_1
    \right)  {+} \ene {(k{-}\tfrac 1 2)\tau}{\embed 1{x_1}{+}  q_\tau^{k-1} }
 \right\} \,.
 \intertext{It follows from the \emph{direct method of the Calculus of Variations} that the above minimum problem does admit a minimizer $x_1^k \in \Xj 1$.  Then, we set}
 &
 \nonumber
 q_\tau^{k{-}\tfrac12} :=q_\tau^{k-1}+\embed 1{x_1^k}
 \intertext{and  we next consider}
&
\label{min-schemes-2}
\min_{x_2 \in \Xj 2}
 \left\{
   \tfrac{\tau}2\, \tdis2\! \left(  \tfrac2{\tau} x_2 \right)  {+} \ene { k\tau}{  q_\tau^{k{-}\tfrac12}  {+}\embed 2 {x_2} }
 \right\} \,,
 \end{align}
\end{subequations}
 which at least admits a solution  $\dis x2{k} \in \Xj 2$, giving rise to
 \[
 q_\tau^k : =  q_\tau^{k{-}\tfrac12}  +  \embed2  \dis x2{k} = q_\tau^{k-1}+\embed 1{x_1^k}  +  \embed2  \dis x2{k}\,.
 \]
  Note that,  by our construction the optimal increments $x^k_j$ are elements of $X_j$, however the points $q_\tau^{k{-}\tfrac12},q_\tau^k$ are in $\XX$.
  \par It follows from  the `variational sum rule' proved, e.g., in \cite[Prop.\,4.2]{MRS2013} that
  that for each $k\in \{1, \ldots, N \}$ the discrete solutions 
 $\dis x1k$ and $\dis x2k$ satisfy the Euler-Lagrange equations
 \begin{equation}
 \label{discrete-EL}
 \begin{aligned}
& 
\partial \tdis1 \big(  \tfrac2{\tau}
      x_1^k
    \big)  {+} \partial^{\Xj 1} \cE( (k{-}\tfrac 1 2)\tau,q_\tau^{k{-}\tfrac12})
 \ni 0  && \quad \text{in } \Xjs 1,
 \\
 & 
\partial \tdis2 \big(  \tfrac2{\tau}  x_2^k \big)  {+} \partial^{\Xj 2} \ene {k\tau}{ q_\tau^k}
 \ni 0  && \quad \text{in } \Xjs 2.
\end{aligned}
\end{equation}

 \paragraph{\bf Interpolants.}
  Now, we are in a position to  define the \emph{piecewise constant}
time-discrete solutions $\pwc q{\tau} :[0,T] \to \dome$ in the following
way: We set $\pwc q{\tau}(0): = q^0$ and, for $t\in (0,T)$, we define 
\begin{equation}
\label{pwc-interp-def} 
\pwc q{\tau}(t) : = \begin{cases}
 \dis q\tau{k-\tfrac12} &
\text{for } t \in   \left((k{-}1)\tau, (k{-}\tfrac12)\tau\right],
\\
 \dis q\tau{k} &
\text{for } t \in  \left( (k{-}\tfrac12)\tau, k \tau  \right].
\end{cases}
\end{equation}
We also define the piecewise constant interpolants
$\upwc q{\tau}:[0,T] \to \dome$ 
 by
\begin{equation}
\label{right-continuous-pwc}
\upwc q{\tau}(t): =
\left\{ 
\begin{array}{ll}
q^0  & \text{for } t \in (0,\tfrac\tau2],
\smallskip
\\ \pwc q{\tau}\left(t - \tfrac{\tau}2 \right)   & \text{for } t \in
(\tfrac\tau2, T] .
\end{array}
\right.
\end{equation}

\par
The
 \emph{piecewise linear} interpolant
$\pwl q{\tau}:[0,T]\to \dome$ is then  defined with the interpolation parameter $\theta\in(0,\tfrac12]$ by 
\[
\begin{aligned}
&
\forall t=(k{-}1)\tau+\theta \tau \in \lint{k}{\tau}:\quad  \pwl q{\tau}((k{-}1)\tau+\theta \tau): = q^{k{-}1} + 2\theta E_1x_1^k\\
& \forall t=(k{-}\tfrac12)\tau+\theta \tau \in \rint{k}{\tau} :\quad  \pwl q{\tau}((k{-}\tfrac12)\tau+\theta \tau): = q^{k{-}\tfrac12} + 2\theta E_2x_2^k.
\end{aligned}
\]
\par
It will be expedient to introduce 
the following `discrete rates'
$\vv j\tau: (0,T) \to \Xj j$ given by $\tfrac 2 \tau x_k^j$ on one half interval and then extended to zero on the other half interval where no change happens, namely
\[
\begin{aligned}
&\vv 1\tau: (0,T) \to \Xj 1, 
&& \vv 1\tau(t): = \tfrac{2}\tau x_k^1\quad 
\text{for } t \in \bigcup_k   \lint{k}{\tau}, \text{ and } \vv 1\tau (t) \equiv  0  \quad  \text{for }  t \in \bigcup_k \rint{k}{\tau},
\\
&\vv 2\tau: (0,T) \to \Xj 2, 
&& \vv 2\tau(t): = \tfrac{2}\tau x_k^2 \quad 
\text{for } t \in  \bigcup_k \rint{k}{\tau}, \text{ and } \vv 2\tau (t) \equiv 0  \quad  \text{for }  t \in \bigcup_k  \lint{k}{\tau},
\end{aligned}
\]
 as well as the interpolants 
associated with the nodes of the partition
\begin{equation}
\label{time-interpolants}
\begin{aligned}
& \tpwc \sft \tau: [0,T]\to [0,T],  \quad &&   \tpwc \sft\tau(0): = 0,  \quad
&&  \tpwc \sft\tau(t): = k\tau  && \text{ for } t \in ((k{-}1)\tau, k\tau],
\\
 & \tupwc \sft \tau: [0,T]\to [0,T], \quad   && \tupwc \sft\tau(T): = T,
 \quad  && \tupwc \sft\tau(t): = (k{-}1)\tau  && \text{ for } t \in
 [ (k{-}1)\tau, k\tau). 
\end{aligned}
\end{equation}
Then,
 the definition of the piecewise linear interpolant  rephrases as
\begin{subequations}
\label{pwl}
\begin{align}
\label{pwl-a}
&
\pwl q\tau(t) = \begin{cases}
\upwc q\tau(t)+ (t{-}   \tupwc \sft \tau(t)) E_1 \vv 1\tau(t) & \text{for } t \in \bigcup_k   \lint{k}{\tau},
\\
\upwc q\tau(t)+ (t{-}   \tupwc \sft \tau(t)) E_2 \vv 2 \tau(t) & \text{for } t \in\bigcup_k   \rint{k}{\tau},
\end{cases}
\intertext{whence}
\label{pwl-prime}
&
\pwl {q}\tau'(t) =
E_1 \vv 1\tau(t) + E_2 \vv 2\tau(t)  \quad \foraa\, t \in (0,T)\,.
\end{align}
\end{subequations}

Thus, the
 Euler-Lagrange equations  \eqref{discrete-EL} reformulate in terms of the above  interpolants 
as
 \begin{equation}
 \label{interpolated-EL}
 \begin{aligned}
& 
\partial \tdis1 (\vv1\tau(t))+ \partial^{\Xj1}\ene
{\tpwc \sft\tau(t){-}\tfrac12\tau}
{\pwc q{\tau}(t)} \ni 0  && \quad \text{in } \Xjs 1 
 &&\foraa\   t  \in\bigcup_k   \lint{k}{\tau},
\\
&\partial \tdis2 ( \vv2\tau(t))+ \partial^{\Xj2}\ene
{\tpwc \sft\tau(t)}
{\pwc q{\tau}(t)} \ni 0    && \quad \text{in } \Xjs 2  && \foraa\   t  \in \bigcup_k 
\rint{k}{\tau} \,.
\end{aligned}
\end{equation}

We also need to bring into play the so-called
\emph{variational interpolant}, which was first introduced in the framework of
the \Mimi theory for metric gradient flows by \textsc{E.\ De
  Giorgi}, cf.\ \cite{Ambrosio95, AGS08}.  In the present context, the
interpolant $\pwM q{\tau}: [0,T]\to \dome$ is defined in the following way:
$\pwM q{\tau}(0):=u^0$ and, for $t>0$,
\begin{subequations}
\label{def-var-interpolant}
\begin{align}
\hspace*{0.5em}& 
\text{for } t \in  \bigcup_k \lint{k}{\tau}, \ \ t = \tupwc \sft\tau(t)+r :  && 
\pwM q{\tau}(t) : = \upwc q{\tau}(t)  + \embed 1\pwM {x}{\tau}^1(t)
\\
&
&&  \hspace{-2,5cm}  \text{with } 
\pwM {x}{\tau}^1(t)
 \in \Argmin_{x_1 \in  \Xj1} \left\{ \tfrac{r}2 \tdis1\!
  \left( \tfrac2r  x_1
  \right)  {+} \calE(t, \embed1{x_1}{+} q^{k{-}1} )\right\};\hspace*{0.5em} 
\smallskip
\\[-0.3em]
& &&  
\\[-0.2em]
& 
\text{for } t \in  \bigcup_k \rint{k}{\tau}, \ t = \tupwc \sft\tau(t)+\tfrac12\tau+r{:} && 
\pwM q{\tau}(t): =   \upwc q{\tau}(t) + \embed 2\pwM {x}{\tau}^2(t)
\\
& 
&& \hspace{-2,5cm} \text{with } 
\pwM {x}{\tau}^2(t)
  \in \Argmin_{x_2 \in  \Xj2} \left\{ \tfrac{r}2 \tdis2 \left(\tfrac2r x_2
 \right)     {+} \calE(t, q^{k{-}\tfrac12}{+} \embed2{x_2} )  \right\}.  
\end{align}
\end{subequations}
\par
The existence of a \emph{measurable} selection in the sets of minimizers in 
 \eqref{def-var-interpolant}
 follows by, e.g., \cite[Cor.\,III.3, Thm.\,III.6]{Castaing-Valadier77}. Since, for $t= (k{-}\tfrac12)\tau $ and for $t=  k\tau$
the minimum problems in \eqref{def-var-interpolant} coincide with those   in \eqref{min-schemes-i}, we may assume that 
\[
\pwc q{\tau}(s) = \upwc q\tau(s) =  
\pwl q{\tau}(s)  =\pwM q{\tau}(s) \qquad \text{for } s =
 (k{-}\tfrac12)\tau, \  s= k\tau \quad\text{and } k = 1,\ldots, N\,.
\]
Furthermore, by the measurable selection result  in \cite[Thm.\,8.2.9]{Aubin-Frankowska}, with $\pwM q{\tau}$ we
can associate two measurable functions $\pwM \xi{\tau}^j: (0,T) \to \Xjs j$ defined in the following way: first, 
for each $k \in \{ 1, \ldots, N\}$, 
we choose a measurable selection 
\[
\bigcup_k \lint{k}{\tau} \ni  t \mapsto \pwM \xi{\tau}^1(t) \in  \partial^{\Xj1} \calE  (t,\pwM q{\tau}(t)) \cap \left( {-} \partial \tdis1 
\left( \tfrac 2{(t{-}\tupwc \sft\tau(t))}  \pwM {x}{\tau}^1(t)  \right)   \right).  
\]
To define $\pwM \xi{\tau}^1$ on the whole $(0,T)$, we extend it trivially by zero on $\bigcup_k \rint{k}{\tau}$.
\par
Analogously, we fix a 
 measurable selection 
\[
\bigcup_k \rint{k}{\tau} \ni  t \mapsto \pwM \xi{\tau}^2(t) 
\in \partial^{\Xj2} \calE  (t,\pwM q{\tau}(t)) \cap \left( {-} \partial \tdis2 
\left( \tfrac 2{t{-}(\tupwc \sft\tau(t){+}\tfrac12\tau)}  \pwM {x}{\tau}^2(t)  \right)   \right),
\]
and, again, $\pwM \xi{\tau}^2$ is defined on the whole $(0,T)$ by extension to zero on  $\bigcup_k \lint{k}{\tau}$.

 It follows from \cite[Thm.\,4.12]{MieRos24DL}   that 
the following energy-dissipation estimate holds on the semi-intervals $\lint k \tau$
\begin{subequations}
\label{single-EDE}
\begin{equation}
\begin{aligned}
&\cE(\tupwc \sft\tau(t){+}\tfrac12\tau,\pwc q\tau(t)) + \int_{\tupwc \sft\tau(t)}^{\tupwc \sft\tau(t){+}\tfrac12\tau} \left\{ \tdis1(\vv1\tau(r)) {+}
   \tdis1^*({-}\pwM \xi{\tau}^1(r)))\right\}\dd r 
  \\
  & \leq \cE(\tupwc \sft\tau(t),\upwc q\tau(t)) +\int_{\tupwc \sft\tau(t)}^{\tupwc \sft\tau(t){+}\tfrac12\tau} 
  \partial_t\cE(r,\pwM q\tau (r))\dd r.
\end{aligned}
\end{equation}
Analogously,  on  the semi-intervals $\rint k \tau$ we obtain the energy-dissipation estimate
\begin{equation}
\begin{aligned}
&\cE(\tpwc \sft\tau(t),\pwc q\tau(t)) + \int_{\tupwc \sft\tau(t){+}\tfrac12\tau}^{\tpwc \sft\tau(t)} \left\{ \tdis2(\vv2\tau(r)) {+}
   \tdis2^*({-}\pwM \xi{\tau}^2(r)))\right\}\dd r
  \\ &  \leq \cE(\tupwc \sft\tau(t){+}\tfrac12\tau,\upwc q\tau(t)) +\int_{\tupwc \sft\tau(t){+}\tfrac12\tau}^{\tpwc \sft\tau(t)}
  \partial_t\cE(r,\pwM q\tau (r))\dd r.
\end{aligned}
\end{equation}
\end{subequations}
It will be expedient to formulate a single energy-dissipation estimate comprising both  the estimate on $\bigcup_k \lint k \tau $ and that on  $\bigcup_k \rint k \tau$. For doing this, 
 we 
 define the   rate and slope contributions  to the energy-dissipation estimate, on a given interval $[s,t]\subset [0,T]$, as
\[
\begin{aligned}
&
\cD^\rate_\tau([s,t])  = \int_{\tupwc \sft\tau(s)}^{\tpwc \sft\tau(t)}  \{ \tdis1(\vv 1\tau (r)) {+}  \tdis2(\vv 2\tau (r)) \} \dd r,
\\
&
\cD^\slope_\tau ([s,t])  = \int_{\tupwc \sft\tau(s)}^{\tpwc \sft\tau(t)} \{  \tdis1^*({-}\pwM\xi\tau^1(r)) {+} \tdis2^*({-}\pwM\xi\tau^2(r)) \} \dd r 
\end{aligned}
\]
(recall, indeed, that $\vv 1 \tau \equiv 0$ and $\pwM\xi\tau^1 \equiv 0$ on  $\bigcup_k \rint k \tau$, and conversely  $\vv 2\tau\equiv 0$, $\pwM\xi\tau^2\equiv 0$ on 
$\bigcup_k \lint k \tau$). 
Then, \eqref{single-EDE} are encompassed in  
\begin{equation}
\label{joint-EDE}
\cE(\tpwc \sft\tau(t),\pwc q\tau(t))+\cD^\rate_\tau([s,t])+\cD^\slope_\tau ([s,t])\leq\cE(\tupwc \sft\tau(s),\upwc q\tau(s)) +\int_{\tupwc \sft\tau(s)}^{\tpwc \sft\tau(t)}
  \partial_t\cE(r,\pwM q\tau (r))\dd r\,.
\end{equation}

\subsection{Main result}
 We are now in a position to formulate our main result,   stating the convergence of the 
above defined approximate solutions to a solution of (the Cauchy problem) for the  subdifferential inclusion \eqref{subdiff-incl-intro} involving the effective dissipation potential. Moreover, we will also prove the convergence of the  rate and slope 
parts to their counterparts on the time-continuous level.

\begin{theorem}[Main theorem]
\label{thm:main}
Assume  Hypotheses  \ref{h:3.0}, \ref{h:3.1}, \ref{h:3.2}, \ref{h:lifting},
\ref{h:closedness}, and \ref{hyp:CR}. Construct approximate solutions starting
from an initial datum $q_0 \in \dome$, for a null sequence $(\tau_m)_m$.
Then, there exist $\qq \in \AC([0,T];\XX) $ and  $ \ww_j  \in \rmL^1 ([0,T];\Xj j )$, $j=1,2$,  such that, along a (non-relabeled) subsequence, the following convergences hold  as $m\to\infty$
\begin{subequations}
\label{convergences-proof-weak}
\begin{align}
&
\label{convergences-proof-a-2}
\pwc q{\tau_m}(t) \, \pwl q{\tau_m}(t), \, \pwM q{\tau_m}(t)  \weakto  \qq(t)   &&  \text{in } \XX &&  \text{ for all } t \in [0,T],
\\
&
\label{convergences-proof-a-3}
 \TT^{(j)}_{{\tau_m}} \vv j{\tau_m} \weakto \ww_j && \text{in } \rmL^1([0,T];\Xj j), && j=1,2,
\\
&
\label{convergences-proof-a-4}
 \pwl q{\tau_m}' \weakto \qq' = E_1 \left( \tfrac12 \ww_1\right) + E_2 \left( \tfrac12 \ww_2\right)  && \text{in } \rmL^1([0,T];\XX), &&
\end{align}
\end{subequations}
and there exists a function $\zzeta \in \rmL^1([0,T];\XXs)$ such that the pair $(\qq,\zzeta)$ solves the subdifferential inclusion \eqref{subdiff-incl-intro}, with
initial condition $\qq(0) = q_0$, and fulfills the energy-dissipation balance \eqref{ENDISS-bal}. 
\par
Moreover, the following enhanced convergences hold  \begin{subequations}
 \label{enhanced-cvgs-main-thm}
 \begin{align}
\label{eq:EnergyCvg}
&\qquad \qquad \qquad\cE(t,\qq_{\tau_m}(t)) \, \to \, \cE(t,\qq(t)) &&&&  \text{for all }
t\in [0,T], 
\\
 & \int_{\tupwc \sft{\tau_m}(s)}^{\tpwc \sft{\tau_m}(t)}  \cR_j(\vv j{\tau_m} (r))  \dd r && \longrightarrow && \int_s^t \cR_j(\ww_j(r)) \dd r && j =1,2,
 \\
 &
  \int_{\tupwc \sft{\tau_m}(s)}^{\tpwc \sft{\tau_m}(t)}
   \{ \widetilde\cR_1^*({-}\pwM\xi{\tau_m}^1(r)) {+} \widetilde\cR_2^*({-}\pwM\xi{\tau_m}^2(r)) \} \dd r  && \longrightarrow && \int_s^t \Reff^*({-}\zzeta(r)) \dd r, && 
 \end{align}
 \end{subequations}
  on any sub-interval
$[s,t]\subset [0,T]$, 
 and the pair $(\ww_1,\ww_2)$ provides an \emph{optimal decomposition} for $\qq'$, in that
 \begin{equation}
 \label{opt-decom-main-theor}
 \Reff(\qq'(t)) = \cR_1\left(\tfrac12 \ww_1(t)\right)+ \cR_2\left(\tfrac12 \ww_2(t)\right) \qquad \foraa\, t \in (0,T)\,.
 \end{equation}
\end{theorem}
 We emphasize that in some cases the enhanced convergences given in
\eqref{enhanced-cvgs-main-thm} can be used to turn the weak convergences
established in \eqref{convergences-proof-weak}  into strong
convergences, namely if strictly convex functionals are involved, see
\cite{Vis84} or \cite[Prop.\,C.3.3]{MieRouBOOK}. 
\par
We conclude this section by hinting at the application of Theorem
\ref{thm:main} to a PDE that can be recast as the generalized gradient
structure $\EffGS$ arising from suitable gradient systems
$(\Xj 1, \calE, \calR_1)$ and $(\Xj 2, \calE, \calR_2)$.  We emphasize that,
like the applications to crystal plasticity developed in Section
\ref{se:CrystPlast} ahead, the example below does not fall into the class of
systems with a \emph{hierarchical} structure (cf.\ Section \ref{ss:hier+block}),
since the involved spaces $\Xj j$ are not ordered w.r.t.\ to each other. It
does not have a \emph{block} structure, either. This well illustrates the
generality of the approach designed in this paper.

\subsubsection*{Example: the harmonic oscillator in $\R^d$}
We consider the (time-autonomous) PDE
\begin{equation}
\label{harmonic-oscillator}
 \partial_t u = \Delta u - u - |x|^2 u \qquad \text{ in } \R^d\,.
\end{equation}

\noindent It can be recast as the subdifferential inclusion 
\[
\partial_t u  =  \mathrm{D} \Reff^* ({-} \mathrm{D}\calE(u)) \qquad \text{in } \XXs
\]
within the following setup:
\begin{itemize}
\item[--] we consider the spaces
\[
\Xj 1:= \rmH^1(\R^d)^*, \qquad \Xj 2: = \rmL_\omega^2(\R^d) : = \rmL^2(\R^d;\omega \mathscr{L}^d)
\]
where $\mathscr{L}^d$  is the Lebesgue measure on $\R^d$ and $\omega:\R^d{\setminus}\{0\} \to [0,+\infty)$ the  weight 
$\omega(x): = \frac1{|x|^2}$  (but, more general examples could be considered).
We endow $\Xj 2$ with the norm
\[
\|\xi\|_{\Xj 2}^2: = \int_\Omega |\xi(x)|^2 \omega(x) \dd x
\]
Note that  $\rmL_\omega^2(\R^d) \subset \rmL_{\mathrm{loc}}^2(\R^d)$. 
\item[--] On the dual spaces
\[
X_1^* = \rmH^1(\R^d), \qquad X_2^* = \rmL_{\omega^{-1}}^2(\R^d) : = \rmL^2(\R^d;\omega^{-1} \mathscr{L}^d)
\]
 we consider the dual dissipation potentials
\begin{equation}
\label{dual-harmonic}
\calR_1^*(\xi) = \frac12 \|\xi\|_{\rmH^1(\R^d)}^2, \qquad   \calR_2^*(\xi) = \frac12 \int_{\R^d} |\xi(x)|^2 \omega^{-1}(x) \dd x\,. 
\end{equation}
\item[--] The  driving energy functional is 
\[
\calE(u) = \int_{\R^d}\frac12 |u|^2 \dd x \,.
\]
\end{itemize}
\par
We  now  aim to show  that the above setup fits into functional-analytic framework 
 of Section \ref{ss:2.1}. First of all, we consider the space 
\[
\ambient: = \{v \in \mathcal{D}'(\R^d)\, : \ v=(1{+}|x|^2) \zeta, \ \zeta \in \rmH^1(\R^d)^*\}\,, \text{ with  } 
\|v\|_{\ambient}: = \left\|  \frac1{1{+}|x|^2} v \right\|_{ \rmH^1(\R^d)^*}.
\]
We claim that 
\begin{equation}
\label{cont-embed}
\Xj j \subset \ambient  \text{ continuously.}
\end{equation}
Indeed, for any $v \in  \rmL_\omega^2(\R^d)$ the function  $\zeta(x) := \frac1{1{+}|x|^2} v (x) \in \rmL^2(\R^d)$,
and 
\[
\|v\|_{\ambient}^2 \leq C  \left\|  \frac1{1{+}|x|^2} v \right\|_{ \rmL^2(\R^d)}^2  = C \int_{\R^d} \frac1{(1{+}|x|^2)^2} v^2(x) \dd x \leq 
C \int_{\R^d} \frac1{|x|^2} v^2(x) \dd x = C\|v\|_{\Xj 2}^2\,.
 \]
In turn, for any $v \in \Xj 1$, we observe that 
\[
\|v\|_{\ambient} = \sup_{\varphi \in \rmH^1(\R^d), \| \varphi \|_{\rmH^1(\R^d)}\leq 1} \left| \pairing{}{\rmH^1(\R^d)}{v}{\frac1{1{+}|x|^2} \varphi}\right| \leq \|v\|_{\rmH^1(\R^d)^*}
 \left\|\frac1{1{+}|x|^2} \varphi \right\|_{\rmH^1(\R^d)} \leq c \|v\|_{\rmH^1(\R^d)^*}
\]
where we have used that there exists $c>0$ such that for all $\varphi \in \rmH^1(\R^d)$ we have 
$ \left\| \frac1{1{+}|x|^2}\varphi \right\|_{\rmH^1(\R^d)} \leq  c\|\varphi \|_{\rmH^1(\R^d)}  $. 
Because of \eqref{cont-embed},  for $j=1,2$ the continuous embedding operators 
\[
\embed j \colon \Xj{j} \to \ambient \text{ are the identity operators.}
\]
Hence, 
\[
\kere = \{ (v_1,v_2) \in \Xj1{\ti} \Xj 2\, : \ v_1+v_2 =0 \text{ in }  \mathcal{D}'(\R^d)\}
\]
and we retrieve that $\kerort $ provides a characterization of 
\[
\XXs = \rmH^1(\R^d) {\cap}  \rmL^2(\R^d;\omega^{-1} \mathscr{L}^d)\,.
\]
\par It is immediate to check that $\calE$ complies with the assumptions of Theorem \ref{thm:main}: in particular, the \emph{compatibility condition} trivially holds thanks to Corollary \ref{corollary:singleton}. 

\begin{remark}\label{rem:KatoMasuda}
  \sl We remark that for the linear equation \eqref{harmonic-oscillator}
  convergence of the split-step method to the solution could  already
  be obtained by the standard Trotter-product formula. More generally,
  one could also apply the nonlinear generalization of \cite{KatoMasuda}
  for nonlinear flows, which is given for flows whose generating
  operators are the subdifferentials $\partial\varphi_j$ of lower
  semicontinuous, convex and proper functionals $\varphi_j$ on Hilbert spaces,
  based on the existence results for the corresponding evolution
  equations proved in \cite{Brez73OMMS}.  In \cite{KatoMasuda} the
  splitting $\varphi=\varphi_1+\varphi_2$ correspond to a decomposition of the
  potential forces. Although our split-step method relies on a decomposition of
  the dual dissipation potentials, it turns out that for
  \eqref{harmonic-oscillator} both theories match.

Indeed, we can state the system on the natural space $ \rmL^2(\R^d)$, where the
quadratic driving energy $\calE$ provides the inner product.  Let
$\calR_1^*$ and $\calR_2^*$ be given as in \eqref{dual-harmonic}, and let us
extend them to $X = \rmL^2(\R^d)$ by setting (without change in notation)
$\calR_1^* = +\infty$ on $ \rmL^2(\R^d){\setminus} \rmH^1(\R^d)$ and
$\calR_2^* = +\infty$ on
$ \rmL^2(\R^d) {\setminus} \rmL^2_{\omega^{-1}}(\R^d)$, obtaining in this way
two proper, lower semicontinuous and convex functionals.  The generalized
gradient flow \eqref{Onsager-intro} for $(X_j,\calE,\calR_j)$ is in fact a
Hilbertian gradient flow on $\rmL^2(\R^d)$ of the thus extended
functionals.  The convergence result from \cite{KatoMasuda} then applies,
providing strong convergence in $\rmL^2(\R^d)$.  Observe that our energy
convergence Theorem \ref{thm:main} also turn the weak convergence in
\eqref{convergences-proof-weak} into strong convergence in the energy space
$\rmL^2(\R^d)$.

The theory of \cite{KatoMasuda} is more general in the aspect that the two
potentials are quite general lsc convex functionals, but otherwise the
energy is restricted to the quadratic case. Our convergence result also holds
for nonquadratic energies, but we assumed that $\calR_j$ and $\calR_j^*$ are
superlinear on $X_1$ and $X_2$, respectively. The reason for this restriction
is that we cannot exploit the nice Hilbert space theory of contractive
semiflows, but rather need to obtain boundedness   and compactness of the approximate
solutions in $\rmW^{1,1}([0,T];\XX) \cap \rmL^1([0,T];\XX^*)$. 
\end{remark}

\subsection{ Proof of Theorem \ref{thm:main}}
\noindent
Along the footsteps of \cite{Mielke-Rossi-Stephan}, as a key tool for our analysis we will resort to the \emph{repetition operators} therein introduced.  Let 
 $\mathscr{X}$ be a   (general) separable and
  reflexive Banach space: we define
\begin{subequations}
\label{repetition-operators}
\begin{align}
\TT^{(1)}_{\tau}{:} &\  \rmL^1([0,T];\mathscr{X})  \to  \rmL^1([0,T];\mathscr{X}); \ \ 
\big(\TT^{(1)}_{\tau} g\big) (t) := \left\{ \ba{c@{\ }l} g(t)& \text{for } t
  \in \lint k\tau\,, 
 \\
   g\big(t{-}\tfrac{\wt\tau(t)}2\big)& \text{for }  t \in\rint k\tau\,,
 \ea \right .
 \\
\TT^{(2)}_\tau{:} &\   \rmL^1([0,T];\mathscr{X})  \to  \rmL^1([0,T];\mathscr{X}); \ \ 
\big(\TT^{(2)}_\tau g\big) (t) := \left\{ \ba{c@{\ }l} 
 g\big(t{+}\tfrac{\wt\tau(t)}2\big)& \text{for } t   \in \lint k\tau\,,
 \\
   g(t)& \text{for }  t \in  \rint k \tau\,.
 \ea \right .
\end{align}
\end{subequations}
Then, the rate and slope contributions rewrite as  
\begin{equation}
\label{rewriting-via-repetition}
\begin{aligned}
&
\cD^\rate_\tau([s,t])  &&  = \int_{\tupwc \sft\tau(s)}^{\tpwc \sft\tau(t)} \left\{  \cR_1(\tfrac 1 2 \TT^1_\tau \vv1\tau(r)) {+} \cR_2(\tfrac 1 2 \TT^2_\tau \vv2\tau(r)) \right\} \dd r,
\\
&
\cD^\slope_\tau ([s,t])  && = \int_{\tupwc \sft\tau(s)}^{\tpwc \sft\tau(t)} \left\{ \cR_1^*({-} \TT^1_\tau \pwM \xi\tau^1(r)) {+} \cR_2^*({-} \TT^2_\tau \pwM\xi\tau^2(r)) \right\} \dd r. 
\end{aligned}
\end{equation}
\par
The following result, drawn from \cite[Lemma 3.1]{Mielke-Rossi-Stephan}, collects the properties of the operators  $\TT^{(j)}_\tau $ that will be used in our analysis. 
 Ahead of the statement, we recall that we will denote by  $\Spgxw$
 the closed ball $\overline{B}_{M}(0) \subset \mathscr{X}$, equipped with the weak topology of the reflexive space $\mathscr{X}$. We will use that the weak topology on 
  $ \Spgxw$ is metrized by some distance $d_\mathrm{weak}$, and induces a notion of uniform convergence for  functions
  $g: [0,T]\to  \Spgxw$. More precisely, we will write
  \[
  g_m \to g \text{ in } \rmL^\infty ([0,T]; \Spgxw) \quad  \text{ if } \quad \lim_{m\to\infty} \sup_{t\in [0,T]} d_\mathrm{weak}(g_m(t),g(t)) =0.
  \]
  Accordingly, the space of continuous functions $\rmC^0([0,T]; \Spgxw)$ is to be intended w.r.t.\ the metric $d_\mathrm{weak}$.  
\begin{lemma}
\label{lem:repetition-operator}
Let $(\tau_m)_m\subset (0,\infty)$ be a null sequence. 
 We have  the following properties for $j\in \{1,2\}$:
\begin{enumerate}
\item For every $g\in \rmL^1([0,T];\Spgx)$  $\TT^{(j)}_{\tau_m} g \to g$ as $m\to\infty$;
\item For any
 $g \in  \rmC^0([0,T]; \Spgxw)$ and for any 
 family $(g_{\tau_m})_m \subset  \rmL^\infty ([0,T]; \Spgxw)$,
  \begin{align}
    \label{ContinuityT.}
 \hspace{-0,5cm}     g_{\tau_m} \to g \text{ in }  \rmL^\infty ([0,T]; \Spgxw) 
   \ \Longrightarrow \ \TT^{(j)}_{\tau_m} g_{\tau} \to g  \text{ in }
    \rmL^\infty ([0,T]; \Spgxw) \,. 
  \end{align}
\item  For any family $(g_{\tau_m})_{m} \subset \rmL^1([0,T]; \Spgx)$, 
  we have as $m\to\infty$
  \begin{align}
   \label{ContinuityT.b}
 \hspace{-0,5cm}  g_{\tau_m} \weakto g \text{ in }  \rmL^1([0,T]; \Spgx) 
  \ \ \Longrightarrow \ \ \frac12 \left( \TT^{(1)}_{\tau_m} {+}
     \TT^{(2)}_{\tau_m} \right) (g_{\tau_m}) \weakto g \text{ in }  \rmL^1([0,T];
   \Spgx)\,.  
 \end{align}
\end{enumerate}
\end{lemma}
 We emphasize  that, for part (2) of the statement, we only need continuity of the limiting function $g$.

\subsubsection{A priori estimates}
The following result (cf.\ \cite[Prop.\,6.3]{Mielke-Rossi-Stephan}) collects the a priori estimates deduced from \eqref{joint-EDE}.  In the statement below, $(\tau_m)_m$ is the 
null sequence considered in Theorem \ref{thm:main}. 
\begin{proposition}
\label{pr:AlTMinAprio}
There exists a positive constant
$\overline{C}>0$ such that the following estimates hold for all
$m\in \N$:
\begin{subequations}
\label{aprio-est-discr}
\begin{align}
\label{discr-est-en+pow}
&
\sup_{t\in [0,T]} \mfE(\pwc q{\tau_m}(t))  \leq \overline{C},  \qquad   \sup_{t\in [0,T]}  \mfE(\pwl q{\tau_m}(t))  \leq \overline{C},  \qquad 
\sup_{t\in [0,T]}\mfE(\pwM q{\tau_m}(t))  \leq \overline{C},
\\
& 
\mathcal{D}_{{\tau_m}}^{\mathrm{rate}} ([0,T]) +\mathcal{D}_{{\tau_m}}^{\mathrm{slope}} ([0,T]) \leq \overline{C},
\end{align}
\end{subequations}
recall that $\glen(q):= \sup_{t\in[0,T]}\ene tu$. 
In particular,  the families 
$( \TT^{(j)}_{{\tau_m}} \vv{{\tau_m}}j)_m \subset
\rmL^1([0,T];\Xj  j)$,  
$( \TT^{(j)}_{{\tau_m}}  \pwM \xi\tau^j)_m \subset
\rmL^1([0,T];\Xjs  j)$, 
$j=1,2$,  and 
$(\pwl q{{\tau_m}}')_{m} \subset \rmL^1([0,T];\XX)$
are uniformly integrable, and $(\pwc q{{\tau_m}})_m,\, (\pwl q{{\tau_m}})_m, \, (\pwM q{{\tau_m}})_m \subset \rmL^\infty ([0,T];\XX)$ are uniformly bounded.  
Finally, as $ \tau_m \downarrow 0 $, we have  
\begin{equation}
\label{e:consistency}
\sup_{t\in [0,T]} \norm{\XX}{ \pwc q{{\tau_m}}(t){-}  \upwc q{{\tau_m}}(t)}+ \sup_{t\in
  [0,T]} \norm{\XX}{ \pwl q{{\tau_m}}(t){-}  \upwc q{{\tau_m}}(t)} + \sup_{t\in [0,T]}
\norm{\XX}{ \pwM q{{\tau_m}}(t){-}  \upwc q{{\tau_m}}(t)}   = \mathrm{o}(1) \,. 
\end{equation}
\end{proposition}
\begin{proof}
 Estimates \eqref{aprio-est-discr} can be standardly derived from the discrete energy-dissipation estimate
\eqref{joint-EDE}, cf., e.g.,
  \cite[Prop.\,6.3]{Mielke-Rossi-Stephan}.  
Let us only comment on the uniform integrability statements: the one concerning $( \TT^{(j)}_{\tau_m} \vv{{\tau_m}}j)_{m} $ is an obvious consequence of the bound for 
$\mathcal{D}_{{\tau_m}}^{\mathrm{rate}} ([0,T])$, rewritten as in \eqref{rewriting-via-repetition}, and of the superlinear growth of $\calR_j$. 
Similarly for the uniform integrability of the families $( \TT^{(j)}_{{\tau_m}}  \pwM \xi{\tau_m}^j)_{{m}} $. 
Then, we clearly have that the families
$( E_j \vv{{\tau_m}}j)_{m} $ are uniformly integrable in $ \rmL^1([0,T];\XX)$, too, which leads to the uniform integrability of $(\pwl q{{\tau_m}}')_{m} $, due to \eqref{pwl-prime}. 
\par
Finally, for the first two estimates in \eqref{e:consistency}, it suffices to observe that 
$\pwc q{{\tau_m}}(t){-}  \upwc q{{\tau_m}}(t)  = \int_{(k{-}1){\tau_m}}^{k{\tau_m}}\pwl q{{\tau_m}}' \dd s $ and 
$\pwl q{{\tau_m}}(t){-}  \upwc q{{\tau_m}}(t) =  \int_{(k{-}1){\tau_m}}^{t}\pwl q{{\tau_m}}' \dd s$ and take into account the uniform integrability of $(\pwl q{{\tau_m}}')_m$. The third estimate follows from 
 the fact that 
 \[
\norm{\rmL^\infty ([0,T];\XX)}{ \pwM q{{\tau_m}}{-}  \upwc q{{\tau_m}}} \leq  \max \{ \norm{\rmL^\infty (\bigcup_{k} \lint k {\tau_m};\Xj 1)}{\pwM {x}{{\tau_m}}^1}, \norm{\rmL^\infty (\bigcup_{k} \rint k {\tau_m};\Xj 2)}{\pwM {x}{{\tau_m}}^2}\}
 \]
and that both of the above norms tend to zero as ${\tau_m} \to 0^+$. We justify this assertion for, e.g., $\pwM {x}{{\tau_m}}^1$: indeed, 
   by the very definition of $\pwM {x}{{\tau_m}}^1$ and  estimates \eqref{discr-est-en+pow}, we gather
\[
 (t{-}\tupwc \sft{{\tau_m}}(t)) \calR_1\!
  \left( \tfrac1{(t{-}\tupwc \sft{{\tau_m}}(t))}  \pwM {x}{{\tau_m}}^1(t)
  \right)\leq C \qquad \text{for all } t \in \bigcup_{k} \lint k {\tau_m}\,,
  \]
which needs to be combined with the superlinear growth of $\calR_1$, yielding
\[
\begin{aligned}
&
\forall\, M>0  \ \exists\, r > 0 \, \ \forall
t \in [0,T] : 
\\
&\quad  \| \pwM {x}{{\tau_m}}^1(t)\|_{\Xj 1}  \leq r  (t{-}\tupwc \sft{{\tau_m}}(t)) + \frac1M   (t{-}\tupwc \sft{{\tau_m}}(t)) \calR_1\!
  \left( \tfrac1{(t{-}\tupwc \sft{{\tau_m}}(t))}  \pwM {x}{{\tau_m}}^1(t)  \right)
  \leq r \tau_m + \frac1M C\,.
\end{aligned}
\]
From the above estimate we conclude that 
 $\norm{\rmL^\infty (\bigcup_{k} \lint k {\tau_m};\Xj 1)}{\pwM {x}{\tau_m}^1} \to 0$ as $\tau_m \to 0^+$. 
\end{proof}

\subsubsection{ Compactness}
The following result collects the compactness properties of the sequences $(\pwc q{\tau_m})_m, (\upwc q{\tau_m})_m,$ $ (\pwl q{\tau_m})_m, (\pwM q{\tau_m})_m$.
Let $M>0$ fulfill
\begin{equation}
\label{bounded-norms}
\sup_m \left( \norm{\rmL^\infty ([0,T];\XX)}{\pwc q{\tau_m}} {+}  \norm{\rmL^\infty ([0,T];\XX)}{\pwl q{\tau_m}} {+} \norm{\rmL^\infty ([0,T];\XX)}{\pwM q{\tau_m}} \right) 
\leq M 
\end{equation}
(recall that  the families $(\pwc q{\tau})_\tau,\, (\pwl q{\tau})_\tau, \, (\pwM q{\tau})_\tau \subset \rmL^\infty ([0,T];\XX)$ are uniformly bounded). 
With 
$\XXw$ we will denote the   closed ball $\overline{B}_M(0)\subset \XX$, 
 endowed with the metric inducing on $\overline{B}_M(0)$  the weak 
 topology of $\XX$.  

\begin{lemma}
There exist a (non-relabeled) subsequence and functions $\qq \in \AC([0,T];\XX)$, $\ww_j \in \rmL^1([0,T];\Xj j)$, 
$\xxi_j \in \rmL^1([0,T];\Xjs j)$, $j=1,2$, 
 such that 
\begin{subequations}
\label{convergences-proof}
\begin{align}
&
\label{convergences-proof-a}
\pwc q{\tau_m},\, \upwc q{\tau_m}, \, \pwl q{\tau_m}, \, \pwM q{\tau_m} \to  \qq   && \text{in } \rmL^\infty([0,T];\XXw), &&
\\
&
\label{convergences-proof-b}
\pwl {q}{\tau_m}' \weakto  \qq'  && \text{in } \rmL^1([0,T];\XX), && 
\\
&
\label{convergences-proof-c}
 \TT^{(j)}_{{\tau_m}} \vv j{\tau_m} \weakto \ww_j && \text{in } \rmL^1([0,T];\Xj j), &&
 \\
 &
\label{convergences-proof-d}
 \TT^{(j)}_{{\tau_m}}  \pwM \xi{\tau_m}^j \weakto \xxi_j && \text{in } \rmL^1([0,T];\Xjs j). &&
\end{align}
\end{subequations}
Furthermore,
\begin{equation}
\label{key-repr-qq'}
\qq' = E_1 \left( \tfrac12 \ww_1\right) + E_2 \left( \tfrac12 \ww_2\right) \,.
\end{equation}
\end{lemma}
\begin{proof}
Convergences \eqref{convergences-proof}
 are an immediate consequence of   the estimates of  Proposition \ref{pr:AlTMinAprio}, joint with the Arzel\`a Ascoli Theorem, via standard compactness arguments. In order to check \eqref{key-repr-qq'}, we observe that 
 \[
 \TT^{(j)}_{{\tau_m}} (E_j(\vv j{\tau_m}) ) = E_j ( \TT^{(j)}_{{\tau_m}}( \vv j{\tau_m})) \weakto E_j(\ww_j ) \qquad \text{in }  \rmL^1([0,T];\XX),
 \]
 where the  equality follows from the fact that the operators $\TT^{(j)}_{{\tau_m}}$ and $E_j$ commute. 
 In turn,  recalling that
 $\pwl {q}{{\tau_m}}' =
E_1 \vv 1{\tau_m} + E_2 \vv 2{\tau_m}$    by \eqref{pwl-prime}
we have that 
\[
\frac12 ( \TT^{(1)}_{{\tau_m}} (E_1(\vv 1{\tau_m}) ){+} \TT^{(2)}_{{\tau_m}} (E_2(\vv 2{\tau_m}) ) = \frac12 ( \TT^{(1)}_{{\tau_m}} \pwl q{\tau_m}'
{+} \TT^{(2)}_{{\tau_m}} \pwl q{\tau_m}') \weakto \qq' \quad \text{in } \rmL^1([0,T];\XX),
\]
where the last convergence has been proved in \cite[Lemma 3.1]{Mielke-Rossi-Stephan}. Then,  \eqref{key-repr-qq'} follows. 
\end{proof}

\subsubsection{Identifying  the limiting forces} We will now prove the following claim: 
\begin{equation}
\label{claim-step3}
\begin{gathered}
\text{there exists } \zzeta \in \rmL^1([0,T];\XXs),  \text{ with }  \zzeta(t) \in \partial_{\XX} \calE(t,\qq(t))  \ \foraa\ t \in (0,T),  \text{ such that }
\\
\Esum^*\zzeta(t)= (\xxi_1(t), \xxi_2(t)) \qquad \foraa\, t \in (0,T)\,. 
\end{gathered}
\end{equation}
For this, we need to gain further insight into the limiting forces $\xxi_j$, $j=1,2$ by observing that, by the Young measure compactness result \cite[Thm.\,3.2]{RossiSavare06},
up to extracting a further (non-relabeled) subsequence we may associate with $(\TT^j_{\tau_m} \pwM \xi{\tau_m}^j )_m$ two limiting Young measures $(\mu_t^j)_{t\in (0,T)} $, with 
$\mu_t^1 \in 
 \mathrm{Prob}(\Xjs 1)$ and  $\mu_t^2 \in 
 \mathrm{Prob}(\Xjs 2)$ for a.a.\ $t\in (0,T)$, such that 
 \begin{enumerate}
 \item the supports of the measures $\mu_t^j$  are contained in the sets of the limit points, w.r.t. the weak topology of $\Xjs j$, 
 of  the sequences $(\TT^j_{\tau_m}\pwM \xi{\tau_m}^j(t))_m$. Now, taking into account that 
 $ \pwM \xi{\tau_m}^j(t) \in   \partial^{\Xj j} \calE  (t,\pwM q{\tau_m}(t))$, we have 
 $ \TT^j_{\tau_m}\pwM \xi{\tau_m}^j(t) \in   \partial^{\Xj j} \calE  (t,\TT^j_{\tau_m}\pwM q{\tau_m}(t))$ for a.a.\ $t$ in
  $(0,T)$. Since 
 $\pwM q{\tau_m} \to \qq$ in $\rmL^\infty([0,T];\XXw)$ we have 
 $\TT^j_{\tau_m}\pwM q{\tau_m} \to \qq $ in $\rmL^\infty([0,T];\XXw)$: in particular, $\pwM q{\tau_m}(t)) \weakto \qq (t)$ in $\XX$ for a.a.\ $t\in (0,T)$. Therefore, by the closedness property from Hypothesis \ref{h:closedness} 
 and Lemma \ref{l:equivalence},
 we conclude that, for $j=1,2,$
 the sets of the weak limit points  in $\Xjs j$ of  the sequences $(\TT^j_{\tau_m}\pwM \xi{\tau_m}^j(t))_m$ are contained in 
 $\partial^{\Xj j} \cE(t, \qq(t))$ for almost all $t\in (0,T).$
 \item The barycenters of the measures $\mu_t^j$ provide the weak limits $\xxi_j(t)$, namely
 \begin{equation}
 \label{barycenter-repr}
 \xxi_j(t) = \int_{\Xjs j} \zeta \mu_t^j(\dd \zeta) \qquad \foraa\, t \in (0,T)\,.
 \end{equation}
 Since $\mathrm{supp}(\mu_t^j) \subset \partial^{\Xj j} \cE(t, \qq(t))$, and for every $(t,q)\in[0,T]\ti \dome$ 
 the subdifferentials $\partial^{\Xj j}  \cE(t,q)$ are convex subsets  of $\Xjs j$, we conclude from \eqref{barycenter-repr} that 
 \begin{equation}
 \label{xij-in-limsubd}
 \xxi_j(t) \in   \partial^{\Xj j} \cE(t, \qq(t))  \qquad \foraa\, t \in (0,T)\,, \ j =1,2. 
 \end{equation}
  \end{enumerate}
 From the  compatibility condition, see in particular 
  $\mathrm{(SEP)}$ and  
  $\mathrm{(SEP')}$ in \eqref{lifting-condition}, 
   we infer that there exists $[0,T] \ni t \mapsto \zzeta(t)\in\partial_{\XX}\cE(t,\qq(t))$ such that 
   \[
\foraa\, t \in (0,T)\,: \qquad 
   \Esum^*\zzeta(t)=(\xxi_1(t),\xxi_2(t))  \ \Longleftrightarrow 
   \ \left\{ \ba{l} \text{ (i) } (\xxi_1(t),\xxi_2(t)) \in
  \mafo{ker}(\Esum)^\perp, \\ 
 \text{(ii) } \zzeta(t)= \cane(\xxi_1(t),\xxi_2(t)). 
 \ea 
 \right.
 \]
\normalcolor
  Since $\cane$  is an isometry, cf.\ Proposition \ref{prop:chaaract-XXs}, 
  from $\xxi_i \in \rmL^1 ([0,T];\Xjs j) $ we  deduce that $\zzeta \in \rmL^1([0,T];\XXs)$, and \eqref{claim-step3} follows. 

\subsubsection{Lower limit in the energy-dissipation estimate}
We will now take the limit in \eqref{joint-EDE}, written on any interval $[0,t]\subset [0,T]$. 
First of all, it follows from convergences \eqref{convergences-proof-a} and Hypothesis \ref{h:3.2} that 
\[
\liminf_{m\to \infty} \cE(\tpwc \sft{\tau_m}(t),\pwc q{\tau_m}(t)) \geq \cE(t,\qq (t)),  \quad
  \partial_t\cE(r,\pwM q{\tau_m} (t)) \longrightarrow \partial_t \cE(t, \qq (t)) \qquad \text{for all } t \in [0,T]\,.
\]
Taking into account that $\sup_{m} \sup_{r\in [0,T]}|  \partial_t\cE(r,\pwM q{\tau_m} (r)) | \leq C$ by the power control condition \eqref{power-control} and by the energy bound \eqref{discr-est-en+pow},   the latter pointwise convergence improves to 
\[
\lim_{m\to\infty} \int_{0}^{\tpwc \sft{\tau_m}(t)}
  \partial_t\cE(r,\pwM q{\tau_m} (r))\dd r = \int_0^t \partial \calE(r, \qq(r)) \dd r\,. 
\]
\par
Secondly, we have 
\[
\begin{aligned}
\liminf_{m\to \infty} \cD^\rate_{\tau_m}([0,t])   &=
\liminf_{m\to \infty}  \int_{0}^{\tpwc \sft{\tau_m}(t)} \{  \cR_1(\tfrac 1 2 \TT^1_{\tau_m} \vv1{\tau_m}(r)) {+} \cR_2(\tfrac 1 2 \TT^2_{\tau_m} \vv2{\tau_m}(r)) \}\dd r
\\
& 
\stackrel{(1)}\geq \int_0^t \left\{  \cR_1 (\tfrac12 \ww_1(r)) {+}  \cR_2 (\tfrac12 \ww_2(r))  \right\} \dd r\stackrel{(2)} = \int_0^t \cR_{\eff}(\qq'(r)) \dd r, 
\end{aligned}
\]
where {\footnotesize (1)} follows from \eqref{convergences-proof-c}
 and {\footnotesize (2)}  is due to \eqref{key-repr-qq'}. 
\par
Finally, we have 
\[
\begin{aligned}
\liminf_{m\to\infty}\cD^\slope_{\tau_m}([0,t])  &=
 \int_{0}^{\tpwc \sft{\tau_m}(t)} \left\{ \cR_1^*({-} \TT^1_{\tau_m} \pwM \xi{\tau_m}^1(r)) {+} \cR_2^*({-} \TT^2_{\tau_m} \pwM\xi{\tau_m}^2(r)) \right\} \dd r
\\
&\geq \int_0^t \left\{\cR_1^*({-}\xxi_1(r))+ \cR_2^*({-}\xxi_2(r)) \right\}\dd r  = \int_0^t\cR_\eff^*({-}\zzeta(r))\dd r,
\end{aligned}
\]
where the last identity follows from Proposition \ref{prop:PropertiesDualDissipationPotential}. 
\par
 We have thus proved that the pair $(\qq,\zzeta)$ fulfills  the energy-dissipation estimate \eqref{ENDISS-est} on any interval $[0,t]\subset [0,T]$.

\subsubsection{Conclusion of the proof} In view of Proposition \ref{prop:cons-CR},  $(\qq,\zzeta)$ solves the subdifferential inclusion \eqref{subdiff-incl-intro} and fulfills 
the energy-dissipation balance \eqref{ENDISS-bal} on any interval $[s,t]\subset [0,T]$. 
\par
As a by-product of this argument (see, e.g., the proof of  \cite[Thm.\,4.4]{MRS2013} for all details), from the validity of the energy-dissipation balance in the limit, as well,   we infer
the convergence  as $\tau_m \to 0$
of the energies $\cE(t,\qq_{\tau_m}(t)) \to \cE(t,\qq(t))$ for all $t\in[0,T]$, as stated in \eqref{eq:EnergyCvg}, 
as well as of   
 \emph{the rate and slope contributions} to the energy-dissipation balance, namely
\[
\begin{aligned}
&
\lim_{m\to \infty} \cD^\rate_{\tau_m}([s,t]) =  \int_s^t \left\{  \cR_1 (\tfrac12 \ww_1(r)) {+}  \cR_2 (\tfrac12 \ww_2(r))  \right\} \dd r = \int_s^t \cR_{\eff}(\qq'(r)) \dd r,
\\
&
\lim_{m\to\infty} \cD^\slope_{\tau_m}([s,t])  = \int_s^t \left\{\cR_1^*({-}\xxi_1(r))+ \cR_2^*({-}\xxi_2(r)) \right\}\dd r  = \int_s^t\cR_\eff^*({-}\zzeta(r))\dd r\,.
\end{aligned}
\]
From the first convergence, it is easy to deduce the convergences for the individual rate terms 
$\int_{\tupwc \sft{\tau_m}(s)}^{\tpwc \sft{\tau_m}(t)}  \cR_j(\vv j{\tau_m} (r))  \dd r $ stated
 in \eqref{enhanced-cvgs-main-thm}.  In turn, 
 arguing in the very same way as in the proof of \cite[Thm.\,3.5]{Mielke-Rossi-Stephan} we see that
 these convergences yield the optimal decomposition property \eqref{opt-decom-main-theor}.
\par
This finishes the proof of Theorem \ref{thm:main}.
\QED

\section{Split-step for $n$ dissipation potentials}
\label{se:nSplitStep}

In fact, the results from the previous sections can be easily generalized to
the case involving any finite number of dissipation potentials. For this, we
first briefly provide the mathematical setting and then state the convergence
theorem.

For $j=1,\dots,n\in\N$, consider separable reflexive Banach spaces
$(\Xj {j}, \norm{\Xj j}{\cdot})$ that are all continuously embedded into a
larger Banach space $(\ambient, \norm{\ambient}{\cdot})$ via the (injective)
embedding operators $ \embed j \colon \Xj{j} \to \ambient $. We define the sum
space $\XX$ via 
\[
\XX:=\bigoplus_{j=1}^n \Xj {j} :=\left\{ \sum_{j=1}^n\embed{j}x_j \in
  \ambient\, \middle| \ \forall j=1,\dots, n:\  x_j \in \Xj{j}  \right\}\,,
\]
which we can endow with the norm  $ \|y\|_{\XX}:= \inf\left\{\sum_{j=1}^n
  \norm{\Xj j}{x_j} \, | \,  \sum_{j=1}^n\embed{j}x_j =y    \right\}$.  
Similarly to the case $n=2$, we will use the product space $\Pi_{j=1}^n X_j$
and the maps $\Esum:\Pi_{j=1}^n \Xj{j}\to \XX$, $\Esum(x_1,\dots,x_n) =
\sum_{j=1}^n\embed{j}x_j$ and $\Esum^*:\XX^*\to \Pi_{j=1}^n\Xj{j}^*$, $\Esum^*(\zeta) =
(\embed{1}^*\zeta,\dots,\embed{n}^*\zeta)$. 

For a time-dependent functional $\calE:[0,T]\ti\XX\to \R_\infty$, the
set-valued Fr\'echet subdifferentials
$\pl^{\Xj j}\calE:[0,T]\ti\XX\rightrightarrows \Xjs j$, $j=1, \ldots, n$, and
$\pl_{\XX} \calE: [0,T]\ti\XX\rightrightarrows \XXs$ are defined as before in
\eqref{very-partial-subdifferentials}. In this setup, the compatibility
condition $\mathrm{(GCP)}$ (we omit to formulate $\mathrm{(SEP)}$ and
$\mathrm{(SEP')}$), reads as follows.

\begin{definition}[$n$-split step   compatibility  condition]
\label{def:nSplitLift}
We say that $\calE: [0,T]\ti\XX\to \R_\infty$ satisfies the \emph{compatibility 
  condition} if for all $(t,q) \in \mafo{dom}(\pl_{\XX}\calE)$ the following holds:
 \[
  \Esum^*(\pl_{\XX} \calE(t,q) )= \Pi_{i=1}^n \pl^{X_j}\calE(t,q )= \pl^{X_1}\ene tq {\times} \pl^{X_2}\ene tq \ldots  {\times}
   \pl^{X_n}\ene tq\,.
  \]
\end{definition}

Considering dissipation potentials on $\Xj{j}$,
i.e. $\calR_j:X_j\to[0,\infty[$, we define (analogously to the case $n=2$) the
effective dissipation potential on $\XX$ by
\[
\cR_\eff:\XX\to[0,\infty[,\quad \cR_\eff(v) = \inf \bigg\{\sum_{j=1}^n \cR_j(v_j) \, \bigg|\, \sum_{j=1}^n \embed{j}v_j=v,\, v_j\in\Xj{j}\bigg\}. 
\]
Repeating the proof of Proposition \ref{prop:PropertiesDualDissipationPotential},
we deduce that for all $\xi_j\in\Xj{j}^*$ and $\zeta \in\XX^*$ satisfying
$\Esum^*\zeta=(\xi_1,\dots,\xi_k)$ we have the following form for the dual
dissipation potential:
\[
\cR_\eff^*(\zeta) = \sum_{j=1}^n \cR_j^*(\xi_j).
\]
For the  $n$-step splitting scheme  one has to apply in each time step
of length $\tau=T/N$ all $n$ dissipation potentials subsequently. For this we
define the rescaled dissipation potentials $\mathfrak{R}_j$ by
$\mathfrak{R}_j(v) := n\cR_j(\frac 1 n v)$. The discrete solutions
$(q_\tau^k)_{k=1,\dots,N}$ are now defined iteratively by $n$ minimization problems
which determine the increments $x_j\in\Xj{j}$. More precisely, at the $k$-th
time step, starting from $q_\tau^{k-1}$  at $t=(k{-}1)T/N$, we solve iteratively
the following $n$ minimization problems, called \emph{substeps}:
\[
\text{for }j=1,\ldots,n: \ \  \left\{ 
 \begin{aligned} &\text{find } \wh x_j \in \mathop{\mafo{Argmin}}_{x_j\in
     \Xj j}\bigg\{\tfrac\tau n \mathfrak{R}_j(\tfrac n \tau x_1)  {+} \calE
   \big((k{-}1{+}\tfrac{j}{n} ) \tau,  q_\tau^{k-1+\frac{j-1}n}+E_j x_j \big)
   \bigg\} 
\\  &\text{and let } \  q_\tau^{k-1+\frac jn}:= q_\tau^{k-1+\frac{j-1}n} +E_j \wh x_j 
\end{aligned}
\right.
\]
Thus, at the end of the $n$-th substep we have determined $q_\tau^k $ and can
perform the next time step starting from $t=kT/N$.

Clearly the increments $x_j^k$ and points $q_\tau^{k+\frac{j}{n}} \in \bfX_\rmS$
satisfy Euler-Lagrange equations similar to \eqref{discrete-EL} and give rise
to interpolants such that an analogous result to Theorem \ref{thm:main} can be
stated as follows.

\begin{theorem}
\label{thm:main-n-splitstep}
In the above functional setup, let $\calE:[0,T]\ti \XX\to \R_\infty$ comply
with Hypotheses \ref{h:3.1}, \ref{h:3.2}, \ref{h:closedness}, \ref{hyp:CR}, as
well as with the \emph{compatibility condition}, generalized for the case of
$n$ dissipation potentials as in Definition \ref{def:nSplitLift}. Construct
approximate solutions starting from an initial datum $q_0 \in \dome$.  Let
$(\tau_m)_m$ be a null sequence.
\par
Then, there exist $\qq \in \AC([0,T];\XX) $ and
$ \ww_j \in \rmL^1 ([0,T];\Xj j )$, $j=1,\dots,n$, such that, as $n\to\infty$
along a (non-relabeled) subsequence, we have
$ \pwc q{\tau_m}(t), \, \pwl q{\tau_m}(t), \, \pwM q{\tau_m}(t) \weakto \qq(t)$
in $\XX$ for all $t \in [0,T]$ and
$ \pwl q{\tau_m}'\rightharpoonup \qq' = \frac 1 n \sum_{j=1}^n E_j
\ww_j$. Moreover, there exists a function $\zzeta \in \rmL^1([0,T];\XXs)$ such
that the pair $(\qq,\zzeta)$ solves the subdifferential inclusion
\eqref{subdiff-incl-intro}, with initial condition $\qq(0) = q_0$, and fulfills
the energy-dissipation balance \eqref{ENDISS-bal}.
\end{theorem}
Of course enhanced convergences similar to \eqref{enhanced-cvgs-main-thm} and
the optimal decomposition
$\cR_\eff (\qq'(t)) = \sum_{j=1}^n \cR_j(\frac 1 n \ww_j(t))$ can be obtained
as well.

The proof is completely analogous the case $n=2$. We only remark that one has
to introduce $n$ different repetition operators $\TT^{(j)}_\tau$.

\section{An approach to crystal plasticity via split-stepping}
\label{se:CrystPlast}
We recall that, in \cite[Sec.\,7.4]{Mielke-Rossi-Stephan} a two-step algorithm for a
PDE system modeling viscoelastoplasticity was treated, where an elastic
step was alternated with a viscoplastic step.  Here, we generalize the analysis
carried out in \cite{Mielke-Rossi-Stephan} to two models for crystal plasticity. As we
will see, in this setup, in addition to the viscoelastic step it will be
advantageous to allow for one step for each individual slip system labeled by
$i \in I: = \{1,\ldots, \iis\}$. This leads to the analysis of an $N$-step
algorithm with $N= 1+\iis$.
\par
We will indeed look at two different models: in model (I) one takes only the
plastic distorsion $p(t,x) \in \R^{d\ti d}$ as internal variable, whereas model
(II) uses the individual slip strains $\gamma_i$,
$i \in I:=\{1,\ldots, \iis\}$, as internal variables.  We mention in advance
that, while model (II) indeed has a \emph{block structure} in the sense of
Section \ref{ss:hier+block}, model (I) cannot be framed in any of the
categories illustrated therein.
\subsection{Energetics} 

We consider a body $\Omega \subset \R^d$ where $\Omega$ is a bounded Lipschitz
domain. We work in the small-strain regime and denote by $u(t,\cdot):\Omega
\to \R^d$ the displacement and by $\rme(t)=\frac12\big(\nabla u + (\nabla
u)^\top\big) \in \R^{d\ti d}_\mafo{sym}$ the linearized strain tensor. The
elastic space will be given by 
\[
 U:=\rmH^1_{\Gamma_\rmD}(\Omega;\R^d)= \bigset {u\in \rmH^1(\Omega;\R^d) }{
   u|_{\Gamma_\rmD}=0} ,
\]
where the Dirichlet part $\Gamma_\rmD \subset \pl\Omega$ is assumed to have
positive surface measure. 

In addition we consider a field of plastic distortion 
\[
p(t,\cdot) : \Omega \to
 \bbP \subset \bbY_\plast:= \R^{d\ti d}_\text{trace=0} .
\]
Note that $p(t,x)$ is not necessarily symmetric but trace-free, because in
crystal plasticity all plastic distortions are obtained by superposition of 
simple slips which correspond to (infinitesimal) shear, see below.
 
For model (I) we assume that the elastoplastic energy  has the quadratic form
\begin{equation}
\label{quadratic-en-I}
 \calE_\mafo{(I)}(t, u,p)= \int_\Omega \Big(\frac12  \big\| \rme(u) 
  {-}  \mafo{sym}(p)\big\|^2_\bbC + \frac12 \| p\|^2_\bbH \Big) \dd x  -\langle f(t), u \rangle_{U}, 
\end{equation}
 where  $f\in \rmC^1([0,T];U^*)$ is a time-dependent applied force, while
$\| A\|_\bbC^2= A {:}\bbC A $ and $\| p\|^2_\bbH =p {:} \bbH p$, with
$\bbC: \R^{d\ti d}_\mafo{sym} \to \R^{d\ti d}_\mafo{sym} $ the symmetric
elasticity tensor and $\bbH : Y_\plast \to Y_\plast$ a symmetric
hardening tensor, 
 Here, $A{:} B = \trace(A^\top B) = \sum_{k,l}
A_{kl}B_{kl}$ denotes the standard scalar product in $\R^{d\ti d}$.

For model (II) we use the vector $\bfgamma=(\gamma_i)_{i\in I} \in  \R^{\iis}$ of the
slip strains $\gamma_i$ as internal variable and the plastic distortion $p$ is
given as the linear combination $p_\bfgamma := \sum_{i\in I} \gamma_i \bfS_i$.  The
driving energy functional is 
\[
\calE_\mafo{(II)}(t, u,\bfgamma) = \int_\Omega \Big(\frac12  \big\| \rme(u) 
  {-} \mafo{sym}(p_\bfgamma)\big\|^2_\bbC + \Phi( \bfgamma) \Big) \dd x +
  \calW(\bfgamma ) -\langle f(t), u \rangle_{U}. 
\]
 Here,  $\Phi\in \rmC^1 \big(  \bbY_\plast\big) $ is a general, possibly non-convex
hardening potential with quadratic growth and $\calW:
\rmL^2(\Omega;\R^n) \to \R_\infty$  is a convex, lsc regularizing
functional having compact sublevels. For instance, we may take   $  \calW(\bfgamma ) = \| \bfgamma\|_\mafo{TV} = \int_\Omega
|\rmD \bfgamma| \dd x$.   

\subsection{Slip systems and their dissipation potentials}

Following \cite{CuiOrt92CMSC, AriOrt05DCED, MaRoRa06DDCM, DRMD15MPCT, AnDoKr18EMSG,
  HudRin22EPES}, we assume that plastic slips can occur along a
finite number of slip systems $\big(\bfS_i\big)_{i\in I}$ that are indexed by
$i \in I$.  A slip system $\bfS:=\bfs^i\oti \bfnu^i$ consists of the vector
$\bfnu^i$ normal to the slip plane and the slip direction $\bfs^i$ (also called
Burgers vector) which satisfies $\bfs^i \cdot \bfnu^i =0$. The set of all
possible slips is given by
\[
\bbP:= \mafo{span}\big(\bfS_i\big)_{i\in I}:= 
\bigset{\sum_{i\in I} \lambda_i \,\bfS_i}{ \lambda_i \in
  \R }  \subset \bbY_\plast  .
\]
In crystallography the vectors $\bfs^i$ and $\bfnu^i$ are typically given
with integer entries such that the discrete group structure 
of the crystal lattice is respected.

\begin{example}[Two-dimensional square lattice]\slshape For $d=2$ we may
  consider a square lattice with four slip systems, namely 
\[
\bfS_1= \binom10\oti\binom01, \quad \bfS_2= \binom01\oti \binom10,\quad
\bfS_3=\binom11\oti \binom{1}{-1}, \quad
\bfS_4= \binom{-1}1\oti\binom11.
\]
\end{example}

Choosing an integrability exponent $q >1$, we  introduce the function spaces 
$X_i$, $i=1,\ldots, \iis$, 
embedded into a common ambient space $\bfY_\plast $,  and we define
 the plastic sum space $\bfX_\plast$,
  as well as the
embeddings $E_i:X_i \to \bbY_\plast$, via  
\begin{align*}
X_i&:= \rmL^q(\Omega) \bfS_i = \rmL^q(\Omega; \R\,\bfS_i) 
:=\Bigset{ p_i  \in \rmL^q\big(\Omega;  \bbY_\plast \big)}{ \exists\, f\in
  \rmL^q(\Omega):\ p_i=f\bfS_i} , && i = 1,\ldots, \iis, 
\\
\bfY_\plast&:= \rmL^q(\Omega; \bbY_\plast),  && 
\\
E_i &:\, X_i \to \bfY_\plast; \ p_i \mapsto p_i , && i = 1,\ldots, \iis,
\\
\bfX_\plast&:=  \sum_{i\in I} X_i  :=\Bigset{ \sum_{i\in I} p_i \in \bfY_\plast}{ p_i \in 
X_i} = \rmL^q(\Omega;\bbP) && 
\end{align*}
 In the definition of $\bfX_\plast$ and hereafter, we omit to highlight the
operators $E_i$, but observe that $\bfS_i$ play a similar role, which is seen
by using the alternative choice $X_i=\rmL^p(\Omega)$ and $E_i: X_i \to
\bbY_\plast; \ p\mapsto  = p_i\bfS_i$.   

With the dual exponent $q'=q/(q{-}1)$ we have the dual spaces
\[
 X_i^*= \rmL^{q'}(\Omega; \R\,\bfS_i),  \qquad \bfX^*_\plast=
\rmL^{q'}(\Omega;\bbP), \qquad \bfY^*_\plast=\rmL^{q'}\big(\Omega; \bbY_\plast\big) \,.
\]
Here we use the fact, that for a subspace $Z\subset \R^{d\ti d}$ we can
identify the dual space $Z^*$ by $Z$ if we use the duality pairing induced by the
standard scalar product, namely $ \langle \xi, p\rangle_Z:= p:\xi$.  

Thus, if $t \mapsto p(t) \in \bbP$ is a given time-dependent plastic distortion,
the plastic rate $ \dot p$ can be written as a sum
\[
\dot p = \sum_{i\in I} \dot\gamma_i \bfS_i,
\]
where the slip rates $(\gamma_i)_{i\in I}$ are not necessarily uniquely defined. Dual to
$\dot p\in \bbP$ we have the plastic (back) stress $\zeta \in \bbP^*\simeq \bbP$. 
Dual to the individual slip rates $\gamma_i$ are the so-called 
\[
\text{resolved shear stresses} \quad 
\zeta_i: = \zeta : \bfS_i\ \in \R.
\]

The dual plastic dissipation potential $\calR_\plast^*:\bfX_\plast^* \to \R$ is
defined via
\begin{equation}
\label{dual-plast-diss}
\calR^*_\plast(\zeta) = \sum_{i\in I} \int_\Omega \psi^*_i( \zeta_i(x))\dd x
 = 
\sum_{i\in I} \int_\Omega \psi^*_i( \zeta(x){:}\bfS_i)\dd x 
\end{equation}
where the individual dual potentials $\psi_i^*:\R \to \R$ have $q'$-growth. 
A typical choice is given by $\psi_i(\nu) = \sigma_i |\nu| + \frac{c_i}q
|\nu|^{q}$,
  where $\sigma_i>0$ is 
the so-called critical resolved shear stress for $\bfS_i$ and  
$1/m=q{-}1$ is called the strain-rate sensitivity exponent, see
\cite[Eqn.\,(15)]{CuiOrt92CMSC}.  In \cite{ZRSRZ06TDIT} the experimental fit
leads to $q=1.012$ and $q'= 84.33$. 

Thus, for model (I) the kinetic relation
\begin{equation}
\label{kinetic-rel}
\dot p = \pl_\zeta \calR^*_\plast(\zeta)
\end{equation}
 takes the explicit form
\[
  \dot p= \pl_\zeta \calR^*(\zeta)
  = \sum_{i\in I} \big(\psi_i^*\big)'(\zeta_i) \bfS_i ,
\]
which can be decomposed into the individual kinetic relations 
$\dot\gamma_i = \big(\psi_i^*\big)'(\zeta_i)$, $i=1,\ldots,\iis$.  
 In particular,
choosing $\psi_i(\nu) = \sigma_i |\nu| + \frac{c_i}q
|\nu|^{q}$ leads to 
  the kinetic relations (with $\langle a\rangle^\delta :=
|a|^\delta \mathrm{sign}(a)$) 
\[
\zeta_i \in \sigma_i\mathrm{Sign}(\dot\gamma_i) + c_i\langle
\dot\gamma_i\rangle^{m} \quad \text{or} \quad 
\dot\gamma_i = \big\langle \frac1{c_i}
\mathrm{dist}(\zeta_i,[-\sigma_i,\sigma_i])\big\rangle^{1/m}\,.
\]

\def\infconv{\overset{\mafo{inf}}{*}}%
The primal dissipation potential 
corresponding to \eqref{dual-plast-diss}
is the infimal convolution of the dissipation
potentials for the individual slip systems, namely 
\[
\calR_i:X_i\to \R; \quad  \calR_i(\dot{p}_i):  = \int_\Omega \psi_i(\nu(x))\dd x
\text{ for }  \dot{p}_i  = \nu \bbS_i \in X_i.
\]
Thus, we have 
\begin{equation}
  \label{eq:def.Rplast}
  \calR_\plast =  \underset{i\in I}{ \infconv } \: \calR_i \quad \text{with }
\calR_\plast(\dot p)  = \inf \Bigset{\sum_{i\in I} \calR_i(v_i)}{ \dot p= \sum_{i\in I}
   v_i}.
\end{equation}

\subsection{Model (I) with internal variable $p$}
\label{su:Model(I)}

Recalling the elasticity space $U$ and introducing a viscoelastic potential
\[
\calR_\mafo{vi}(\dot u) = \int_\Omega\frac12 \rme(\dot u):\bbD \rme(\dot u)
\dd x 
\]
with a positive definite viscosity operator $\bbD$, we ultimately settle the energetics for model  (I) in this way:  
\begin{subequations}
\label{eq:model.I}
\begin{align}
&(u,p)\in \XX^\mafo{(I)}:= U\ti \bfX_\plast,  \qquad (u,p)\mapsto
\calE_\mafo{(I)}(t,u,p)  \text{ is quadratic, cf.\ \eqref{quadratic-en-I}},
\\
&\calR_{\eff,\mafo{(I)}}(\dot u,\dot p) = \calR_\mafo{vi}(\dot u) +
\calR_\plast(\dot p) \ \text{ with $\calR_\plast$ from \eqref{eq:def.Rplast}} , 
\\
& \text{where } c_0|\nu|^q -C \leq \psi_i(\nu) \leq C|\nu|^q +C \text{ for all }
\nu\in \R \text{ and all } i\in I. 
\end{align}
\end{subequations}
The corresponding gradient systems reads
\begin{subequations}
\label{system-model-I}
\begin{equation}
\partial \calR_{\eff,\mafo{(I)}}(\dot u(t),\dot p(t)) + \rmD_{(u,p)} \calE_\mafo{(I)}(t,u(t),p(t))  \ni 0 \quad \text{in } 
(\XX^\mafo{(I)})^*, \ 
\ t \in (0,T),
\end{equation}
which indeed rephrases as 
\begin{equation}
\begin{aligned}
&\partial\calR_\mafo{vi}(\dot u)  + \rmD_u \calE_\mafo{(I)}(t,u(t),p(t))  \ni 0  &&  \text{in } U^*, && t \in (0,T),
\\
&\calR_\plast(\dot p)   + \rmD_p \calE_\mafo{(I)}(t,u(t),p(t))  \ni 0  &&  \text{in } \bfX_\plast^*, && t \in (0,T).
\end{aligned}
\end{equation}
\end{subequations}

Since $\calR_\plast $ is the inf-convolution of the dissipation potentials
$\calR_i$ of the $\iis$ slip systems, the model can be solved by a
time-splitting scheme with $n=1+\iis$ substeps with one viscoelastic step and
$\iis$ for plastic slips in the slip system $\bfS_i$, $i\in I$. 

It remains to show that all the necessary assumption of the general theory 
are met. This is established in the following result. 

\begin{theorem} 
The elastic-plastic model (I) as described in \eqref{eq:model.I} 
with exponent $q\in (1,\infty)$ satisfies all the 
assumptions of Theorem \ref{thm:main-n-splitstep}. Hence,  the
time-splitting scheme converges to solutions. 
\end{theorem}
\begin{proof}
It is immediate to check that the superlinear dissipation potentials $\calR_\mafo{vi}$ and 
$\calR_\plast$ comply with \eqref{diss-intro}. 

The energy $\calE_\mafo{(I)}$ is quadratic and bounded, such that the
subdifferential is well-defined and a singleton. In particular, the
compatibility condition from Definition \ref{def:nSplitLift} holds trivially,
cf.\ Corollary \ref{corollary:singleton}.  The subdifferential is linear and
hence weakly continuous on sublevels and, because of the temporal regularity of
$f$, the power function $\partial_t\calE$ is continuous, and there exists
$C_P'>0$ such that for all $(t,u,p) \in [0,T]\ti \XX^\mafo{(I)}$  we have
 $ |\partial_t \calE(t,u,p)|\leq C_P' $.  The chain rule holds because the
energy is convex and quadratic.

All in all, Theorem \ref{thm:main-n-splitstep} applies.  
\end{proof}

\subsection{Model (II) with slip strains $\bfgamma=(\gamma_i)_{i\in I}$}
\label{su:Model(II)}

A more refined model for  crystal plasticity can be obtained by
maintaining the full information on which slip system is active. This allows to
measure hardening in each slip system (self-hardening) by an energy storage
term like $\phi_i(\gamma_i)$ and by taking cross-hardening between two slip
systems $\bfS_i$ and $\bfS_j$ into account via an energetic term
$\wh\phi_{i,j}(\gamma_i,\gamma_j)$, e.g. a term like $\gamma_i^2\gamma_j^2$.
This leads to a cumulative hardening energy
\[
\Phi(\bfgamma) = \sum_{i\in I} \phi_i(\gamma_i) + \sum_{i< j} 
\wh\phi_{i,j}(\gamma_i,\gamma_j).
\]
Throughout we will assume that $\Phi\in \rmC^2(\R^{\iis})$. 

We define the space $\bfX_\mafo{slip}=\rmL^q(\Omega;\R^{\iis})$ and the
single-slip spaces 
\[
X_i:= \rmL^q(\Omega;\R) \quad \text{with embeddings}\quad  E_i:X_i\to
\bfX_\mafo{slip};  \ \gamma_i \mapsto  E_i\gamma_i = \gamma_i \bfe_i,
\]
where $\bfe_i \in \R^{\iis}$ is the $i$-th unit vector in $  \R^{\iis}$. 

Additionally we need a regularizing functional $\calW:\ \bfX_\mafo{slip} 
\to [0,\infty]$ that  has compact sublevels in $ \rmL^q(\Omega;\R^{\iis})$.
Moreover, we assume that $\calW$ is convex such that $\pl \calW(\bfgamma)
\subset \bfX^*_\mafo{slip}$. With this we obtain the partial derivative 
\begin{equation}
  \label{eq:pl.EII.ga.i}
  \pl^{X_i} \calE_\mafo{(II)}(u,\bfgamma) = - \bfS_i:
  \bbC \big( \rme(u){-}\mafo{sym}(p_\bfgamma)\big) + \pl_{\gamma_i}
  \Phi(\bfgamma) + \pl^{X_i}\calW(\bfgamma) \ \subset \rmL^{q'}(\Omega). 
\end{equation}
Typical choices for $\calW$ are given by 
\[
\calW(\bfgamma)=\delta\sum_{i\in I}\big\| \gamma_i\big\|_{\mafo{TV}} ,\ \ 
\calW(\bfgamma)=\delta \sum_{i\in I}\big\| \nabla\gamma_i 
                  \big\|_{\rmL^2(\Omega)}^2  , \ \ 
\calW(\bfgamma)= \delta \sum_{i\in I} \iint_{\Omega\ti\Omega}\!\!
\frac{|\gamma_i(x){-}\gamma_i(y)|^p}{|x{-}y|^{d+sp} } \dd x \dd y 
\]    
for $s\in (0,1)$ and $p\in (1,\infty)$. 
Since the first two terms on the right-hand side in \eqref{eq:pl.EII.ga.i} 
are single-valued, the validity of the compatibility condition only depends on
$\calW$. For the three choices given above this is certainly true, because of
the sums over $i \in I $ gives a cross-product structure for
$\pl_{X_\mafo{slip}} \calE_\mafo{(II)}$.

Thus, model (II) is characterized by  the  interplay between the energy and dissipation mechanisms encoded
by the following functionals
\begin{subequations}
\label{eq:model.II}
\begin{align}
&(u,\bfgamma) \in \bfX_\rmS^{(II)}:= U\ti X_\mafo{slip}, \quad (u,\bfgamma)
\mapsto  \calE_\mafo{(II)}(u,\bfgamma) ,
\\
&\calR_{\eff,\mafo{(II)}}(\dot u,\dot\bfgamma) = \calR_\mafo{vi}(\dot u) +
\sum_{i\in I} \calR_i(\dot\gamma_i)  \ \text{ with }\calR_i(\nu)=\int_\Omega
\psi_i(\nu) \dd x ,
\\
& \text{where } c_0|\nu|^q -C \leq \psi_i(\nu) \leq C|\nu|^q +C \text{ for all }
\nu\in \R \text{ and all } i\in I.
\end{align}
\end{subequations}

Again we can perform the splitting scheme with $n=1+\iis$ substeps in each time
step. In this case, we now have a perfect block structure in the sense of
Section \ref{ss:hier+block}, with
\[
X^\mafo{(II)}_\rmS = U \ti X_1 \ti X_2 \ti \cdots \ti X_{\iis} .
\] 
Hence, the validity of the 
 compatibility condition \eqref{lifting-condition} can be 
ensured by Corollary \ref{compat-block}. 

\begin{theorem} 
Let the elastic-plastic model (II) be as described in \eqref{eq:model.II} 
with exponent $q\in (1,\infty)$ and assume it satisfies  the
cross-product condition for  $ \pl_{X_\mafo{slip}}  \calW$, 
namely
\begin{equation}
\label{plW}
\pl_{X_\mafo{slip}} \calW= 
\pl^{X_1} \calW \ti \pl^{X_2} \calW \ti \cdots 
\ti \pl^{X_{\iis}} \calW. 
\end{equation}
 Then, it  satisfies all
assumptions of Theorem \ref{thm:main-n-splitstep},  and hence  the
time-splitting scheme converges to solutions  of the effective systems. 
\end{theorem}
\begin{proof}
The dissipation potentials are all superlinear  and comply with \eqref{diss-intro}. 

The energy $\calE_\mafo{(II)}$ has compact sublevels and it is immediate to
check that it fulfills the closedness condition of Hyp.\
\ref{h:closedness}. The compatibility condition holds by the underlying block
structure, also in view of \eqref{plW}. The chain rule  follows by standard
arguments.  
\end{proof}

\paragraph*{Acknowledgments.} The authors are very grateful to an anonymous
referee of the paper \cite{Mielke-Rossi-Stephan} who suggested to treat the two cases
considered there in a unified way. 

RR acknowledges the support of the Italian funding agency GNAMPA (INDAM)
    and of the ERC grant Project 101200514 — OPTiMiSE {\sl (Funded by the
      European Union. Views and opinions expressed are, however, those of the
      author(s) only and do not necessarily reflect those of the European Union
      or the granting authority. Neither the European Union nor the granting
      authority can be held responsible for them)}.

\paragraph*{Data availability statement.}  No data were generated or analyzed in this study.   

\addcontentsline{toc}{section}{References}

\nc

{\small

\markboth{References}{References}
\bibliographystyle{./alpha_AMs}
\bibliography{Lit_SplitStep}

\newcommand{\etalchar}[1]{$^{#1}$}
\providecommand{\bysame}{\leavevmode\hbox to3em{\hrulefill}\thinspace}
\providecommand{\MR}{}
\begin{thebibliography}{11}\itemsep0.1em

\bibitem[ADK18]{AnDoKr18EMSG}
K.~Anguige, P.~W.~Dondl, and M.~Kru{\v z}{\'\i}k: \emph{On the existence of
  minimisers for strain-gradient single-crystal plasticity}. Z.\ angew.\ Math.\
  Mech. (ZAMM) \textbf{98}:3 (2018) 431--447.

\bibitem[AGS08]{AGS08}
L.~Ambrosio, N.~Gigli, and G.~Savar{\'e}, \emph{Gradient flows in metric spaces
  and in the space of probability measures}, second ed., Lectures in
  Mathematics ETH Z\"urich, Birkh\"auser Verlag, Basel, 2008. \MR{2401600}

\bibitem[Amb95]{Ambrosio95}
L.~Ambrosio: \emph{Minimizing movements}. Rend. Accad. Naz. Sci. XL Mem. Mat.
  Appl. (5) \textbf{19} (1995) 191--246. \MR{1387558}

\bibitem[ArO05]{AriOrt05DCED}
M.~P.~Ariza and M.~Ortiz: \emph{Discrete crystal elasticity and discrete
  dislocations in crystals}. Arch. Rational Mech. Anal. \textbf{178} (2005)
  149--226.

\bibitem[ArS92]{ArmSim92NUSF}
F.~Armero and J.~C.~Simo: \emph{A new unconditionally stable fractional step
  method for non‐linear coupled thermomechanical problems}. Int. J. Numer.
  Meth. Eng. \textbf{35}:4 (1992) 737--766.

\bibitem[AuF09]{Aubin-Frankowska}
J.-P.~Aubin and H.~Frankowska, \emph{Set-valued analysis}, Modern
  Birkh\"{a}user Classics, Birkh\"{a}user Boston, Inc., Boston, MA, 2009,
  Reprint of the 1990 edition [MR1048347]. \MR{2458436}

\bibitem[Ben26]{Bene26PPNT}
B.~Bene\v{s}ov\'{a}, \emph{Plasticity in polycrystalline nickel-titanium
  alloys}, Talk at ESI Workshop ``Microstructures in Materials'', November
  2026.

\bibitem[BFM08]{BoFrMa08VAF}
B.~Bourdin, G.~Francfort, and J.-J.~Marigo: \emph{The variational approach to
  fracture}. J.\ Elasticity \textbf{91} (2008) 5--148.

\bibitem[Br{\'e}73]{Brez73OMMS}
H.~Br{\'e}zis, \emph{Op\'{e}rateurs maximaux monotones et semi-groupes de
  contractions dans les espaces de {H}ilbert}, North-Holland Mathematics
  Studies, No. 5, North-Holland Publishing Co., Amsterdam-London; American
  Elsevier Publishing Co., Inc., New York, 1973. \MR{0348562}

\bibitem[CaV77]{Castaing-Valadier77}
C.~Castaing and M.~Valadier, \emph{Convex analysis and measurable
  multifunctions}, Lectures Notes in Mathematics, Vol. 580, Springer-Verlag,
  Berlin-New York, 1977.

\bibitem[ClM11]{ClementMaas}
P.~Cl{\'e}ment and J.~Maas: \emph{A trotter product formula for gradient flows
  in metric spaces}. Journal of Evolution Equations \textbf{11}:2 (2011)
  405--427.

\bibitem[Col92]{Colli92}
P.~Colli: \emph{On some doubly nonlinear evolution equations in {B}anach
  spaces}. Japan J. Indust. Appl. Math. \textbf{9}:2 (1992) 181--203.
  \MR{93d:47137}

\bibitem[CoV90]{ColliVisintin90}
P.~Colli and A.~Visintin: \emph{On a class of doubly nonlinear evolution
  equations}. Comm. Partial Differential Equations \textbf{15}:5 (1990)
  737--756. \MR{92e:47120}

\bibitem[CuO92]{CuiOrt92CMSC}
A.~M.~Cuiti{\~n}o and M.~Ortiz: \emph{Comuptational modeling of single
  crystals}. Modelling Simul. Mater. Sci. Eng \textbf{1} (1992) 225--263.

\bibitem[DR{\etalchar{*}}15]{DRMD15MPCT}
O.~Dmitrieva, D.~Raabe, S.~M\"{u}ller, and P.~W.~Dondl, \emph{Microstructure in
  plasticity, a comparison between theory and experiment}, Analysis and
  computation of microstructure in finite plasticity, Lect. Notes Appl. Comput.
  Mech., vol.~78, Springer, Cham, 2015, pp.~205--218.

\bibitem[HK{\etalchar{*}}10]{HKLR10SMPD}
H.~Holden, K.~H.~Karlsen, K.-A.~Lie, and N.~H.~Risebro, \emph{Splitting methods
  for partial differential equations with rough solutions. {Analysis} and
  {Matlab} programs}, Z{\"u}rich: European Mathematical Society (EMS), 2010.

\bibitem[HLW06]{hairer2006geometric}
E.~Hairer, C.~Lubich, and G.~Wanner, \emph{Geometric numerical integration:
  Structure-preserving algorithms for ordinary differential equations}, 2nd
  ed., Springer Series in Computational Mathematics, vol.~31, Springer, Berlin,
  Heidelberg, 2006.

\bibitem[HuR22]{HudRin22EPES}
T.~Hudson and F.~Rindler: \emph{Elasto-plastic evolution of single crystals
  driven by dislocation ﬂow}. Math. Models Meth. Appl. Sci. (M3AS)
  \textbf{32}:5 (2022) 851--910.

\bibitem[KaM78]{KatoMasuda}
T.~Kato and K.~Masuda: \emph{Trotter's product formula for nonlinear semigroups
  generated by the subdifferentials of convex functionals}. Journal of the
  Mathematical Society of Japan \textbf{30}:1 (1978) 169--178.

\bibitem[KnN17]{KneNeg17CAMS}
D.~Knees and M.~Negri: \emph{Convergence of alternate minimization schemes for
  phase field fracture and damage}. Math. Models Meth. Appl. Sci. \textbf{27}:9
  (2017) 1743--1794.

\bibitem[Kuk13]{Kuku13NCM}
V.~N.~Kukudzhanov, \emph{Numerical continuum mechanics}, De Gruyter Brill,
  2013.

\bibitem[MHE10]{MaHeEh10CMSS}
B.~Markert, Y.~Heider, and W.~Ehlers: \emph{Comparison of monolithic and
  splitting solution schemes for dynamic porous media problems}. Int. J. Numer.
  Meth. Eng. \textbf{82}:11 (2010) 1341--1383.

\bibitem[Mie16]{AlexEVOLGamma}
A.~Mielke, \emph{On evolutionary {$\varGamma$}-convergence for gradient
  systems}, Macroscopic and large scale phenomena: coarse graining, mean field
  limits and ergodicity, Lect. Notes Appl. Math. Mech., vol.~3, Springer,
  [Cham], 2016, pp.~187--249. \MR{3468299}

\bibitem[MiR15]{MieRouBOOK}
A.~Mielke and T.~Roub{\'{\i}}{\v{c}}ek, \emph{Rate-independent systems. theory
  and application}, Applied Mathematical Sciences, vol. 193, Springer, New
  York, 2015. \MR{3380972}

\bibitem[MiR20]{Mielke-Roubicek-ARMA}
A.~Mielke and T.~Roub\'{\i}\v{c}ek: \emph{Thermoviscoelasticity in
  {Kelvin-Voigt} rheology at large strains}. Arch. Ration. Mech. Anal.
  \textbf{238}:1 (2020) 1--45. \MR{4121128}

\bibitem[MiR23]{MiRo23}
A.~Mielke and R.~Rossi: \emph{Balanced-viscosity solutions to
  infinite-dimensional multi-rate systems}. Arch. Ration. Mech. Anal.
  \textbf{247}:3 (2023) Paper No. 53, 100. \MR{4590204}

\bibitem[MiR26]{MieRos24DL}
A.~Mielke and R.~Rossi: \emph{On {De Giorgi}'s lemma for variational
  interpolants in metric and {Banach} spaces}. Ann. Sc. Norm. Super. Pisa Cl.
  Sci. (5) \textbf{Online first} (2026) 1--36, Published online doi:
  10.2422/2036-2145.202409\underline{\ \ }023. Preprint arXiv:2409.000976v4.

\bibitem[MRR06]{MaRoRa06DDCM}
A.~Ma, F.~Roters, and D.~Raabe: \emph{A dislocation density based constitutive
  model for crystal plasticity {FEM} including geometrically necessary
  dislocations}. Acta Materialia \textbf{54} (2006) 2169–2179.

\bibitem[MRS13]{MRS2013}
A.~Mielke, R.~Rossi, and G.~Savar{\'e}: \emph{Nonsmooth analysis of doubly
  nonlinear evolution equations}. Calc. Var. Partial Differential Equations
  \textbf{46}:1-2 (2013) 253--310. \MR{3016509}

\bibitem[MRS25]{Mielke-Rossi-Stephan}
A.~Mielke, R.~Rossi, and A.~Stephan: \emph{On time-splitting methods for
  gradient flows with two dissipation mechanisms}. Calc. Var. Partial
  Differential Equations \textbf{64}:2 (2025) Paper No. 63, 49. \MR{4848726}

\bibitem[RMS08]{RMS08}
R.~Rossi, A.~Mielke, and G.~Savar{\'e}: \emph{A metric approach to a class of
  doubly nonlinear evolution equations and applications}. Ann. Sc. Norm. Super.
  Pisa Cl. Sci. (5) \textbf{7}:1 (2008) 97--169. \MR{2413674}

\bibitem[RoS06]{RossiSavare06}
R.~Rossi and G.~Savar\'{e}: \emph{Gradient flows of non convex functionals in
  {H}ilbert spaces and applications}. ESAIM Control Optim. Calc. Var.
  \textbf{12}:3 (2006) 564--614. \MR{2224826}

\bibitem[Rud91]{RudinFA}
W.~Rudin, \emph{Functional analysis}, 2nd ed., International Series in Pure and
  Applied Mathematics, McGraw-Hill, New York, 1991.

\bibitem[Tro59]{Trot59PSGO}
H.~F.~Trotter: \emph{On the product of semi-groups of operators}. Proc. Amer.
  Math. Soc. \textbf{10}:4 (1959) 545--551.

\bibitem[Vis84]{Vis84}
A.~Visintin: \emph{Strong convergence results related to strict convexity}.
  Communications in Partial Differential Equations \textbf{9}:5 (1984)
  439--466.

\bibitem[VMR14]{VoVlRo14EVMD}
R.~Vodi\v{c}ka, V.~Manti\v{c}, and T.~Roub\'\i\v{c}ek: \emph{Energetic versus
  maximally-dissipative local solutions of a quasi-static rate-independent
  mixed-mode delamination model}. Meccanica \textbf{9}:12 (2014) 2933--2963.

\bibitem[ZNI24]{zagrebnov2024trotter}
V.~A.~Zagrebnov, H.~Neidhardt, and T.~Ichinose, \emph{Trotter-kato product
  formul{\ae}}, Operator Theory: Advances and Applications, Birkh{\"a}user,
  2024.

\bibitem[ZR{\etalchar{*}}06]{ZRSRZ06TDIT}
N.~Zaafarani, D.~Raabe, R.~N.~Singh, F.~Roters, and S.~Zaefferer:
  \emph{Three-dimensional investigation of the texture and microstructure below
  a nanoindent in a {Cu} single crystal using {3D EBSD} and crystal plasticity
  finite element simulations}. Acta Materialia 54 (2006) 1863--1876 \textbf{54}
  (2006) 1863--1876.

\end{thebibliography}
}

\end{document}